\documentclass[10pt,reqno]{amsart}
\usepackage[redshift]{oriented-paper}
\usepackage{bbm,microtype,tikz-cd,quiver}

\let\documentemph\emph
\newcommand{\definitionemph}[1]{\documentemph{#1}}
\AtBeginEnvironment{definition}{\let\emph\definitionemph}
\hypersetup{colorlinks=true,allcolors=NobleRed,linktoc=all,pdfborder={0 0 0}}

\newcommand{\CatSp}{\mathrm{CatSp}}
\newcommand{\Sp}{\mathrm{Sp}}

\newcommand{\C}{\mathcal C}
\newcommand{\RMor}{\operatorname{RMor}}
\newcommand{\Mor}{\operatorname{Mor}}
\newcommand{\inftycat}{\infty\mathrm{Cat}}

\newcommand{\inftybicat}{\infty\mathfrak{Cat}}

\newcommand{\OrCat}{\mathrm{Cat}\mathord{\boxtimes}}
\newcommand{\AntiOrCat}{\mathord{\boxtimes}\mathrm{Cat}}
\newcommand{\BiOrCat}{\mathord{\boxtimes}\mathrm{Cat}\mathord{\boxtimes}}

\newcommand{\opull}{\mathbin{\overset{\to}{\times}}}
\newcommand{\opush}{\mathbin{\overset{\to}{+}}}

\newcommand{\id}{\mathrm{id}}

\newcommand{\EinfMon}{\operatorname{Mon}_{\mathbb{E}_\infty}}

\DeclareFontFamily{U}{MnSymbolC}{}
\DeclareFontShape{U}{MnSymbolC}{m}{n}{
  <-6> MnSymbolC5 <6-7> MnSymbolC6 <7-8> MnSymbolC7
  <8-9> MnSymbolC8 <9-10> MnSymbolC9 <10-12> MnSymbolC10
  <12-> MnSymbolC12}{}
\DeclareFontShape{U}{MnSymbolC}{b}{n}{
  <-6> MnSymbolC-Bold5 <6-7> MnSymbolC-Bold6 <7-8> MnSymbolC-Bold7
  <8-9> MnSymbolC-Bold8 <9-10> MnSymbolC-Bold9 <10-12> MnSymbolC-Bold10
  <12-> MnSymbolC-Bold12}{}
\DeclareSymbolFont{grayproducts}{U}{MnSymbolC}{m}{n}
\SetSymbolFont{grayproducts}{bold}{U}{MnSymbolC}{b}{n}
\makeatletter
\newcommand{\grayproductscale@}{1.25}
\newcommand{\grayproductstroke@}{.8}
\DeclareMathSymbol{\grayboxframe@}{\mathord}{grayproducts}{106}
\DeclareRobustCommand{\boxtimes}{\mathbin{\mathpalette\grayproduct@{0}}}
\DeclareRobustCommand{\boxwedge}{\mathbin{\mathpalette\grayproduct@{1}}}

\newcommand{\grayproduct@}[2]{%
  \begingroup
  \setbox\z@\hbox{$\m@th#1\grayboxframe@$}%
  \dimen@=.738796\wd\z@
  \edef\grayhalfside@{\the\dimexpr\dimen@/2\relax}%
  \edef\graylinewidth@{\the\dimexpr\ht\z@+\dp\z@-\dimen@\relax}%
  \dimen@=.353553\dimen@
  \edef\grayinset@{\the\dimen@}%
  \dimen@=\graylinewidth@\relax
  \dimen@=\grayproductstroke@\dimen@
  \edef\graylinewidth@{\the\dimen@}%
  \vcenter{\hbox{\scalebox{\grayproductscale@}{%
    \begin{tikzpicture}[baseline=(frame.base),arrows=-,
        line width=\graylinewidth@,line cap=round,line join=round]
      \node[inner sep=0pt,outer sep=0pt] (frame) {\phantom{\copy\z@}};
      \ifnum#2=3\relax
        \fill[overlay,black!25]
          ([xshift=-\grayhalfside@,yshift=-\grayhalfside@]frame.center)
          rectangle
          ([xshift=\grayhalfside@,yshift=\grayhalfside@]frame.center);
      \fi
      \draw[overlay]
        ([xshift=-\grayhalfside@,yshift=-\grayhalfside@]frame.center)
        rectangle
        ([xshift=\grayhalfside@,yshift=\grayhalfside@]frame.center);
      \ifcase#2\relax
        \draw[overlay]
          ([xshift=-\grayinset@,yshift=-\grayinset@]frame.center) --
          ([xshift=\grayinset@,yshift=\grayinset@]frame.center)
          ([xshift=-\grayinset@,yshift=\grayinset@]frame.center) --
          ([xshift=\grayinset@,yshift=-\grayinset@]frame.center);
      \or
        \draw[overlay]
          ([xshift=-\grayinset@,yshift=-\grayinset@]frame.center) --
          ([yshift=\grayinset@]frame.center) --
          ([xshift=\grayinset@,yshift=-\grayinset@]frame.center);
      \else
        \draw[overlay]
          ([xshift=-\grayhalfside@,yshift=-\grayhalfside@]frame.center) --
          ([xshift=\grayhalfside@,yshift=\grayhalfside@]frame.center);
      \fi
    \end{tikzpicture}%
  }}}%
  \endgroup
}
\makeatother
\input{ubbm.fd}
\DeclareFontShape{U}{bbm}{m}{n}{
  <5><6><7><8><9><10><12> gen * bbm
  <5.5> bbm5
  <10.95> bbm10
  <14.4> bbm12
  <17.28><20.74><24.88> bbm17}{}

\AtBeginDocument{%
  \setlength{\parindent}{0pt}%
  \setlength{\parskip}{.25\baselineskip plus .05\baselineskip}%
  \raggedbottom
}
\setlist{listparindent=0pt,parsep=.25\baselineskip plus .05\baselineskip}
\patchcmd{\para}{.62\baselineskip}{.37\baselineskip}{}{%
  \PackageError{grouplike-part}{Could not adjust numbered paragraph spacing}{}}

\hypersetup{pdftitle={The grouplike part of a stable oriented category},pdfauthor={Alexander Zahrer}}
\title{The grouplike part of a stable oriented category}
\author[Alexander Zahrer]{Alexander Zahrer\\Tallinn University of Technology}
\date{}

\begin{document}
\pagestyle{plain}
\begin{abstract}
Stable oriented categories are Gray-enriched analogues of stable
\((\infty,1)\)-categories: their morphism objects are
\((\infty,\infty)\)-categories, and their morphisms can be added but,
in general, not subtracted. What happens where subtraction is
possible? We land back in ordinary stable homotopy theory: the
grouplike objects, those whose identity morphisms have additive inverses, form
the largest full oriented subcategory arising from a stable
\((\infty,1)\)-category, and morphism objects into or out of them are
spaces. Among categorical spectra, they are exactly the ordinary
spectra. When the grouplike inclusion has both oriented adjoints, as in the
presentable case, we obtain a recollement. The glueing functor from the
complementary part to the grouplike part presents the category as a lax
limit and, among stable oriented categories and oriented exact functors,
as a lax colimit. The glueing data cannot be discarded. We construct a
countably infinite family of pairwise inequivalent categorical spectra
with equivalent grouplike reflections, Picard spectra and complementary
objects. Exactly one member of this family is decomposable.
In the presentable setting, the grouplike part is given by smashing
localization and its groupless complement by smashing colocalization.
For a rig \(R\), the grouplike part of its derived
oriented category is the unbounded derived category of the additive
group-completion ring \(R^{\mathrm{gp}}\).
\end{abstract}
\maketitle
\clearpage
\setcounter{tocdepth}{3}
\begingroup
\hypersetup{linkcolor=black}
\linespread{1}\selectfont
\fontsize{8.8}{9.8}\selectfont
\setlength{\parskip}{0pt}
\makeatletter
\def\l@section{\@tocline{1}{.20em plus .08em}{1pc}{}{\fontsize{8.8}{9.8}\selectfont\bfseries}}
\def\l@subsection{\@tocline{2}{0pt}{2.5pc}{5pc}{\normalfont\fontsize{8.8}{9.8}\selectfont}}
\def\l@subsubsection{\@tocline{3}{.04em}{4pc}{7pc}{\normalfont\fontsize{8.3}{9.3}\selectfont}}
\makeatother
\enlargethispage{2\baselineskip}
\tableofcontents
\endgroup
\clearpage

\pagestyle{plain}
\setcounter{section}{-1}
\section{Introduction}
\label{sec:introduction}

\theoremstyle{plain}
\newtheorem{introtheorem}{Theorem}
\renewcommand{\theintrotheorem}{\Alph{introtheorem}}

\para Stable homotopy theory comes about when we decide that taking loops ought to be
an invertible operation. More precisely, the abstract setting for this is a stable
\((\infty,1)\)-category: a pointed \((\infty,1)\)-category admitting fibers in which
the loop functor \(\Omega\) is an autoequivalence. Since any object \(X\) in a stable
\((\infty,1)\)-category may be written as \(X\sim\Omega^n\Sigma^nX\) --- with
\(\Sigma\) the inverse suspension operation to looping --- any object \(X\) is
grouplike: mapping spaces into or out of \(X\) carry canonical \(\mathbb
E_\infty\)-group structures.

\para Oriented stable homotopy theory comes about in the same way when, rather than
working with spaces, we work with \emph{oriented spaces}, i.e.
\((\infty,\infty)\)-categories, and ask that oriented loops --- taking endomorphism
categories --- be invertible (see Masuda \cite{MasudaCatSp}, Heine
\cite{HeineStableV2} and Stefanich \cite{StefanichHQS}). We work in the framework of
Heine \cite{HeineStableV2}, based on the oriented category theory developed by Gepner
and Heine \cite{GHOriented}.\footnote{Masuda \cite[Chs.~3--5]{MasudaCatSp} constructs
the tensor product of categorical spectra and studies their stability in the
Gray-enriched setting. See Stefanich \cite[Ch.~13]{StefanichHQS} for an earlier
development of categorical spectra, and \cite[Rem.~3.3.6]{MasudaCatSp} for further
historical attributions.} Let us briefly
recall how these notions arise; more details are in
Appendix~\ref{sec:stable-oriented-categories}.

\para When studying oriented spaces, the cartesian product no longer captures all the
geometry we would like to consider: geometric constructions such as cylinders and
suspensions call for operations that can raise dimension. Thus a natural operation to
consider is the \emph{oriented product}, i.e. the oplax Gray tensor product, a lax
version of the cartesian product which is only presentably \(\mathbb E_1\)-monoidal.
For example, the oriented product of the walking arrow category with itself is the
\(2\)-category obtained by replacing the commutativity of the walking commutative
square with a noninvertible \(2\)-cell. \emph{Oriented categories} are categories
right enriched in oriented spaces with the oriented product \cite[\S3.2]{GHOriented}.

\para From there one arrives at \emph{stable} oriented categories \(\mathcal C\):
those admitting a zero object and left and right oriented fibers and cofibers, and
for which the oriented loop functor is an autoequivalence
\[
\Omega:\mathcal C\xrightarrow{\sim}\mathcal C^{\mathrm{cop}},
\]
understood modulo \(\mathrm{cop}\)-duality
\cite[Def.~5.1.1]{HeineStableV2} (see Paragraph~\ref{par:typed-stable-shifts}
for the type of the shift). Classically, the canonical examples of stable
\((\infty,1)\)-categories are spectra and derived categories of rings. In the
oriented world, the analogous stable oriented categories are
categorical spectra \cite[Cor.~5.2.21]{HeineStableV2} and derived oriented
categories of ordinary rigs, i.e. rings without a requirement of additive
inverses \cite[Rem.~5.4.13]{HeineStableV2}.

\para Any such stable oriented category is canonically semiadditive
\cite[Prop.~5.1.11]{HeineStableV2}: it admits finite enriched biproducts, and its
morphism oriented spaces therefore carry canonical \(\mathbb E_\infty\)-monoid
structures with respect to the cartesian product. These need not be \(\mathbb
E_\infty\)-groups. What happens if we nevertheless ask for additive inverses?

\para The short answer is that we land back in ordinary stable homotopy theory: the
objects whose identity has an additive inverse form a stable \((\infty,1)\)-category
inside \(\mathcal C\) (Theorem~\ref{thm:intro-grouplike-recognition}). When its
inclusion admits both oriented adjoints, as it does in the presentable case, a
recollement reconstructs \(\mathcal C\) from this stable part, a complementary part,
and attaching data (Theorem~\ref{thm:intro-reconstruction}).

\para Internal group objects in oriented spaces, formed with respect to the cartesian
product, are already spaces (Lemma~\ref{lem:internal-groups-are-spaces}). The proof
adapts the argument of Gepner--Groth--Nikolaus \cite[Prop.~8.13]{GGNInfiniteLoop} for
internal commutative group objects in categories.

\para In a stable oriented category, this gives a connection between additive
inverses and the disappearance of noninvertible higher morphisms. We call an object
\(X\) \emph{grouplike} if its identity admits an additive inverse in
\(\pi_0\operatorname{Map}_{\mathcal C}(X,X)\), and write \({}^{\mathrm{gpl}}\mathcal
C\) for the full oriented subcategory of such objects. Write \(\RMor_{\mathcal C}\)
for the morphism oriented spaces of \(\mathcal C\), and \(J\) for the canonical
embedding of \((\infty,1)\)-categories into oriented categories. The following
theorem recognizes grouplike objects and identifies the grouplike part
(Theorems~\ref{thm:grouplike-characterizations}
and~\ref{thm:intrinsic-classical-core}, and
Corollary~\ref{cor:grouplike-maximality}).

\Needspace{10\baselineskip}
\begin{introtheorem}[Grouplike recognition and the stable part]
\label{thm:intro-grouplike-recognition}
Let \(\mathcal C\) be a stable oriented category, with underlying
\((\infty,1)\)-category \(\mathcal C_0\), and let \(X\in\mathcal C\). The following
conditions are equivalent:

\begin{enumerate}[label=\textup{(\roman*)},leftmargin=2.3em,itemsep=0pt,topsep=3pt]
\item \(X\) is grouplike.
\item \(\RMor_{\mathcal C}(X,\Sigma X)\) is a space.
\item The left oriented fiber of \(\mathrm{id}_X\) is zero.
\end{enumerate}

In the last condition, left may be replaced by right, and fiber by cofiber. Moreover,
\(\RMor_{\mathcal C}(X,Y)\) is a space whenever either argument is grouplike.

The underlying category \({}^{\mathrm{gpl}}\mathcal C_0\) is stable, and
\[
{}^{\mathrm{gpl}}\mathcal C\sim J({}^{\mathrm{gpl}}\mathcal C_0).
\]
Every full oriented subcategory of \(\mathcal C\) arising from a stable
\((\infty,1)\)-category is contained in \({}^{\mathrm{gpl}}\mathcal C\).
\end{introtheorem}

\para In particular, when every object is grouplike, we recover exactly the usual
stable \((\infty,1)\)-category setting. The next question is how the grouplike part
sits inside the whole oriented category, and what information allows us to recover
\(\mathcal C\) from it and a complementary part. The required adjoints exist whenever
\(\mathcal C\) admits both grouplike loops and grouplike suspensions, i.e. the
objects
\[
{}^{\mathrm{gpl}}\Omega X\colonsim0\times_X0,
\qquad
{}^{\mathrm{gpl}}\Sigma X\colonsim0+_X0
\]
formed in its underlying category. In particular, they exist for every presentable
stable oriented category (Theorem~\ref{thm:classical-adjoints}). The recollement and
reconstruction are as follows (Theorems~\ref{thm:grouplike-quotient}
and~\ref{thm:grouplike-reconstruction}).

\Needspace{5\baselineskip}
\begin{introtheorem}[Recollement and reconstruction]
\label{thm:intro-reconstruction}
Let \(\mathcal C\) be a stable oriented category, and suppose that the inclusion
\(i_*:{}^{\mathrm{gpl}}\mathcal C\hookrightarrow\mathcal C\) admits oriented adjoints
\(i^*\dashv i_*\dashv i^!\). Then \(\ker i^*\) is a stable
oriented category whose inclusion \(j_!\) extends to an oriented adjoint triple
\(j_!\dashv j^*\dashv j_*\). Put
\(T\colonsim i^*j_*:\ker i^*\to{}^{\mathrm{gpl}}\mathcal C\).
There is an equivalence of oriented categories between \(\mathcal C\) and the
category of triples
\[
(A,d,u:A\longrightarrow T(d)),\qquad
A\in{}^{\mathrm{gpl}}\mathcal C,\quad d\in\ker i^*.
\]
The equivalence sends \(X\) to \((i^*X,j^*X,i^*\lambda_X)\), where
\(\lambda_X:X\to j_*j^*X\) is the unit. Its inverse sends \((A,d,u)\) to the pullback
\[
i_*A\times_{i_*T(d)}j_*d,
\]
using \(i_*u\) and the reflection unit \(j_*d\to i_*T(d)\).
\end{introtheorem}

\para\label{par:intro-lax-colimit} Another way to understand the above theorem is that in the \((\infty,2)\)-category of stable oriented categories and oriented
exact functors, \(\mathcal C\) is both the lax colimit and the lax limit of the
glueing diagram of \(T\). In fact, it is also the oplax colimit and the oplax limit of
the dual glueing diagram (Section~\ref{subsec:grouplike-reconstruction}).

\para The only grouplike object of \(\ker i^*\) is zero. We call a stable oriented category \emph{groupless} if the space of additively invertible morphisms between any two of its objects is contractible (Definition~\ref{def:groupless}). The complement is groupless precisely
when \(\mathcal C\) admits grouplike loops, as in the presentable case
(Proposition~\ref{prop:groupless-complement-criterion}).
Conversely, for a stable \((\infty,1)\)-category \(\mathcal A\) and a stable oriented category \(\mathcal D\) with no
nonzero grouplike objects, any oriented exact \(T:\mathcal D\to J(\mathcal A)\)
gives a stable oriented category of triples with these two parts and glueing
functor \(T\) (Theorem~\ref{thm:grouplike-converse}).

\para We can now ask how much the attachment matters. The two parts simply form a
product if and only if \(T\sim0\) (Corollary~\ref{cor:grouplike-splitting}). This
fails for categorical spectra, whose grouplike objects are exactly the ordinary
spectra, with reflection \(\tau_0\) and coreflection \(\operatorname{pic}\)
(Proposition~\ref{prop:catsp-intrinsic-classical-core} and
Corollary~\ref{cor:categorical-spectra-nonsplitting}). Moreover, the
reflection \(\tau_0X\), the coreflection \(\operatorname{pic}X\) and the
complementary object \(j^*X\) do not determine \(X\). In the coordinates
\((A,d,u)\) of Theorem~\ref{thm:intro-reconstruction}, the Picard spectrum is
\(\operatorname{pic}X\sim\operatorname{fib}(u:A\to T(d))\).

\para Let \(\mathrm H\mathbb N\colonsim B^\infty\mathbb N\) be the
categorical spectrum of the discrete additive monoid \(\mathbb N\), whose
grouplike reflection is \(\mathrm H\mathbb Z\). Then
\(j_*j^*\mathrm H\mathbb N\sim\mathrm H\mathbb N\) and
\(T(j^*\mathrm H\mathbb N)\sim\mathrm H\mathbb Z\). The object
\(j_!j^*\mathrm H\mathbb N\) is the fiber of the reflection unit
\(\mathrm H\mathbb N\to\mathrm H\mathbb Z\)
(Example~\ref{ex:classical-approximations-differ} and
Theorem~\ref{thm:grouplike-quotient}).
We prove the following theorem as part of Proposition~\ref{prop:attaching-maps-decomposability}.

\Needspace{10\baselineskip}
\begin{introtheorem}[Attaching maps and decomposability]
\label{thm:intro-attachment}
In the coordinates of Theorem~\ref{thm:intro-reconstruction}, consider the
categorical spectra
\[
\begin{aligned}
X_\Delta &\longleftrightarrow
  \bigl(\mathrm H\mathbb Z,\,j^*\mathrm H\mathbb N\oplus j^*\mathrm H\mathbb N,\,
    \mathrm H\mathbb Z\xrightarrow{(\id,\id)}
    \mathrm H\mathbb Z\oplus\mathrm H\mathbb Z\bigr),\\
X_{\mathrm{split}} &\longleftrightarrow
  \bigl(\mathrm H\mathbb Z,\,j^*\mathrm H\mathbb N\oplus j^*\mathrm H\mathbb N,\,
    \mathrm H\mathbb Z\xrightarrow{(\id,0)}
    \mathrm H\mathbb Z\oplus\mathrm H\mathbb Z\bigr).
\end{aligned}
\]
Both have grouplike reflection \(\mathrm H\mathbb Z\), Picard spectrum
\(\Omega\mathrm H\mathbb Z\) and complementary object
\(j^*\mathrm H\mathbb N\oplus j^*\mathrm H\mathbb N\).
However,
\[
X_\Delta\sim\mathrm H\mathbb N\times_{\mathrm H\mathbb Z}\mathrm H\mathbb N
\qquad\text{and}\qquad
X_{\mathrm{split}}\sim\mathrm H\mathbb N\oplus j_!j^*\mathrm H\mathbb N
\]
are not equivalent: \(X_\Delta\) is not a biproduct of two nonzero objects,
whereas both summands of \(X_{\mathrm{split}}\) are nonzero.
\end{introtheorem}

\para More generally, taking \(u_r=(\id,r\,\id)\) as attaching map for
\(r\geq0\) gives a countably infinite family of pairwise inequivalent
categorical spectra \(X_r\) with the same three invariants. We recover
\(X_0=X_{\mathrm{split}}\) and \(X_1=X_\Delta\). Only \(X_0\) is decomposable.
Proposition~\ref{prop:attaching-maps-decomposability} computes the mapping
spaces between all members of this family.

\para The shear \((x,y)\mapsto(x,x+y)\) of
\(\mathrm H\mathbb Z\oplus\mathrm H\mathbb Z\) carries \((\id,0)\) to
\((\id,\id)\). It is the image under \(T\) of the shear of
\(j^*\mathrm H\mathbb N\oplus j^*\mathrm H\mathbb N\), which itself is not invertible
because \(j^*\mathrm H\mathbb N\) is not grouplike
(Paragraph~\ref{par:attaching-maps-shear}).

\para In the presentable case, we can obtain both parts of the recollement in
Theorem~\ref{thm:intro-reconstruction} by extension of scalars. Every presentable
stable oriented category is a right module over the category \(\CatSp\) of
categorical spectra \cite[Cor.~5.3.18(5)]{HeineStableV2}. Writing \(\Sp\) for the
category of ordinary spectra, we obtain the following result
(Proposition~\ref{prop:presentable-grouplessification}).

\Needspace{7\baselineskip}
\begin{introtheorem}[Smashing localization and colocalization]
\label{thm:intro-smashing}
Let \(\mathcal C\) be a presentable stable oriented category. Then
\[
{}^{\mathrm{gpl}}\mathcal C\sim\mathcal C\otimes_{\CatSp}\Sp,
\qquad
\ker i^*\sim\mathcal C\otimes_{\CatSp}\ker\tau_0.
\]
The assignment \(\mathcal C\mapsto{}^{\mathrm{gpl}}\mathcal C\) is a smashing
localization onto presentable stable categories and
\(\mathcal C\mapsto\ker i^*\) a smashing colocalization onto groupless
presentable stable oriented categories.
\end{introtheorem}

\para For the action \(\boxwedge\) of \(\CatSp\) on \(\mathcal C\), we have
\(i_*i^*X\sim X\boxwedge\mathbb S\) and \(j_!j^*X\sim X\boxwedge\mathbb K\), with
right adjoints the cotensors \(X^{\mathbb S}\) and \(X^{\mathbb K}\)
(Theorem~\ref{thm:presentable-smashing-formulas}). Here \(\mathbb S\) is the sphere spectrum
and \(\mathbb K\) the fiber of the map from the categorical sphere spectrum
\(\mathbb F\) to \(\mathbb S\).

\para Finally, let \(A\) be a categorical rig spectrum. The grouplike part of its
derived oriented category consists of left \(\tau_0A\)-modules in ordinary spectra
(Theorem~\ref{thm:classical-module-core}). The groupless complement is the category
of left \(j^*A\)-modules in \(\mathbb S\)-acyclic categorical spectra, where
\(j^*A\sim A\boxwedge\mathbb K\) (Corollary~\ref{cor:acyclic-module-coefficients}).
For an ordinary rig
\(R\), the grouplike part is the unbounded derived category of modules over its
additive group-completion ring \(R^{\mathrm{gp}}\)
(Corollary~\ref{cor:ordinary-rig-group-completion}): for \(R=\mathbb N\) it is the
derived category of abelian groups, whereas for the Boolean rig it is zero.

\para Let us indicate how this relates to existing work: For categorical spectra,
Stefanich observed that the inclusion of ordinary spectra has adjoints on both
sides \cite[Rem.~13.3.2]{StefanichHQS}. In a stable \((\infty,1)\)-category, a
full stable subcategory whose inclusion has both adjoints determines a
recollement \cite[Prop.~A.8.20]{LurieHA}.
In proving Theorem~\ref{thm:intro-reconstruction} we adapt Barwick and
Glasman's construction of a recollement from a reflective and coreflective
full subcategory \cite[Lems.~2, 5 and Prop.~7]{BarwickGlasmanRecollements}.
In the stable case, Barwick and Glasman
\cite[Lem.~9]{BarwickGlasmanRecollements} recover \(X\) from the counit
\(\epsilon_X:i_*i^!X\to X\) by taking the cofiber of the canonical map
\[
\operatorname{fib}(\epsilon_X)\longrightarrow i_*i^!X.
\]
In our setting, whenever grouplike loops exist, this ordinary fiber
vanishes (Remark~\ref{prop:grouplike-adjoint-zero-fiber}), so the construction
recovers only the grouplike coreflection of \(X\). Our reconstruction
proceeds via the fracture square \cite[Lem.~3]{BarwickGlasmanRecollements},
which we show to be an enriched conical pullback
(Proposition~\ref{prop:grouplike-reconstruction-square}).
On underlying categories, our triples \((A,d,u:A\to T(d))\)
have the same arrow-category presentation as Shah's reconstruction for
left-exact recollements \cite[Cor.~2.12]{ShahRecollements}. Our glueing
functor, however, is only oriented exact and can fail to preserve ordinary
loops (Propositions~\ref{prop:groupless-criteria}
and~\ref{prop:categorical-complementary-unit}).
For an exact functor between stable \((\infty,1)\)-categories, the agreement
of its lax limit and lax colimit follows from Christ--Dyckerhoff--Walde's
finite lax additivity \cite[Ex.~5.7 and \S5.1]{CDWLaxAdditivity}.\footnote{Christ--Dyckerhoff--Walde
call this weighted limit with attaching arrows \(A\to T(d)\) an oplax limit and the
corresponding weighted colimit an oplax colimit.}

\para These results originally formed part of a draft of a forthcoming paper on
\(t\)-structures on stable oriented categories.

\para The background on oriented categories and their stable homotopy theory is
recalled in Appendix~\ref{sec:stable-oriented-categories}.
Appendix~\ref{sec:monoidal-algebras-modules} collects the module-localization results
used in the derived setting.
\begingroup
\Needspace{8\baselineskip}
\section*{Notation, conventions, and tool use}
\makeatletter\let\@currentlabel\@empty\makeatother
\label{sec:notation-conventions}

\raggedbottom
\setcounter{paragraph}{0}
\renewcommand{\theparagraph}{N.\arabic{paragraph}}
\renewcommand{\theHparagraph}{notation.\arabic{paragraph}}
\patchcmd{\para}{\Needspace{4\baselineskip}}{\Needspace{3\baselineskip}}{}{%
  \PackageError{grouplike-part}{Could not adjust convention paragraph spacing}{}}

\para\label{par:notation-reading-guide}\label{par:notation-background}\emph{Background and references.}
Appendix~\ref{sec:stable-oriented-categories} recalls oriented categories,
oriented fibers and cofibers, and stability.
Subsection~\ref{subsec:categorical-spectra-generalities} recalls categorical spectra.

\para\label{par:notation-categories}\emph{Categories.}
From now on, including in the appendices, we follow Gepner--Heine
\cite[Sec.~1.8]{GHOriented} in suppressing the usual \(\infty\)-prefix:
by a \emph{category} we shall mean an \((\infty,1)\)-category.
A \emph{classical category} means a \((1,1)\)-category,
i.e.\ a category enriched in sets rather than spaces.  By an
\emph{\(n\)-category} we shall mean an \((\infty,n)\)-category,
and by an \emph{\(\infty\)-category} an
\((\infty,\infty)\)-category.  We use \emph{space} for a category
with all morphisms invertible.  We write \(\mathcal S\) for the large
category of small spaces, and \(\mathrm{Cat}\) and \(\inftycat\) for the
large categories of small categories and small \(\infty\)-categories,
respectively.
All categories and enrichments are univalent unless explicitly called
\emph{nonunivalent}, meaning that univalence is not imposed.
Full subcategories are understood to be closed under equivalence.
We write \(\sim\) for equivalences, including isomorphisms in a
category, and \(\colonsim\) for definitions.

\para\label{par:notation-enrichment}\emph{Enrichment.}
We write \(\boxtimes\) for the oplax Gray tensor product, following
the conventions of Gepner--Heine \cite[Sec.~3.1]{GHOriented}.
We use \emph{oriented}, \emph{antioriented}, and \emph{bioriented}
for categories with, respectively, right enrichment, left enrichment,
and bienrichment over \((\inftycat,\boxtimes)\), in the sense of
\cite[Defs.~2.1.16 and~3.2.1]{GHOriented}.
Their categories are \(\OrCat\), \(\AntiOrCat\), and
\(\BiOrCat\).  We write \(\mathcal C_0\) for the underlying category,
\(\operatorname{Map}_{\mathcal C}\) for its mapping spaces, and \(\Mor\) for morphism
\(\infty\)-categories; the right and left enriched morphism objects
are \(\RMor\) and \(\operatorname{LMor}\).  In particular,
\(\operatorname{Map}_{\mathcal C}(X,Y)\sim
\RMor_{\mathcal C}(X,Y)^{\simeq}\), where \((-)^{\simeq}\) denotes
the maximal subspace.  An oriented adjunction induces equivalences
of right morphism objects; the other variants use the corresponding
enrichment.  A left or right adjoint to a full inclusion is called
a \emph{reflection} or \emph{coreflection}, respectively.

\para\label{par:notation-dualities}\emph{Dualities.}
The dualities \((-)^{\mathrm{op}}\) and \((-)^{\mathrm{co}}\) on
\(\infty\)-categories reverse morphisms in positive odd and even
dimensions, respectively, and are antimonoidal involutions for
\(\boxtimes\) \cite[Def.~3.2.9 and Prop.~3.2.22]{HeineStableV2}.
The autoinvolution \((-)^{\mathrm{cop}}\) of \(\OrCat\) and \(\BiOrCat\)
applies their monoidal composite \((-)^{\mathrm{coop}}\) only to the right
morphism objects \(\RMor_{\mathcal C}(X,Y)\), transporting composition
\cite[Not.~4.2.23]{HeineStableV2}.
The left superscript \({}^{\mathrm{cop}}\mathcal C\) does the same
for the left morphism objects.  Both preserve the underlying category \(\mathcal C_0\).

\para\label{par:notation-stability}\label{par:notation-shifts}\emph{Stability and shifts.}
A \emph{reduced} oriented category is an oriented category that has an enriched zero object.  It is
\emph{stable} if it admits oriented fibers and cofibers and its
oriented loop functor
\(\Omega:\mathcal C\to\mathcal C^{\mathrm{cop}}\) is an equivalence,
with inverse \(\Sigma\).
Ordinary limits and colimits, including unadorned pullbacks and
pushouts, are formed in the underlying category.  The underlying
category of a stable oriented category need not be stable.
For \(n\in\mathbb Z\), \((-)^{\mathrm{cop}^{n}}\) is the identity for
even \(n\) and \((-)^{\mathrm{cop}}\) for odd \(n\)
(see Paragraph~\ref{par:enriched-opposition}).
For stable \(\mathcal C\), the shift is an equivalence
\(\Sigma^n:\mathcal C^{\mathrm{cop}^{n}}\xrightarrow{\ \sim\ }\mathcal C\)
(see Paragraph~\ref{par:typed-stable-shifts}).
Full subcategories are shifted objectwise.

\para\label{par:notation-additivity}\emph{Stable categories and additivity.}
The canonical embedding \(J:\mathrm{Cat}\hookrightarrow\OrCat\)
regards mapping spaces as morphism \(\infty\)-categories; it sends
stable categories to stable oriented categories
(Paragraph~\ref{par:classical-space-enrichment}).
We call a reduced enrichment \emph{semiadditive} if it has finite
enriched biproducts. Its underlying category is then semiadditive
in the usual sense; additive inverses are not required.

\para\label{par:notation-grouplike-shifts}\emph{Grouplike loops and suspensions.}
For a pointed object \(K\) of a category with finite limits,
\({}^{\mathrm{gpl}}\Omega K\colonsim *\times_K*\) denotes its ordinary
loop object.  In a category with a zero object, we write
\({}^{\mathrm{gpl}}\Omega X\colonsim0\times_X0\) and
\({}^{\mathrm{gpl}}\Sigma X\colonsim0+_X0\) for ordinary loops and
suspensions whenever they exist.  These constructions are formed in
the underlying category; the grouplike terminology refers to their
values in the stable oriented setting.  We reserve \(\Omega\) and
\(\Sigma\) for the oriented shifts.
For a pointed \(\infty\)-category \(K\), \(\Omega K\) is the
\(\infty\)-category of all endomorphisms of its basepoint, whereas
\({}^{\mathrm{gpl}}\Omega K\) is the space of its invertible
endomorphisms.

\Needspace{7\baselineskip}
\begingroup
\makeatletter
\let\@tocwrite\@gobbletwo 
\makeatother
\subsection*{Acknowledgements}
\endgroup
\begingroup
\setcounter{paragraph}{0}
\renewcommand{\theparagraph}{A.\arabic{paragraph}}
\renewcommand{\theHparagraph}{acknowledgements.\arabic{paragraph}}
\para\label{par:acknowledgements}
I thank Hadrian Heine for answering my questions and discussing
his work with me.
I am grateful to my supervisor, Amar Hadzihasanovic, for his support and
for the freedom he gives me to pursue my mathematical interests.
I also thank the members of the Discord server \emph{Sheafified hell}
for many discussions about higher categories and all things oriented.
\par
\endgroup
\addvspace{\baselineskip}
\begingroup
\makeatletter
\let\@tocwrite\@gobbletwo 
\makeatother
\subsection*{Tool use}
\endgroup
\begingroup
\setcounter{paragraph}{0}
\renewcommand{\theparagraph}{T.\arabic{paragraph}}
\renewcommand{\theHparagraph}{tooluse.\arabic{paragraph}}
\para\label{par:tool-use-author} I directed the research and contributed
mathematical ideas, constructions, and proofs. The material was developed
further in repeated exchanges with large language models (LLMs): I posed
questions and supplied ideas and corrections;
the models proposed statements, constructions and candidate proofs, and
looked for counterexamples and gaps.

\para\label{par:tool-use-assistance} LLMs also assisted with literature
searches, with examining sources, with organizing the exposition, and with
drafting and editing the text, including proofs.

\para\label{par:tool-use-responsibility} I verified every proof myself and take full responsibility for the mathematical
content and presentation.
\par
\endgroup
\par
\endgroup
\clearpage
\section{Recognizing grouplike objects}
\label{sec:grouplike-objects}

\subsection{Characterizations of grouplike objects}
\label{subsec:grouplike-characterizations}

\para Let \(\mathcal C\) be a stable oriented category, with
underlying category \(\mathcal C_0\).  Finite enriched biproducts
in \(\mathcal{C}\) (these exist by
Lemma~\ref{lem:stable-enriched-biproducts}) give each mapping space
\(\operatorname{Map}_{\C}(X,Y)\sim\RMor_{\mathcal C}(X,Y)^{\simeq}\)
a canonical \(\mathbb{E}_\infty\)-monoid structure.  Its addition
is induced by the fold map \(Y\oplus Y\to Y\), and its unit is
the zero morphism.  Moreover, composition is bilinear: precomposition
and postcomposition preserve these \(\mathbb{E}_\infty\)-monoid
structures.

\begin{definition}[Grouplike objects]
\label{def:classical-object}
Let \(\mathcal C\) be a stable oriented category.
\begin{itemize}
    \item An object \(X\in\mathcal C\) is \emph{grouplike} if
\([\id_X]\) has an additive inverse in
\(\pi_0\operatorname{Map}(X,X)\);
    \item Write \({}^{\mathrm{gpl}}\C\) for the full oriented subcategory on the
grouplike objects, with embedding \(i_*:{}^{\mathrm{gpl}}\C\hookrightarrow\mathcal C\).
\end{itemize}
\end{definition}

\begin{theorem}[Grouplike recognition]
\label{thm:grouplike-characterizations}
\label{lem:classical-shear}
\label{cor:classical-morphism-test}
Let \(\mathcal C\) be a stable oriented category and let
\(X\in\mathcal C\).  The following conditions are equivalent:
\begin{enumerate}[label=\textup{(\roman*)},leftmargin=2.3em]
\item \(X\) is grouplike.
\item The shear
\(s_X\colonsim \left(\begin{smallmatrix}1&0\\1&1\end{smallmatrix}\right)
:X\oplus X\to X\oplus X\) is an isomorphism.
\item \(\operatorname{Map}(T,X)\) is grouplike for every \(T\).
\item \(\operatorname{Map}(X,T)\) is grouplike for every \(T\).
\item \(\RMor(X,\Sigma X)\) is a space.
\item The left \textup{(}equivalently, the right\textup{)} oriented
fiber of \(\id_X\) is zero.
\item The left \textup{(}equivalently, the right\textup{)} oriented
cofiber of \(\id_X\) is zero.
\end{enumerate}
Moreover, \(\RMor(X,Y)\) is a
space whenever either argument is grouplike.
\end{theorem}

\para The proof uses the following two lemmas.  The first explains why
internal group structures force morphism objects to be spaces.
The second identifies composition of endomorphisms of zero
with biproduct addition.

\begin{lemma}[Internal groups are spaces]
\label{lem:internal-groups-are-spaces}
Let \(1\leq n\leq\infty\).  The embedding of spaces induces an
equivalence
\[
\operatorname{Grp}_{\mathbb E_n}(\mathcal S)
\xrightarrow{\ \sim\ }
\operatorname{Grp}_{\mathbb E_n}(\inftycat).
\]
Here group objects are formed with respect to the cartesian product.
\end{lemma}

\begin{proof}
For group objects in classical categories, Brown and Spencer
\cite[\S1, p.~297]{BrownSpencerGGroupoids} give the inverse formula below
and credit Duskin with the observation that every such category is a
groupoid. Gepner--Groth--Nikolaus treat commutative group objects in
categories \cite[Prop.~8.13]{GGNInfiniteLoop}. We adapt their argument
to \(\mathbb E_n\)-groups and iterate it on morphism
\(\infty\)-categories. Let
\(G\in\operatorname{Grp}_{\mathbb E_n}(\inftycat)\).
Write \(+\), \(-\), and \(e\) for its addition functor, additive
inversion functor, and unit.

First, let \(f:x\to y\) be a \(1\)-morphism.  Using the
unit and inverse equivalences, define
\[
g\colon y\sim x-x+y
\xrightarrow{\ \mathrm{id}_x-f+\mathrm{id}_y\ }
x-y+y\sim x,
\]
where \(-f\) is the image of \(f\) under additive inversion.
Functoriality of addition, together with
\(f\sim\mathrm{id}_x-\mathrm{id}_x+f\) and
\(f\sim f-\mathrm{id}_y+\mathrm{id}_y\), gives
\[
\begin{aligned}
g\circ f&\sim\mathrm{id}_x-f+f\sim\mathrm{id}_x,\\
f\circ g&\sim f-f+\mathrm{id}_y\sim\mathrm{id}_y.
\end{aligned}
\]
Thus every \(1\)-morphism in \(G\) is invertible.

To treat higher cells, point \(G\) at \(e\).  The \(\mathbb{E}_n\)-group
operations preserve this point, and the endomorphism functor
\((G,e)\mapsto\Omega_eG\sim\operatorname{Mor}_G(e,e)\) preserves finite
products.  Hence \(\Omega_eG\) is again an internal \(\mathbb E_n\)-group,
with unit \(\mathrm{id}_e\).  For every nonempty
\(\operatorname{Mor}_G(x,y)\), choose a \(1\)-morphism \(f:x\to y\).
Postcomposition with \(f^{-1}\), followed by translation by \(-x\),
gives equivalences
\[
\operatorname{Mor}_G(x,y)
\sim\operatorname{Mor}_G(x,x)
\sim\Omega_eG.
\]

Thus every nonempty \(\operatorname{Mor}_G(x,y)\) is equivalent to an
internal \(\mathbb E_n\)-group, so all its \(1\)-morphisms are invertible.
Repeating the
argument shows that every positive-dimensional cell of \(G\) is
invertible, so \(G\) is a space.
\end{proof}

\para Let \(\mathcal C\) be a stable oriented category and \(X\in\mathcal C\).
The \emph{grouplike loop} and \emph{grouplike suspension} of \(X\) are
\[
{}^{\mathrm{gpl}}\Omega X\colonsim 0\times_X0,
\qquad {}^{\mathrm{gpl}}\Sigma X\colonsim 0+_X0,
\]
formed in the underlying category \(\mathcal C_0\), whenever they exist.

\para For a commutative monoid space \(N\), write \(N^\times\)
for the union of its additively invertible components.

\begin{lemma}
\label{lem:composition-is-addition}
Let \(\mathcal C\) be a stable oriented category and let
\(T,X\in\mathcal C\).  The universal property of the oriented loop
object \(\Omega\Sigma X\sim X\) gives an equivalence
\[
\RMor(T,X)\sim\Omega\RMor(T,\Sigma X).
\]
After taking cores, composition of endomorphisms of zero on the right
corresponds to biproduct addition on \(\operatorname{Map}(T,X)\) on the left.  Consequently there is a natural equivalence
\begin{equation}
\label{eq:additive-units-and-loops}
\operatorname{Map}(T,X)^\times
\sim{}^{\mathrm{gpl}}\Omega\operatorname{Map}(T,\Sigma X),
\end{equation}
where the mapping space is pointed at the zero morphism.
\end{lemma}

\begin{proof}
Fix \(X\).  For every \(T\), taking cores of the oriented
endomorphism equivalence gives
\[
\operatorname{Map}(T,X)
\sim\bigl(\Omega\RMor(T,\Sigma X)\bigr)^{\simeq}
\]
The right-hand side is the space of all endomorphisms of zero in
\(\RMor(T,\Sigma X)\). As in the proof of Heine's semiadditivity
result \cite[Prop.~5.1.11]{HeineStableV2}, composition gives this
space a unital \(\mathbb E_1\)-monoid structure, naturally in \(T\).
Since the left-hand side is represented by \(X\), Yoneda gives a
unital \(\mathbb E_1\)-monoid structure on \(X\) in the cartesian
monoidal category \(\mathcal C_0\).

Since \(\mathcal C_0\) is semiadditive, its cartesian monoidal
structure is also cocartesian, so the forgetful functor
\[
\operatorname{Mon}_{\mathbb E_1}(\mathcal C_0)\longrightarrow\mathcal C_0
\]
is an equivalence \cite[Prop.~2.4.3.9]{LurieHA}.
Thus the monoid structure induced by composition agrees with the
canonical one on \(X\) given by biproduct addition.

To identify the additive units, consider the natural comparison
\[
{}^{\mathrm{gpl}}\Omega\bigl(\RMor(T,\Sigma X)^{\simeq}\bigr)
\hookrightarrow
\bigl(\Omega\RMor(T,\Sigma X)\bigr)^{\simeq}
\sim\operatorname{Map}(T,X).
\]
The target is the space of all endomorphisms of zero in
\(\RMor(T,\Sigma X)\): taking the full core after forming
endomorphisms retains all of them as objects.  The source is the
union of those components consisting of invertible endomorphisms.
By the identification of composition with addition just proved,
these are precisely the additively invertible components of
\(\operatorname{Map}(T,X)\).  This gives
\eqref{eq:additive-units-and-loops}, with its inclusion into
\(\operatorname{Map}(T,X)\).
\end{proof}

\begin{proof}[Proof of Theorem~\ref{thm:grouplike-characterizations}]
The equivalence of \textup{(ii)}, \textup{(iii)}, and \textup{(iv)}
follows from the shear criterion for grouplikeness and the Yoneda
lemma, applied to \(\mathcal C_0\) and \(\mathcal C_0^{\mathrm{op}}\).
Taking \(T=X\) in \textup{(iii)} gives \textup{(i)}.
If \textup{(i)} holds, choose an endomorphism \(a:X\to X\)
with \(\id_X+a\sim0\).  Then
\[
s_X^{-1}=\begin{pmatrix}1&0\\a&1\end{pmatrix},
\]
proving \textup{(i)}\(\Rightarrow\)\textup{(ii)}.
The map \(s_X\) is the shear map of the canonical commutative
monoid structure on \(X\) in \(\mathcal C_0\).  Thus condition
\textup{(ii)} says precisely that \(X\) is a commutative group
object \cite[Prop.~1.1(iii)]{GGNInfiniteLoop}.
The shear criterion also shows that functors preserving finite biproducts preserve
grouplike objects, and reflect them if conservative.  In particular,
oriented shifts preserve and reflect grouplikeness.

The enriched biproducts make \(\RMor(T,-)\) and \(\RMor(-,T)\)
preserve finite products on \(\mathcal C_0\) and
\(\mathcal C_0^{\mathrm{op}}\), respectively.  A grouplike object
is an \(\mathbb E_\infty\)-group in either category.  Thus a morphism
object involving it is an internal commutative group, hence a space
by Lemma~\ref{lem:internal-groups-are-spaces}.  This proves
\textup{(i)}\(\Rightarrow\)\textup{(v)}.  If \textup{(v)} holds,
all endomorphisms of zero in \(\RMor(X,\Sigma X)\) are invertible;
Lemma~\ref{lem:composition-is-addition} then makes \(\id_X\)
additively invertible.

For \textup{(vi)}, fix \(T\in\mathcal C\).  The universal property
of the left oriented fiber of \(\id_X\)
(Subsection~\ref{subsec:oriented-pullbacks}) gives
\[
\RMor\bigl(T,0\opull_X X\bigr)
\sim *\underset{\RMor(T,X)}{\times}
\operatorname{Fun}^{\mathrm{oplax}}(\mathbb D^1,\RMor(T,X)).
\]
If \(X\) is grouplike, \(\RMor(T,X)\) is a space, so this
pullback is contractible.  Hence
\(0\opull_X X\sim0\) by Yoneda.

Conversely, the pasting law for oriented pullbacks
\cite[Lem.~4.3.14]{HeineStableV2} exhibits \(\Omega X\sim 0\opull_X0\)
as the enriched conical pullback of \((0\opull_X X)\to X\leftarrow0\).
If \(0\opull_X X\sim0\), then
\[
\begin{aligned}
\RMor(T,\Omega X)
&\sim \RMor\bigl(T,0\opull_X X\bigr)
   \underset{\RMor(T,X)}{\times}\RMor(T,0)\\
&\sim \RMor(T,0)\underset{\RMor(T,X)}{\times}\RMor(T,0)\\
&\sim *\times_{\RMor(T,X)}*.
\end{aligned}
\]
The last term is the ordinary loop object at the zero morphism
\(T\to0\to X\). As an \(\mathbb E_1\)-group
object, it is a space by Lemma~\ref{lem:internal-groups-are-spaces}.
Taking \(T\colonsim\Omega^2X\) gives \textup{(v)} for \(\Omega^2X\), since
\(\Sigma\Omega^2X\sim\Omega X\). Thus \(X\) is grouplike by shift
invariance. The right oriented fiber is analogous, and \textup{(vii)}
follows by duality.
\end{proof}

\para\label{ex:classical-shifted-test-necessary}
\textbf{Warning.} The shift in \textup{(v)} is essential.  The categorical sphere
spectrum \(\mathbb F\colonsim\Sigma^\infty S^0\in\CatSp\) satisfies
\[
\RMor(\mathbb F,\mathbb F)
\sim\Omega^\infty\mathbb F
\sim\coprod_{n\geq0}B\Sigma_n,
\]
the space of finite sets and bijections, with addition given by
disjoint union.  The first equivalence is induced by the enriched
suspension--evaluation adjunction
\cite[Not.~5.2.11--5.2.12]{HeineStableV2}. For the second, Masuda
identifies the categorical sphere with the infinite delooping of finite
sets and bijections under disjoint union \cite[Def.~3.3.11]{MasudaCatSp}.
Its additive monoid of components is \(\mathbb N\), so
\(\mathbb F\) is not grouplike, although
\(\RMor(\mathbb F,\mathbb F)\) is a space.
More generally, if \(X\) is not grouplike, then
\(\RMor(X,\Sigma^kX)\) is not a \((k-1)\)-category for any
\(k\geq1\).  Otherwise, its \((k-1)\)-fold endomorphism object of
zero would be a space.  Up to the total duality
\((-)^{\mathrm{coop}}\), which does not affect being a space, this
object is \(\RMor(X,\Sigma X)\).
\label{par:uniformly-finite-dimensional-grouplike}

\para Recall that the canonical embedding
\(J\colon\mathrm{Cat}\hookrightarrow\OrCat\) is left adjoint to the
underlying-category functor \((-)_{0}\)
(Paragraph~\ref{par:classical-space-enrichment}). Its counit
\(J(\mathcal E_0)\to\mathcal E\) is the identity on objects and
includes the core of each morphism object into that morphism object.

\begin{proposition}
\label{prop:additive-enriched-collapse}
If a semiadditive oriented category \(\mathcal E\) has additive
underlying category, then \(J(\mathcal E_0)\to\mathcal E\) is
an equivalence.
\end{proposition}

\begin{proof}
Every object is an \(\mathbb E_\infty\)-commutative group object.  Since
\(\RMor(X,-)\) preserves finite products, its values are internal
commutative groups and hence spaces by
Lemma~\ref{lem:internal-groups-are-spaces}. Thus the counit is an equivalence.
\end{proof}

\subsection{The intrinsic stable subcategory}
\label{subsec:intrinsic-classical-core}

\begin{theorem}[Grouplike subcategory]
\label{thm:intrinsic-classical-core}
Let \(\mathcal C\) be a stable oriented category.
Its grouplike subcategory has stable underlying category and
\[
{}^{\mathrm{gpl}}\C\sim J\bigl({}^{\mathrm{gpl}}\C_0\bigr).
\]
It is closed under all existing weighted limits and colimits in
\(\mathcal C\), and under retracts and all existing limits and
colimits in \(\mathcal C_0\).  In particular, it is closed under
left and right oriented fibers and cofibers, and under oriented shifts.
\end{theorem}

\begin{proof}
Let \(\psi:\mathcal I\to\mathcal C\) be a diagram of grouplike
objects admitting a \(W\)-weighted colimit.  Weighted colimits
commute with finite enriched coproducts, so
\[
s_{\operatorname{colim}^{W}\psi}
\sim\operatorname{colim}^{W}(s_\psi)
\]
is an isomorphism, since the pointwise shear \(s_\psi\colon \psi \oplus \psi \to \psi \oplus \psi\) is one.
Thus \(\operatorname{colim}^{W}\psi\) is grouplike by
Theorem~\ref{thm:grouplike-characterizations}.
Weighted limits are dual, and the same argument applies in
\(\mathcal C_0\).  For a retract \(X\xrightarrow{i}Y\xrightarrow{r}X\) with
\(ri\sim\id_X\), an additive inverse \(a\) of \(\id_Y\)
gives an additive inverse \(rai\) of \(\id_X\) by bilinearity.

Oriented fibers and cofibers are weighted limits and colimits
\cite[Prop.~3.5.1]{GHColimits}.
By Theorem~\ref{thm:grouplike-characterizations}, all morphism
objects of \({}^{\mathrm{gpl}}\mathcal C\) are spaces.  This gives the
displayed equivalence, and the oriented fibers and loops of
\({}^{\mathrm{gpl}}\mathcal C\) are the ordinary ones.  Its underlying category is therefore pointed,
admits fibers, and has an invertible loop functor, hence is stable
\cite[Rem.~1.1.2.15, dual]{LurieHA}.
\end{proof}

\begin{corollary}
\label{cor:grouplike-maximality}
Let \(\mathcal C\) be a stable oriented category.
Every full oriented subcategory of \(\mathcal C\) equivalent to
\(J(\mathcal D)\) for a stable category \(\mathcal D\) is contained
in \({}^{\mathrm{gpl}}\mathcal C\).
\end{corollary}

\begin{proof}
The inclusion \(J(\mathcal D)\hookrightarrow\mathcal C\)
preserves zero objects and finite biproducts, since its underlying
functor is fully faithful between semiadditive categories.
It therefore sends the invertible shear maps of \(\mathcal D\)
to invertible shear maps in \(\mathcal C\).  The assertion follows
from Theorem~\ref{thm:grouplike-characterizations}.
\end{proof}

\begin{theorem}[Recognition of stable categories]
\label{thm:stable-oriented-recognition}
\label{subsec:ordinary-stable-recognition}
Let \(\mathcal C\) be a stable oriented category.  The following are
equivalent:
\begin{enumerate}[label=\textup{(\roman*)},leftmargin=2.3em]
\item \(\mathcal C\sim J(\mathcal D)\) for a stable category \(\mathcal D\).
\item \(\mathcal C_0\) is stable.
\item \(\mathcal C_0\) is additive.
\item Every object of \(\mathcal C\) is grouplike.
\end{enumerate}
When these hold, \(J(\mathcal C_0)\to\mathcal C\) is an equivalence.
\end{theorem}

\begin{proof}
The first condition implies the second, which implies the third.
In the semiadditive category \(\mathcal C_0\), additivity means that
every shear map is invertible \cite[Def.~2.6]{GGNInfiniteLoop}.
By Theorem~\ref{thm:grouplike-characterizations} this holds exactly
when every object is grouplike. Theorem~\ref{thm:intrinsic-classical-core}
then gives the first condition and the canonical equivalence.
\end{proof}

\para In particular, a uniform finite bound on the dimensions of
morphism objects forces \(\mathcal C\) to come from a stable
category: if they are all \(n\)-categories, apply
Paragraph~\ref{ex:classical-shifted-test-necessary} with \(k=n+1\).

\subsection{Fibers, cofibers and extensions}
\label{subsec:grouplike-fibers-extensions}

\begin{proposition}
\label{prop:grouplike-base-comparison}
Let \(\mathcal C\) be a stable oriented category and let
\(X\xrightarrow f B\xleftarrow gY\) be a cospan with \(B\) grouplike.
The enriched conical pullback exists, and
\[
X\opull_B Y
\sim X\times_B Y
\sim Y\opull_B X.
\]
Dually, both oriented pushouts of a span over a grouplike object
are enriched conical pushouts.  These are also pullbacks and pushouts
in \(\mathcal C_0\).
\end{proposition}

\begin{proof}
Since \(B\) is grouplike, \(g\) has an additive inverse \(-g\)
in \(\operatorname{Map}(Y,B)\).  Consider the morphism
\[
f\circ\operatorname{p}_X -\;g\circ\operatorname{p}_Y
:X\oplus Y\longrightarrow B,
\]
with \(p_X, p_Y\) the projections \(X \oplus Y \to X, X \oplus Y \to Y\), respectively.
Its left oriented fiber
\(0\opull_B(X\oplus Y)\) exists by stability.

For every \(T\in\mathcal C\), Theorem~\ref{thm:grouplike-characterizations}
makes \(\RMor(T,B)\) a grouplike space.  The universal property
of the left oriented fiber gives
\[
\begin{aligned}
&\RMor\bigl(T,0\opull_B(X\oplus Y)\bigr)\\
&\quad\sim *\underset{\RMor(T,B)}{\times}
\operatorname{Fun}^{\mathrm{oplax}}\bigl(\mathbb D^1,\RMor(T,B)\bigr)
\underset{\RMor(T,B)}{\times}\RMor(T,X\oplus Y)\\
&\quad\sim *\underset{\RMor(T,B)}{\times}\RMor(T,X\oplus Y)\\
&\quad\sim *\underset{\RMor(T,B)}{\times}
\bigl(\RMor(T,X)\times\RMor(T,Y)\bigr)\\
&\quad\sim \RMor(T,X)\underset{\RMor(T,B)}{\times}\RMor(T,Y).
\end{aligned}
\]
The two pullbacks in the first equivalence use evaluation at
\(0\) and \(1\), respectively.  The second equivalence uses the
constant-arrow functor \(\RMor(T,B) \to \operatorname{Fun}^{\mathrm{oplax}}(\mathbb{D}^1, \RMor(T,B))\), which is an equivalence since
\(\RMor(T,B)\) is a space; the third uses the enriched biproduct.
The morphism from \(\RMor(T,X)\times\RMor(T,Y)\) to \(\RMor(T,B)\)
sends a pair \(u:T\to X\), \(v:T\to Y\) to \(f\circ u-g\circ v\).
The last equivalence adds \(g\circ v\) to a path from zero
to \(f\circ u-g\circ v\), yielding a path from \(g\circ v\)
to \(f\circ u\).

These equivalences are natural in \(T\), so
\(0\opull_B(X\oplus Y)\) is the enriched conical pullback of
\(X\xrightarrow f B\xleftarrow gY\).
Again, since \(\RMor(T,B)\) is a space, its constant-arrow functor
is an equivalence; thus the universal properties of both
oriented pullbacks agree with this one.
The pushout assertion follows by duality.
\end{proof}

\begin{lemma}
\label{lem:oriented-pasting-vanishing}
Let \(\mathcal C\) be a stable oriented category and let
\(f:A\to B\) be a morphism.
If a left or right oriented cofiber of \(f\) is zero, then \(A\) is
grouplike.  Dually, if a left or right oriented fiber of \(f\) is
zero, then \(B\) is grouplike.
If \(\mathcal C\) has no nonzero grouplike objects and some left or
right oriented fiber or cofiber of \(f\) is zero, then
\(A\sim B\sim0\).
\end{lemma}

\begin{proof}
Suppose \(0\opush_A B\sim0\).  The pasting law for oriented
pushouts \cite[Lem.~4.3.14, dual]{HeineStableV2} gives
\[
\Sigma A\sim0+_B(0\opush_A B)\sim0+_B0,
\]
where \(+\) denotes an enriched conical pushout.  Hence, for
every \(T\),
\[
\RMor(\Sigma A,T)\sim *\times_{\RMor(B,T)}*
\sim{} ^{\mathrm{gpl}}\Omega\RMor(B,T).
\]
The last term is an ordinary loop object in \(\inftycat\), hence
an \(\mathbb E_1\)-group object.  It is therefore a space by
Lemma~\ref{lem:internal-groups-are-spaces}.
Taking \(T=\Sigma^2A\) in
Theorem~\ref{thm:grouplike-characterizations} shows that \(\Sigma A\),
and hence \(A\), is grouplike.
The right oriented cofiber is treated in the same way; the fiber
assertions are dual.  Finally, suppose there are no nonzero grouplike
objects.  If, say, a cofiber of \(f\) is zero, then \(A\) is grouplike,
so \(A\sim0\); the cofiber is then \(B\), so \(B\sim0\).  The other
cases are the same.
\end{proof}

\begin{proposition}[Extensions]
\label{prop:grouplike-extension-closure}
Let \(\mathcal C\) be a stable oriented category and let
\(F\to X\to B\) be a fiber or cofiber sequence in \(\mathcal C_0\).
If \(F\) and \(B\) are grouplike, then \(X\) is grouplike.
\end{proposition}

\begin{proof}
Suppose \(F\to X\to B\) is a fiber sequence.  Since \(B\) is
grouplike, Proposition~\ref{prop:grouplike-base-comparison} identifies
\(F\sim0\times_B X\) as an enriched conical pullback.
Left oriented identity fibers commute with these pullbacks, by their
universal property.  Thus
\[
0\sim0\opull_F F
\sim0\underset{0\opull_B B}{\times}
\bigl(0\opull_X X\bigr)
\sim0\opull_X X,
\]
where the first and last equivalences use grouplikeness of \(F\)
and \(B\).  Theorem~\ref{thm:grouplike-characterizations} now makes
\(X\) grouplike.  The cofiber assertion is dual.
\end{proof}
\section{Grouplike adjoints and stabilization}
\label{subsec:classical-adjoints}

\subsection{Grouplike loops and suspensions}
\label{subsec:ordinary-loops-units}

\begin{lemma}
\label{lem:grouplike-shift-enrichment}
\label{par:grouplike-loop-enrichment}
Let \(\mathcal C\) be a stable oriented category and \(X\in\mathcal C\).
If \({}^{\mathrm{gpl}}\Omega X\) exists, it is grouplike and its
defining pullback is enriched conical: for every \(T\in\mathcal C\),
\[
\RMor(T,{}^{\mathrm{gpl}}\Omega X)
\sim *\times_{\RMor(T,X)}*.
\]
Dually, if \({}^{\mathrm{gpl}}\Sigma X\) exists, it is grouplike and
its defining pushout is enriched conical:
\[
\RMor({}^{\mathrm{gpl}}\Sigma X,T)
\sim *\times_{\RMor(X,T)}*.
\]
\end{lemma}

\begin{proof}
By Lemma~\ref{lem:composition-is-addition} and
\(\Sigma\Omega X\sim X\), there are natural equivalences of
commutative monoid spaces
\[
\operatorname{Map}(T,{}^{\mathrm{gpl}}\Omega X)
\sim{}^{\mathrm{gpl}}\Omega\operatorname{Map}(T,X)
\sim\operatorname{Map}(T,\Omega X)^\times.
\]
Thus \({}^{\mathrm{gpl}}\Omega X\) is grouplike by
Theorem~\ref{thm:grouplike-characterizations}.

Both sides of the asserted loop comparison are spaces: the left by
Theorem~\ref{thm:grouplike-characterizations}, and the right by
Lemma~\ref{lem:internal-groups-are-spaces}, since it is an ordinary
loop object.  On cores, the comparison is an equivalence by the
ordinary pullback property, hence it is an equivalence itself.
The suspension assertion is dual.
\end{proof}

\para\label{par:grouplike-shift-comparisons}
Let \(\mathcal C\) be a stable oriented category and \(X\in\mathcal C\).
There are canonical comparison maps
\[
c_X:{}^{\mathrm{gpl}}\Omega X\longrightarrow\Omega X,
\qquad
\Sigma X\longrightarrow{}^{\mathrm{gpl}}\Sigma X,
\]
whenever the respective grouplike constructions exist.
The first is induced by viewing the ordinary loop cone as an
oriented cone, and the second is dual.
By Lemma~\ref{lem:composition-is-addition}, for every \(T\in\mathcal C\),
postcomposition with \(c_X\) identifies with
\[
\operatorname{Map}(T,{}^{\mathrm{gpl}}\Omega X)
\sim\operatorname{Map}(T,\Omega X)^\times
\hookrightarrow\operatorname{Map}(T,\Omega X).
\]
The analogous statement for the suspension comparison follows by duality.
\subsection{The two grouplike adjoints}
\label{subsec:grouplike-adjoint-triple}

\begin{theorem}
\label{thm:classical-adjoints}
Let \(\mathcal C\) be a stable oriented category and let
\(i_*:{}^{\mathrm{gpl}}\mathcal C\hookrightarrow\mathcal C\) be the oriented embedding of the grouplike part.
\begin{itemize}
\item If grouplike loops exist for all objects, \(i_*\) has an oriented
right adjoint \(i^!\), given on objects by
\(i^!X\colonsim{}^{\mathrm{gpl}}\Omega\Sigma X\).  Its counit is
\begin{equation}
\label{eq:classical-coreflector}
\epsilon_X:i_*i^!X\xrightarrow{c_{\Sigma X}}\Omega\Sigma X\sim X.
\end{equation}
\item If grouplike suspensions exist for all objects, \(i_*\) has an
oriented left adjoint \(i^*\), given on objects by
\(i^*X\colonsim{}^{\mathrm{gpl}}\Sigma\Omega X\).  Its unit is
\begin{equation}
\label{eq:classical-reflector}
\eta_X:X\sim\Sigma\Omega X\longrightarrow i_*i^*X.
\end{equation}
\end{itemize}
For every \(T,X\in\mathcal C\), postcomposition with \(\epsilon_X\)
and precomposition with \(\eta_X\), respectively, identify with
\begin{equation}
\label{eq:classical-coreflector-units}
\operatorname{Map}(T,i_*i^!X)\sim\operatorname{Map}(T,X)^\times
\hookrightarrow\operatorname{Map}(T,X),
\end{equation}
\begin{equation}
\label{eq:classical-reflector-units}
\operatorname{Map}(i_*i^*X,T)\sim\operatorname{Map}(X,T)^\times
\hookrightarrow\operatorname{Map}(X,T),
\end{equation}
under the corresponding existence hypotheses.
\end{theorem}

\begin{proof}
Assume grouplike loops exist.  Lemma~\ref{lem:grouplike-shift-enrichment}
makes \(i^!X\) grouplike, and
Paragraph~\ref{par:grouplike-shift-comparisons}, applied to \(\Sigma X\),
gives \eqref{eq:classical-coreflector-units}.
For \(A\in{}^{\mathrm{gpl}}\mathcal C\), the space
\(\operatorname{Map}(i_*A,X)\) is grouplike by
Theorem~\ref{thm:grouplike-characterizations}.  Hence postcomposition gives
\[
\RMor(i_*A,i_*i^!X)\xrightarrow{\ \sim\ }\RMor(i_*A,X):
\]
both morphism objects are spaces by the same theorem, so they agree with their cores in \eqref{eq:classical-coreflector-units} with \(T=i_*A\).
These equivalences are enriched natural in \(A\), since they are
induced by postcomposition with \(\epsilon_X\).
Since \(i_*\) is fully faithful, \(i^!X\) therefore represents the
enriched presheaf \(A\mapsto\RMor(i_*A,X)\) on
\({}^{\mathrm{gpl}}\mathcal C\).  Hence the assignment \(X\mapsto i^!X\)
extends to an oriented right adjoint of \(i_*\), with the maps
\(\epsilon_X\) as counit \cite[Prop.~2.1.9]{GHOriented}.  The left adjoint and
\eqref{eq:classical-reflector-units} follow by duality.
\end{proof}

\para\label{par:grouplike-adjoint-comparison}
Suppose that the grouplike inclusion admits oriented adjoints
\(i^*\dashv i_*\dashv i^!\). The composite
\[
i_*i^!X\xrightarrow{\epsilon_X}X\xrightarrow{\eta_X}i_*i^*X
\]
defines a natural comparison \(\sigma:i^!\to i^*\).
Naturality of the unit and counit gives
\begin{equation}
\label{eq:grouplike-adjoint-comparison}
\sigma_X\sim i^*\epsilon_X\sim i^!\eta_X:i^!X\longrightarrow i^*X,
\end{equation}
using \(i^*i_*\sim\id\sim i^!i_*\).

\begin{corollary}
\label{cor:classical-objectwise-recognition}
Let \(\mathcal C\) be a stable oriented category admitting grouplike
loops, and let \(X\in\mathcal C\).  The following are equivalent:
\begin{enumerate}[label=\textup{(\roman*)},leftmargin=2.3em]
\item \(X\) is grouplike.
\item \(\epsilon_X:i_*i^!X\to X\) is an isomorphism.
\item \(c_X:{}^{\mathrm{gpl}}\Omega X\to\Omega X\) is an isomorphism.
\item \(X\) belongs to the essential image of
\({}^{\mathrm{gpl}}\Omega\).
\end{enumerate}
Dually, when grouplike suspensions exist, \(X\) is grouplike if and
only if \(\eta_X:X\to i_*i^*X\) is an isomorphism.
These conditions are also equivalent to
\(\Sigma X\to{}^{\mathrm{gpl}}\Sigma X\) being an isomorphism, and to
\(X\) belonging to the essential image of
\({}^{\mathrm{gpl}}\Sigma\).
\end{corollary}

\begin{proof}
Since \(i_*\) is fully faithful, \textup{(i)} and \textup{(ii)}
are equivalent.  By \eqref{eq:classical-coreflector}, \(c_X\)
identifies with \(\epsilon_{\Omega X}\); applying this equivalence
to \(\Omega X\) and using shift invariance gives
\textup{(i)}\(\Leftrightarrow\)\textup{(iii)}.
Lemma~\ref{lem:grouplike-shift-enrichment} gives
\textup{(iv)}\(\Rightarrow\)\textup{(i)}.  Conversely, if \(X\)
is grouplike, so is \(\Sigma X\), and \textup{(iii)} applied to
\(\Sigma X\) gives
\(X\sim\Omega\Sigma X\sim{}^{\mathrm{gpl}}\Omega\Sigma X\),
proving \textup{(iv)}.  The suspension assertions are dual.
\end{proof}

\Needspace{10\baselineskip}
\begin{corollary}
\label{prop:additive-unit-factorization}
Let \(\mathcal C\) be a stable oriented category admitting grouplike
loops or grouplike suspensions, and let \(f:X\to Y\) be a morphism.
Then \(f\) has an additive inverse if and only if it factors through
a grouplike object.
\end{corollary}

\begin{proof}
If grouplike loops exist, \eqref{eq:classical-coreflector-units}
factors every additively invertible \(f\) as
\[
X\longrightarrow i_*i^!Y\xrightarrow{\epsilon_Y}Y.
\]
If grouplike suspensions exist, \eqref{eq:classical-reflector-units}
gives the dual factorization through \(i_*i^*X\).
Conversely, if \(f\sim vu\) with \(u:X\to A\), \(v:A\to Y\),
and \(A\) grouplike, then \(v(-\id_A)u\) is an additive inverse
of \(f\) by bilinearity.
\end{proof}
\begin{remark}
\label{rem:bioriented-grouplike-adjoints}
Let \(\mathcal C\) be a presentable bioriented category whose
underlying oriented category is stable.  For \(K\in\inftycat\), consider the left/right tensor-cotensor adjunctions
\[
K\boxtimes(-)\dashv{}^K(-),
\qquad
(-)\boxtimes K\dashv(-)^K.
\]
Since \(\mathcal C_0\) is semiadditive, all four functors preserve
biproducts.  Hence
\[
\begin{aligned}
s_{K\boxtimes X}&\sim K\boxtimes s_X,
& s_{X\boxtimes K}&\sim s_X\boxtimes K,\\
s_{{}^KX}&\sim{}^K(s_X),
& s_{X^K}&\sim(s_X)^K.
\end{aligned}
\]
By Theorem~\ref{thm:grouplike-characterizations},
\[
X\in{}^{\mathrm{gpl}}\mathcal C
\quad\Longrightarrow\quad
K\boxtimes X,\ X\boxtimes K,\ {}^KX,\ X^K
\in{}^{\mathrm{gpl}}\mathcal C.
\]
Thus the full bioriented inclusion \(i_*\) preserves left and right
tensors and cotensors.  Applying \cite[Prop.~3.1.11]{HeineStableV2}
to the bioriented enrichment gives
\[
i^*\dashv i_*\dashv i^!
\qquad\text{in }\BiOrCat,
\]
whose underlying adjoints are those of
Theorem~\ref{thm:classical-adjoints} by uniqueness.
\end{remark}

\begin{remark}
\label{prop:grouplike-adjoint-zero-fiber}
Let \(\mathcal C\) be a stable oriented category admitting
grouplike loops.  The counit \(\epsilon_X:i_*i^!X\to X\) is a
monomorphism with zero ordinary fiber.  Indeed, for \(T\in\mathcal C\),
put \(M\colonsim\operatorname{Map}_{\mathcal C}(T,X)\).  By
\eqref{eq:classical-coreflector-units}, postcomposition with \(\epsilon_X\)
is the inclusion of a union of components
\[
\operatorname{Map}_{\mathcal C}(T,i_*i^!X)
\sim M^\times
\sim M\times_{\pi_0 M}(\pi_0 M)^\times
\hookrightarrow M.
\]
Since \([0]\in(\pi_0 M)^\times\), the fiber over zero is
\[
\operatorname{Map}_{\mathcal C}(T,i_*i^!X)\times_M *
\sim M^\times\times_M *
\sim (\pi_0 M)^\times\times_{\pi_0 M} *
\sim *.
\]
Dually, if grouplike suspensions exist, the unit
\(\eta_X:X\to i_*i^*X\) is an epimorphism with zero ordinary
cofiber.  In either case, the map is an isomorphism precisely when
\(X\) is grouplike.
\end{remark}
\subsection{Ordinary stabilization}
\label{subsec:ordinary-stabilization}

\begin{corollary}
\label{cor:stable-conservative-ordinary-loops}
Let \(\mathcal C\) be a stable oriented category.
Then \(\mathcal C\sim J(\mathcal D)\) for a stable category
\(\mathcal D\) if and only if grouplike loops exist for all objects
and the functor \({}^{\mathrm{gpl}}\Omega\) is conservative.
\end{corollary}

\begin{proof}
Grouplike looping preserves finite products and zero, hence
biproducts.  Its values are grouplike by
Lemma~\ref{lem:grouplike-shift-enrichment}, so
\[
{}^{\mathrm{gpl}}\Omega(s_X)\sim s_{{}^{\mathrm{gpl}}\Omega X}
\]
is an isomorphism for every \(X\).
If \({}^{\mathrm{gpl}}\Omega\) is conservative, each \(s_X\)
is therefore an isomorphism, and every object is grouplike by
Theorem~\ref{thm:grouplike-characterizations}.
Theorem~\ref{thm:stable-oriented-recognition} gives the assertion.
Conversely, the ordinary loop functor of a stable category is an
equivalence.
\end{proof}

\begin{corollary}
\label{cor:ordinary-stabilization-classical-core}
Let \(\mathcal C\) be a stable oriented category admitting grouplike
loops.  Evaluation at level zero defines a fully faithful oriented
functor
\[
\operatorname{ev}_0:
\lim\bigl(\mathcal C
\xleftarrow{{}^{\mathrm{gpl}}\Omega}\mathcal C
\xleftarrow{{}^{\mathrm{gpl}}\Omega}\cdots\bigr)
\longrightarrow\mathcal C
\]
with essential image \({}^{\mathrm{gpl}}\mathcal C\), where the limit
is taken in \(\OrCat\).
If \(\mathcal C_0\) admits finite limits, this gives an equivalence
\[
\operatorname{Sp}(\mathcal C_0)\xrightarrow{\ \sim\ }
{}^{\mathrm{gpl}}\mathcal C_0
\]
under which the ordinary evaluation functor
\({}^{\mathrm{gpl}}\Omega^\infty\) identifies with \(i_*\).
If \(\mathcal C_0\) is presentable, the ordinary suspension-spectrum
functor \({}^{\mathrm{gpl}}\Sigma^\infty\) identifies with \(i^*\).
\end{corollary}

\begin{proof}
By Lemma~\ref{lem:grouplike-shift-enrichment},
\({}^{\mathrm{gpl}}\Omega\) is an oriented endofunctor of
\(\mathcal C\), and every compatible tower satisfies
\[
X_n\sim{}^{\mathrm{gpl}}\Omega X_{n+1}
\in{}^{\mathrm{gpl}}\mathcal C.
\]
Fullness gives the first equivalence below; the second uses
invertibility of grouplike looping on \({}^{\mathrm{gpl}}\mathcal C\)
by Theorem~\ref{thm:intrinsic-classical-core}:
\[
\begin{aligned}
&\lim\bigl(\mathcal C
\xleftarrow{{}^{\mathrm{gpl}}\Omega}\mathcal C
\xleftarrow{{}^{\mathrm{gpl}}\Omega}\cdots\bigr)\\
&\quad\sim\lim\bigl({}^{\mathrm{gpl}}\mathcal C
\xleftarrow{{}^{\mathrm{gpl}}\Omega}{}^{\mathrm{gpl}}\mathcal C
\xleftarrow{{}^{\mathrm{gpl}}\Omega}\cdots\bigr)\\
&\quad\xrightarrow[\sim]{\operatorname{ev}_0}
{}^{\mathrm{gpl}}\mathcal C.
\end{aligned}
\]
Since \(J\dashv(-)_0\), passing to underlying categories preserves
limits.  When \(\mathcal C_0\) has finite limits,
\cite[Prop.~1.4.2.24]{LurieHA} therefore gives the claimed
stabilization equivalence and identifies
\({}^{\mathrm{gpl}}\Omega^\infty\) with \(i_*\).
If \(\mathcal C_0\) is presentable,
\({}^{\mathrm{gpl}}\Sigma^\infty\) exists
\cite[Prop.~1.4.4.4(2)]{LurieHA} and identifies with \(i^*\)
by uniqueness of left adjoints.
\end{proof}
\label{par:ordinary-stabilization-consequences}
\subsection{Groupless stable oriented categories}
\label{subsec:groupless-categories}

\begin{definition}
\label{def:groupless}
Let \(\mathcal D\) be a stable oriented category.
\begin{itemize}
\item We call \(\mathcal D\) \emph{groupless} if
\[
\operatorname{Map}_{\mathcal D}(d,d')^\times\sim *
\]
for every \(d,d' \in \mathcal{D}\).
\item A full oriented subcategory of a stable oriented category is
called \textit{groupless} if its underlying mapping spaces satisfy this condition.
\end{itemize}
\end{definition}

\para\textbf{Warning.} For a stable oriented category \(\mathcal D\),
\[
\mathcal D\text{ groupless}\quad\Longrightarrow\quad
{}^{\mathrm{gpl}}\mathcal D\sim0,
\]
but the converse fails in general, even when the grouplike inclusion
has both adjoints; see Proposition~\ref{prop:nogrouplike-not-groupless}.

\begin{proposition}
\label{prop:groupless-criteria}
Let \(\mathcal D\) be a stable oriented category.
The following conditions are equivalent:
\begin{enumerate}[label=\textup{(\roman*)},leftmargin=2.3em]
\item \(\mathcal D\) is groupless.
\item \({}^{\mathrm{gpl}}\Omega
      \operatorname{Map}_{\mathcal D}(d,d')\sim *\) for every
      \(d,d'\in\mathcal D\), with loops based at zero.
\item Grouplike loops exist and are identically zero.
\item Grouplike suspensions exist and are identically zero.
\end{enumerate}
If either grouplike loops or grouplike suspensions exist, these
conditions are also equivalent to \({}^{\mathrm{gpl}}\mathcal D\sim0\).
If \(\mathcal D_0\) admits finite limits, they are equivalent to
\(\operatorname{Sp}(\mathcal D_0)\sim0\).
\end{proposition}

\begin{proof}
Equation~\eqref{eq:additive-units-and-loops} gives
\[
\operatorname{Map}(d,d')^\times
\sim{}^{\mathrm{gpl}}\Omega\operatorname{Map}(d,\Sigma d').
\]
Since \(\Sigma\) is essentially surjective, \textup{(i)} says that
all loop spaces at zero are contractible, which is precisely
\textup{(ii)}.  This says that zero represents every grouplike loop,
and dually every grouplike suspension, proving \textup{(iii)} and
\textup{(iv)}.

If grouplike loops exist and the only grouplike object is zero,
every grouplike loop is grouplike by
Lemma~\ref{lem:grouplike-shift-enrichment}, hence zero.  The suspension case is dual; the converse was noted after
Definition~\ref{def:groupless}.
The stabilization assertion follows from
Corollary~\ref{cor:ordinary-stabilization-classical-core}.
\end{proof}
\section{Recollement along the grouplike part}
\label{sec:decomposition-reconstruction}

\subsection{The quotient and its two embeddings}

\para An oriented functor between stable oriented categories is
\emph{oriented exact} if it preserves zero objects and left- and
right-oriented fibers and cofibers; compare Heine
\cite[Thm.~5.3.22(1)]{HeineStableV2}.
We write \(\mathrm{Cat}^{\mathrm{ex}}\mathord{\boxtimes}\)
for the \(2\)-category of stable oriented categories and oriented
exact functors, with enriched natural transformations as
\(2\)-morphisms.

\para\label{par:oriented-adjoints-exact}
An oriented left adjoint preserves zero and oriented suspension.
An oriented right adjoint preserves zero and oriented loops, hence
also oriented suspension by stability. The spectral functor criterion
and the preservation theorem \cite[Thms.~9.0.4(1) and 5.3.22(1)]{HeineStableV2}
therefore make either adjoint oriented exact.

\para\label{par:exact-grouplike-base}
Oriented exact functors preserve grouplike objects by
Theorem~\ref{thm:grouplike-characterizations}\textup{(vi)}.
They preserve finite biproducts as well. Indeed, we can write the biproduct of 
\(X\) with \(Y\) as the left oriented fiber of the zero
map \(X\to\Sigma Y\): this follows from the pasting law for oriented pullbacks
\cite[Lem.~3.8.11]{GHOriented} from which one gets
\(0 \opull_{\Sigma Y} X \sim (0\opull_{\Sigma Y}0)\times_0 X\sim Y\oplus X\).
They therefore also preserve enriched conical pullbacks over
grouplike bases: the proof of
Proposition~\ref{prop:grouplike-base-comparison} constructs
\(X\times_BY\) as the left oriented fiber of
\(f\circ p_X-g\circ p_Y:X\oplus Y\to B\).

\para\textbf{Standing convention.}
Throughout this section, unless otherwise specified, \(\mathcal C\)
is a stable oriented category whose grouplike inclusion
\(i_*:{}^{\mathrm{gpl}}\mathcal C\hookrightarrow\mathcal C\)
admits an oriented left adjoint \(i^*\) and an oriented right adjoint \(i^!\).

\para Given a reflective and coreflective full subcategory of a stable
\((\infty,1)\)-category, Barwick and Glasman identify its left and right
orthogonal complements by taking the fiber of the unit and the cofiber
of the counit \cite[Lem.~2 and Prop.~7]{BarwickGlasmanRecollements}.
The following theorem adapts their construction to the grouplike inclusion in the
stable oriented context.

\begin{theorem}
\label{thm:grouplike-quotient}
The kernels \(\ker i^*\) and \(\ker i^!\) are equivalent stable oriented
categories, and the fully faithful embedding
\(j_!:\ker i^*\hookrightarrow\mathcal C\) extends to an oriented
adjoint triple
\[\begin{tikzcd}
	{\operatorname{ker}i^*} && {\mathcal{C}}
	\arrow["{j_!}", shift left=3, curve={height=-6pt}, from=1-1, to=1-3]
	\arrow["{j_*}"', shift right=3, curve={height=6pt}, from=1-1, to=1-3]
	\arrow["{j^*}"{description}, from=1-3, to=1-1]
\end{tikzcd}\]
given on objects by
\begin{equation}
\label{eq:quotient-fiber-cofiber}
j^*X\colonsim 0\times_{i_*i^*X}X,
\qquad
j_*d\colonsim d+_{i_*i^!d}0.
\end{equation}
The functor \(j_*\) induces an oriented equivalence
\[
j_*:\ker i^*\xrightarrow{\ \sim\ }\ker i^!,
\]
with inverse the restriction of \(j^*\).  The counit of \(j_!\dashv j^*\)
is the fiber projection, and the unit of \(j^*\dashv j_*\) is the
cofiber map under the natural identification
\[
j_*j^*X\sim X+_{i_*i^!X}0.
\]
By Proposition~\ref{prop:grouplike-base-comparison}, these enriched
conical fibers and cofibers agree with both their left- and
right-oriented versions.
\end{theorem}

\begin{proof}
By Paragraph~\ref{par:oriented-adjoints-exact}, \(i^*\) and \(i^!\)
are oriented exact, so their kernels are stable oriented categories.

Proposition~\ref{prop:grouplike-base-comparison} constructs the
fiber \(j^*X\colonsim 0\times_{i_*i^*X}X\) with the stated
universal properties.  Applying \(i^*\) gives the fiber of the
isomorphism \(i^*\eta_X\), so \(j^*X\in\ker i^*\).
For \(d\in\ker i^*\),
\[
\RMor_{\mathcal C}(d,i_*i^*X)
\sim\operatorname{Map}_{{}^{\mathrm{gpl}}\mathcal C}(i^*d,i^*X)
\sim *,
\]
and hence
\[
\RMor_{\ker i^*}(d,j^*X)
\sim\RMor_{\mathcal C}(d,X)
     \times_{\RMor_{\mathcal C}(d,i_*i^*X)}*
\sim\RMor_{\mathcal C}(d,X).
\]
These natural equivalences give \(j_!\dashv j^*\), with the fiber
projection as counit.  Dually, \(X+_{i_*i^!X}0\) is the reflection
of \(X\) into \(\ker i^!\), with the cofiber map as unit.
Restricting this reflection to \(\ker i^*\) defines \(j_*\).

Both constructions are oriented exact by
Paragraph~\ref{par:oriented-adjoints-exact} and annihilate
\({}^{\mathrm{gpl}}\mathcal C\).
Applying \(j^*\) to the defining cofiber of \(j_*d\), and the
reflection into \(\ker i^!\) to the defining fiber of \(j^*X\),
gives natural equivalences
\[
j^*j_*d\sim d,
\qquad j_*j^*X\sim X+_{i_*i^!X}0.
\]
For \(X\in\ker i^!\), the last term is \(X\).
Thus \(j_*:\ker i^*\to\ker i^!\) and the restriction of
\(j^*\) are mutually inverse equivalences.
Finally, for \(d\in\ker i^*\),
\[
\begin{aligned}
\RMor_{\mathcal C}(X,j_*d)
&\sim\RMor_{\mathcal C}(X+_{i_*i^!X}0,j_*d)\\
&\sim \RMor_{\mathcal C}(j_* j^* X, j_* d)\\
&\sim \RMor_{\mathrm{ker}i^!}(j_*j^* X, j_* d)\\
&\sim\RMor_{\ker i^*}(j^*X,d)\\
&\sim \RMor_{\mathcal{C}}(j^* X, d).
\end{aligned}
\]
These equivalences give \(j^*\dashv j_*\) and identify its unit
with the cofiber map.
\end{proof}

\para\label{par:grouplike-quotient-consequences}
In the setting of Theorem~\ref{thm:grouplike-quotient}, the
constructions give
\[
j^*i_*\sim0,\qquad j^*j_!\sim\id_{\ker i^*}\sim j^*j_*.
\]
All three functors \(j_!,j^*,j_*\) are oriented exact by
Paragraph~\ref{par:oriented-adjoints-exact}.
Moreover, \(j^*\) preserves all existing ordinary limits and
colimits, being both a left and a right adjoint.

\Needspace{14\baselineskip}
\begin{corollary}
\label{cor:quotient-joint-conservativity}
The pair \((i^*,j^*)\) is jointly conservative, and
\(j^*X\sim0\) if and only if \(X\) is grouplike.
\end{corollary}

\begin{proof}
Suppose that \(f:X\to Y\) becomes an isomorphism under both
\(i^*\) and \(j^*\).  Naturality of the unit gives a commutative triangle
\[
\begin{tikzcd}[column sep=large]
X \ar[rr,"f"] \ar[dr,"(i_*i^*f)\eta_X"']
  && Y \ar[dl,"\eta_Y"] \\
& i_*i^*Y.
\end{tikzcd}
\]
Since \(i_*i^*f\) is an isomorphism, the two oriented left fibers
in the displayed triangle identify with \(j_!j^*X\) and \(j_!j^*Y\).
The induced map \(j_!j^*f\) is an isomorphism, because \(j^*f\) is.
By \cite[Thm.~9.0.4(1)]{HeineStableV2}, \(\mathcal C\) admits a
compatible reduced spectral enrichment.  We may therefore apply
\cite[Thm.~7.0.8]{HeineStableV2} to conclude that \(f\) is an
isomorphism.

Finally, suppose \(j^*X\sim0\), and consider the unit
\(\eta_X:X\to i_*i^*X\).  Since \(i_*\) is fully faithful,
\(i^*i_*\sim\id\), and the triangle identity identifies
\(i^*\eta_X\) with \(\id_{i^*X}\).  Applying \(j^*\) gives
\[
j^*\eta_X:j^*X\longrightarrow j^*i_*i^*X,
\]
whose source is zero by assumption and whose target is zero since
\(j^*i_*\sim0\).  Thus both \(i^*\eta_X\) and \(j^*\eta_X\)
are isomorphisms.  By joint conservativity, \(\eta_X\) is an
isomorphism, so \(X\sim i_*i^*X\) is grouplike.
Conversely, if \(X\) is grouplike, then
\(j^*X\sim 0\).
\end{proof}

\begin{corollary}
\label{cor:groupless-kernels}
The only grouplike object of \(\ker i^*\) or \(\ker i^!\) is zero.
If \(\mathcal C\) admits grouplike loops or grouplike suspensions,
both kernels are groupless.
\end{corollary}

\begin{proof}
If \(d\) is grouplike in \(\ker i^*\), then \(j_!d\) is grouplike
in \(\mathcal C\), since \(j_!\) preserves biproducts.
Hence \(j_!d\sim i_*i^*j_!d\sim0\).
The assertion for \(\ker i^!\) follows from their equivalence in
Theorem~\ref{thm:grouplike-quotient}.

If grouplike loops exist, Theorem~\ref{thm:classical-adjoints}
identifies the given right adjoint with the one constructed there.
For \(d,e\in\ker i^*\),
\[
\begin{aligned}
\operatorname{Map}_{\ker i^*}(d,e)^\times
&\sim\operatorname{Map}_{\mathcal C}(j_!d,i_*i^!j_!e)\\
&\sim\operatorname{Map}_{{}^{\mathrm{gpl}}\mathcal C}(i^*j_!d,i^!j_!e)\\
&\sim *.
\end{aligned}
\]
If grouplike suspensions exist, use
\(\operatorname{Map}_{\mathcal C}(i_*i^*j_!d,j_!e)\) instead, by
\eqref{eq:classical-reflector-units}.
Grouplessness of \(\ker i^!\) again follows from the equivalence.
\end{proof}

\para The existence hypothesis in Corollary~\ref{cor:groupless-kernels}
cannot be omitted: Proposition~\ref{prop:nogrouplike-not-groupless}
gives a stable oriented category \(\mathcal D\) with
\(i^*_{\mathcal D}\sim0\sim i^!_{\mathcal D}\) and
\(\ker i^*_{\mathcal D}=\mathcal D\) not groupless.

\subsection{The glueing functor}

\begin{definition}
\label{def:grouplike-gluing-functor}
The \emph{glueing functor} is
\[
T\colonsim i^*j_*:\ker i^*\longrightarrow{}^{\mathrm{gpl}}\mathcal C.
\]
Write \(\lambda:\id_{\mathcal C}\to j_*j^*\) for the unit.
\end{definition}

\Needspace{21\baselineskip}
\begin{proposition}
\label{prop:grouplike-gluing-triangle}
The glueing functor \(T\) is oriented exact, and there is a natural
exact triangle in the stable category \({}^{\mathrm{gpl}}\mathcal C\)\footnote{For the corresponding
distinguished triangle in a triangulated recollement, see \cite[(1.4.7.2)]{BBD}.}
\begin{equation}
\label{eq:grouplike-gluing-triangle}
i^!X\xrightarrow{\sigma_X}i^*X\xrightarrow{i^*\lambda_X}Tj^*X
\longrightarrow\Sigma i^!X.
\end{equation}
In particular, \(i^!j_!\sim\Omega T\), and the pair \((i^!,j^*)\) is
jointly conservative.
\end{proposition}

\begin{proof}
Both \(i^*\) and \(j_*\) are oriented exact by
Paragraph~\ref{par:oriented-adjoints-exact}, so their composite \(T\)
is oriented exact.  Apply \(i^*\) to the oriented cofiber sequence
\(i_*i^!X\xrightarrow{\epsilon_X}X\xrightarrow{\lambda_X}j_*j^*X\).
In \({}^{\mathrm{gpl}}\mathcal C\) this is an ordinary cofiber sequence, and its
first map is \(i^*\epsilon_X\sim\sigma_X\) by
Paragraph~\ref{par:grouplike-adjoint-comparison}.
This gives \eqref{eq:grouplike-gluing-triangle}.
At \(X=j_!d\), it becomes \(i^!j_!d\to0\to Td\), giving
\(i^!j_!\sim\Omega T\).

Finally, let \(f:X\to Y\) be a morphism such that \(i^!f\) and
\(j^*f\) are isomorphisms.  Naturality of the counit gives a map
between the two diagrams
\[
\begin{tikzcd}[column sep=large,row sep=large]
X \ar[d,"f"'] & i_*i^!X \ar[l,"\epsilon_X"'] \ar[r]
  \ar[d,"i_*i^!f"] & 0 \ar[d,"\id_0"] \\
Y & i_*i^!Y \ar[l,"\epsilon_Y"] \ar[r] & 0.
\end{tikzcd}
\]
Taking their pushouts gives the map
\[
X+_{i_*i^!X}0\longrightarrow Y+_{i_*i^!Y}0.
\]
Under the natural identifications in
Theorem~\ref{thm:grouplike-quotient}, this is \(j_*j^*f\).
Applying \(i^*\) therefore gives a map between the exact triangles
\eqref{eq:grouplike-gluing-triangle} for \(X\) and \(Y\), whose
first three maps are \(i^!f\), \(i^*f\), and \(Tj^*f\).
The first and third are isomorphisms.  To see that the middle map
is also an isomorphism, use stability to write
\[
i^*X\sim Tj^*X\times_{\Sigma i^!X}0,
\qquad
i^*Y\sim Tj^*Y\times_{\Sigma i^!Y}0,
\]
where the maps to the bases are the boundary maps of the exact
triangles.  The map \(i^*f\) is the induced map of these pullbacks;
it is an isomorphism because \(Tj^*f\), \(\Sigma i^!f\), and
\(\id_0\) are isomorphisms.  Joint conservativity of
\((i^*,j^*)\) (Corollary~\ref{cor:quotient-joint-conservativity})
then shows that \(f\) is an isomorphism.
\end{proof}

\subsection{Reconstruction from an oriented recollement}
\label{subsec:grouplike-reconstruction}

\begin{proposition}
\label{prop:grouplike-reconstruction-square}
For every \(X\in\mathcal C\), the natural square
\[
\begin{tikzcd}[column sep=large,row sep=large]
X \ar[r,"\lambda_X"] \ar[d,"\eta_X"']
  & j_*j^*X \ar[d,"\eta_{j_*j^*X}"] \\
i_*i^*X \ar[r,"i_*i^*\lambda_X"'] & i_*Tj^*X
\end{tikzcd}
\]
is an enriched conical pullback.  In particular,
\begin{equation}
\label{eq:grouplike-pullback-reconstruction}
X\sim i_*i^*X\times_{i_*Tj^*X}j_*j^*X.
\end{equation}
\end{proposition}

\begin{proof}
The corresponding fracture square in a stable category appears in
the proof of \cite[Lem.~3]{BarwickGlasmanRecollements}.
Since \(i_*Tj^*X\) is grouplike, the pullback on the right of
\eqref{eq:grouplike-pullback-reconstruction} exists and is enriched
conical by Proposition~\ref{prop:grouplike-base-comparison}.
Naturality of \(\eta\) gives the displayed square and hence the
canonical map from \(X\) to this pullback.

Both \(i^!\) and \(j^*\) preserve the pullback, being right adjoints.
Using \(i^!i_*\sim\id\), \(i^!j_*\sim0\), \(j^*i_*\sim0\), and
\(j^*j_*\sim\id\), the images of the comparison map identify with
\[
i^!X\longrightarrow i^*X\times_{Tj^*X}0,
\qquad
j^*X\longrightarrow0\times_0j^*X.
\]
The first is an isomorphism because
\eqref{eq:grouplike-gluing-triangle} is a fiber sequence with
first map \(i^!\eta_X\sim\sigma_X\).  The second is inverse to the
projection to \(j^*X\), so is also an isomorphism.
Since \((i^!,j^*)\) is jointly conservative by
Proposition~\ref{prop:grouplike-gluing-triangle}, the comparison
map is an isomorphism.
\end{proof}

\Needspace{14\baselineskip}
\begin{corollary}
\label{cor:grouplike-pushout-reconstruction}
For every \(X\in\mathcal C\), the natural square
\[
\begin{tikzcd}[column sep=large,row sep=large]
i_*i^!j_!j^*X \ar[r,"\epsilon_{j_!j^*X}"] \ar[d]
  & j_!j^*X \ar[d] \\
i_*i^!X \ar[r,"\epsilon_X"'] & X
\end{tikzcd}
\]
is an enriched conical pushout.  The right vertical map is the
counit of \(j_!\dashv j^*\), and the left vertical map is its
image under \(i_*i^!\).  Using \(i^!j_!\sim\Omega T\), this gives
\begin{equation}
\label{eq:grouplike-pushout-reconstruction}
X\sim i_*i^!X+_{i_*\Omega Tj^*X}j_!j^*X.
\end{equation}
\end{corollary}

\begin{proof}
The upper left object is grouplike, so the pushout of the two maps
out of it exists and is enriched conical by
Proposition~\ref{prop:grouplike-base-comparison}.
Naturality of \(\epsilon\) gives the displayed square and hence
the canonical map from this pushout to \(X\).

Both \(i^*\) and \(j^*\) preserve the pushout, being left adjoints.
Their images of the comparison map identify with
\[
i^!X+_{i^!j_!j^*X}0\longrightarrow i^*X,
\qquad
0+_0j^*X\longrightarrow j^*X.
\]
Applying \(i^!\) to the fiber sequence
\(j_!j^*X\to X\to i_*i^*X\) gives a fiber sequence
\[
i^!j_!j^*X\longrightarrow i^!X
\xrightarrow{\sigma_X}i^*X
\]
in the stable category \({}^{\mathrm{gpl}}\mathcal C\), since
\(i^!\eta_X\sim\sigma_X\).  It is therefore also a cofiber
sequence, so the first comparison map is an isomorphism.
The second is the canonical isomorphism.
Joint conservativity of \((i^*,j^*)\)
(Corollary~\ref{cor:quotient-joint-conservativity}) now shows that
the comparison map is an isomorphism.
\end{proof}

\begin{lemma}
\label{lem:stable-oriented-pullback}
Let \(\psi:\mathcal C\to\mathcal E\) and
\(\phi:\mathcal D\to\mathcal E\) be oriented exact functors between
stable oriented categories. Then the pullback
\(\mathcal C\times_{\mathcal E}\mathcal D\), formed in \(\OrCat\),
is stable oriented. Its zero objects and left- and right-oriented
fibers and cofibers are computed componentwise, and its projections
are oriented exact.
\end{lemma}

\begin{proof}
For \(X,Y\in\mathcal C\times_{\mathcal E}\mathcal D\), write
\(\alpha_X:\psi X_{\mathcal C}\sim\phi X_{\mathcal D}\) and
\(\alpha_Y:\psi Y_{\mathcal C}\sim\phi Y_{\mathcal D}\)
for their identifications. By Paragraph~\ref{par:orcat-pullbacks},
\[
\RMor_{\mathcal C\times_{\mathcal E}\mathcal D}(X,Y)
\sim
\RMor_{\mathcal C}(X_{\mathcal C},Y_{\mathcal C})
\underset{\RMor_{\mathcal E}(\psi X_{\mathcal C},\phi Y_{\mathcal D})}{\times}
\RMor_{\mathcal D}(X_{\mathcal D},Y_{\mathcal D}),
\]
where the maps to the base are
\(\alpha_Y\circ\psi(-)\) and \(\phi(-)\circ\alpha_X\).
Since \(\psi\) and \(\phi\) preserve zero objects, the componentwise
zero objects assemble to an object of
\(\mathcal C\times_{\mathcal E}\mathcal D\); the displayed formula
shows that it is an enriched zero object.

Let \(f:X\to Y\), and put
\[
F_{\mathcal C}\colonsim0\opull_{Y_{\mathcal C}}X_{\mathcal C},
\qquad
F_{\mathcal D}\colonsim0\opull_{Y_{\mathcal D}}X_{\mathcal D}.
\]
Since \(\psi\) and \(\phi\) are oriented exact, the images of these
fiber cones are both the fiber cone in \(\mathcal E\), so they assemble to a cone
\(F\to X\) in \(\mathcal C\times_{\mathcal E}\mathcal D\).
For every \(Z\in\mathcal C\times_{\mathcal E}\mathcal D\), the
fiber universal property in Appendix~\ref{subsec:oriented-pullbacks} gives
\[
\RMor_{\mathcal C}(Z_{\mathcal C},F_{\mathcal C})
\sim
*\underset{\RMor_{\mathcal C}(Z_{\mathcal C},Y_{\mathcal C})}{\times}
\operatorname{Fun}^{\mathrm{oplax}}
  (\mathbb D^1,\RMor_{\mathcal C}(Z_{\mathcal C},Y_{\mathcal C}))
\underset{\RMor_{\mathcal C}(Z_{\mathcal C},Y_{\mathcal C})}{\times}
\RMor_{\mathcal C}(Z_{\mathcal C},X_{\mathcal C}).
\]
The analogous formulas hold in \(\mathcal D\) and \(\mathcal E\),
using \(\phi F_{\mathcal D}\sim
0\opull_{\phi Y_{\mathcal D}}\phi X_{\mathcal D}\) in the latter.
The functor \(\operatorname{Fun}^{\mathrm{oplax}}(\mathbb D^1,-)\)
is a right adjoint and hence preserves pullbacks. Substituting these
three formulas and commuting the pullbacks gives
\[
\begin{aligned}
\RMor_{\mathcal C\times_{\mathcal E}\mathcal D}(Z,F)
&\sim
\RMor_{\mathcal C}(Z_{\mathcal C},F_{\mathcal C})
\underset{\RMor_{\mathcal E}(\psi Z_{\mathcal C},\phi F_{\mathcal D})}{\times}
\RMor_{\mathcal D}(Z_{\mathcal D},F_{\mathcal D})\\
&\sim
*\underset{\RMor_{\mathcal C\times_{\mathcal E}\mathcal D}(Z,Y)}{\times}
\operatorname{Fun}^{\mathrm{oplax}}
  (\mathbb D^1,\RMor_{\mathcal C\times_{\mathcal E}\mathcal D}(Z,Y))
\underset{\RMor_{\mathcal C\times_{\mathcal E}\mathcal D}(Z,Y)}{\times}
\RMor_{\mathcal C\times_{\mathcal E}\mathcal D}(Z,X).
\end{aligned}
\]
In the last line, the first pullback fixes \(\mathrm{ev}_0\) at zero, and the
second uses \(\mathrm{ev}_1\) and postcomposition with \(f\).
Thus \(F\) is the left oriented fiber of \(f\).
Interchanging which endpoint is zero proves the right fiber case.

For cofibers, apply the same calculation to the pullback
\((\mathcal C\times_{\mathcal E}\mathcal D)^\circ\sim
\mathcal C^\circ\times_{\mathcal E^\circ}\mathcal D^\circ\)
in \(\AntiOrCat\), using left morphism objects and
\(\operatorname{Fun}^{\mathrm{lax}}(\mathbb D^1,-)\), also a right adjoint
(Paragraph~\ref{par:enriched-opposition}).

In particular, the underlying loop functor is computed componentwise:
\[
\Omega_{\mathcal C\times_{\mathcal E}\mathcal D}X
\sim(\Omega_{\mathcal C}X_{\mathcal C},
     \Omega_{\mathcal D}X_{\mathcal D},
     \Omega_{\mathcal E}\alpha_X),
\]
using the identifications supplied by oriented exactness.
Both the loop functors and their inverse suspension functors are
compatible with the cospan. The componentwise suspensions therefore
give an inverse to \(\Omega_{\mathcal C\times_{\mathcal E}\mathcal D}\).
Thus \(\mathcal C\times_{\mathcal E}\mathcal D\) is stable oriented,
and its projections are oriented exact.
\end{proof}

\Needspace{10\baselineskip}
\para\label{par:grouplike-oplax-universal-properties}
To reconstruct \(\mathcal C\) from its glueing functor, we use a lax limit
indexed by the walking arrow \(\mathbb D^1=(0\to1)\).
Let \(\widetilde{T}:\mathbb D^1\to\OrCat\) be the diagram that sends \(0\to1\)
to an oriented exact functor \(T:\mathcal D\to\mathcal G\) between stable
oriented categories. An object of its lax limit consists of \(d\in\mathcal D\)
and an arrow \(A\to Td\) in \(\mathcal G\).
The external \(\mathrm{Cat}\)-cotensor \(\mathcal G^{\mathbb D^1}\) exists in
\(\OrCat\) by \cite[\S3.1.8, before Not.~3.1.37]{HeineStableV2},
applied to the reversed Gray monoidal structure.
By Paragraph~\ref{par:orcat-limits}, the pullback of target evaluation
\(\mathrm{ev}_1:\mathcal G^{\mathbb D^1}\to\mathcal G\) along \(T\) exists
and gives
\[
\operatorname{laxlim}\widetilde{T}\colonsim
\mathcal G^{\mathbb D^1}\times_{\mathcal G^{\{1\}}}\mathcal D.
\]
The underlying category of \(\mathcal G^{\mathbb D^1}\) is the arrow category
\(\operatorname{Fun}(\mathbb D^1,\mathcal G_0)\)
\cite[Ex.~2.30 and Rem.~2.56]{HeineBiEnriched}.
For arrows \(u:X_0\to X_1\) and \(v:Y_0\to Y_1\), the right morphism object is
\[
\RMor_{\mathcal G^{\mathbb D^1}}(u,v)
\sim
\RMor_{\mathcal G}(X_0,Y_0)
\times_{\RMor_{\mathcal G}(X_0,Y_1)}
\RMor_{\mathcal G}(X_1,Y_1).
\]
The pullback in \(\inftycat\) uses postcomposition with \(v\) and
precomposition with \(u\).
The zero object is \(0\to0\). A morphism \(u\to v\) is a commutative square
with components \(f_i:X_i\to Y_i\). The square gives a map of cospans from
\(0\to Y_0\leftarrow X_0\) to \(0\to Y_1\leftarrow X_1\).
Taking their oriented pullbacks gives the left oriented fiber of the square,
\((0\opull_{Y_0}X_0)\to(0\opull_{Y_1}X_1)\).
Exchanging the two legs of each cospan gives the right oriented fiber.
The fiber universal properties follow by interchanging pullbacks as in
Lemma~\ref{lem:stable-oriented-pullback}. Both oriented cofibers are computed dually.

In particular, cotensoring \(\Omega:\mathcal G\to\mathcal G^{\mathrm{cop}}\)
with \(\mathbb D^1\) gives the oriented loop functor
\[
\Omega^{\mathbb D^1}:\mathcal G^{\mathbb D^1}\longrightarrow
(\mathcal G^{\mathrm{cop}})^{\mathbb D^1}
\sim(\mathcal G^{\mathbb D^1})^{\mathrm{cop}},
\]
with inverse suspension \(\Sigma^{\mathbb D^1}\) obtained by cotensoring
\(\Sigma\). The last equivalence follows because the monoidal duality
\((-)^{\mathrm{coop}}\) on right morphism objects preserves the pullback
above (Paragraph~\ref{par:notation-dualities}).
Thus the cotensor is stable oriented and its endpoint evaluations are
oriented exact. Applying Lemma~\ref{lem:stable-oriented-pullback} to
\((\mathrm{ev}_1,T)\) gives stability of \(\operatorname{laxlim}\widetilde{T}\)
and oriented exactness of its projections.

\para\label{par:grouplike-oplax-limit-property}
Mapping a stable oriented category \(\mathcal E\) into this pullback
gives a natural equivalence
\begin{equation}
\label{eq:grouplike-oplax-limit-property}
\mathrm{Fun}^{\mathrm{ex}}\mathord{\boxtimes}
  (\mathcal E,\operatorname{laxlim}\widetilde{T})
\sim
\bigl(\mathrm{Fun}^{\mathrm{ex}}\mathord{\boxtimes}
  (\mathcal E,\mathcal G)\bigr)^{\mathbb D^1}
\times_{\mathrm{Fun}^{\mathrm{ex}}\mathord{\boxtimes}(\mathcal E,\mathcal G)}
\mathrm{Fun}^{\mathrm{ex}}\mathord{\boxtimes}(\mathcal E,\mathcal D).
\end{equation}
The pullback uses \((\mathrm{ev}_1,T\circ-)\), so a cone consists
of \(p:\mathcal E\to\mathcal G\), \(q:\mathcal E\to\mathcal D\)
and a transformation \(\alpha:p\to Tq\). The cone determines an oriented functor
\(F:\mathcal E\to\operatorname{laxlim}\widetilde{T}\) with
\(F(e)=(p(e),q(e),\alpha_e)\). Since \(T\) is oriented exact, the pointwise
formulas above show that \(F\) is oriented exact precisely when \(p\) and \(q\) are.
Thus the limit cone is also universal for the factorization of \(\widetilde{T}\)
through \(\mathrm{Cat}^{\mathrm{ex}}\mathord{\boxtimes}\).

\para\label{par:grouplike-reconstruction-triples}
When \(\mathcal G=J(\mathcal A)\) for a stable category
\(\mathcal A\), the cotensor by \(\mathbb{D}^1\) identifies with
\(J(\operatorname{Fun}(\mathbb D^1,\mathcal A))\), since
\(J(\mathcal A)\) has space-valued morphism objects.
Thus \(\operatorname{laxlim}\widetilde{T}\)
has objects
\[
(A,d,u:A\to Td),\qquad A\in\mathcal A,\quad d\in\mathcal D.
\]
By Paragraph~\ref{par:orcat-limits} and pullback pasting, the right morphism object from
\((A,d,u)\) to \((A',d',u')\) is
\begin{equation}
\label{eq:grouplike-gluing-morphisms}
\operatorname{Map}_{\mathcal A}(A,A')
\times_{\operatorname{Map}_{\mathcal A}(A,Td')}
\RMor_{\mathcal D}(d,d'),
\end{equation}
where the two maps to the base are \(a\mapsto u'a\) and
\(b\mapsto T(b)u\).

\para Apply this construction to the diagram
\(\widetilde{T}:\mathbb D^1\to\OrCat\) classifying the glueing functor
\(T\colonsim i^*j_*:\ker i^*\to{}^{\mathrm{gpl}}\mathcal C\), using
\({}^{\mathrm{gpl}}\mathcal C\sim J({}^{\mathrm{gpl}}\mathcal C_0)\)
from Theorem~\ref{thm:intrinsic-classical-core}.
Write \(\eta:\id_{\mathcal C}\to i_*i^*\) and
\(\lambda:\id_{\mathcal C}\to j_*j^*\) for the two units.

\begin{theorem}
\label{thm:grouplike-reconstruction}
The canonical comparison functor
\[
\Psi\colon\mathcal C\longrightarrow\operatorname{laxlim}\widetilde{T},
\qquad X\longmapsto(i^*X,j^*X,i^*\lambda_X),
\]
is an equivalence of stable oriented categories with inverse
\[
\Phi\colon\operatorname{laxlim}\widetilde{T}\longrightarrow\mathcal C,
\qquad (A,d,u\colon A\to Td)\longmapsto i_*A\times_{i_*Td}j_*d.
\]
The pullback is formed along \(i_*u\) and \(\eta_{j_*d}\).
\end{theorem}

\begin{proof}
We construct mutually inverse oriented functors
\[\begin{tikzcd}
	{\mathcal{C}} && {{}^{\mathrm{gpl}}\mathcal{C}^{\mathbb D^1}\times_{{}^{\mathrm{gpl}}\mathcal{C}^{\{1\}}}\operatorname{ker}i^*}
	\arrow["\Psi", shift left, from=1-1, to=1-3]
	\arrow["\Phi", shift left, from=1-3, to=1-1]
\end{tikzcd}\]
where
\[
X\mapsto \Psi X \colonsim (i^*X,j^*X,i^*\lambda_X), \qquad (A,d,u)\mapsto \Phi(A,d,u) \colonsim i_*A\times_{i_*Td}j_*d.
\]
The oriented functors \(i^*\) and \(j^*\), together with the natural
transformation \(i^*\lambda:i^*\to Tj^*\), define \(\Psi\)
by the pullback description of the category of triples:
\[\begin{tikzcd}
	{\mathcal{C}} && \\
	& {{}^{\mathrm{gpl}}\mathcal{C}^{\mathbb D^1}\times_{{}^{\mathrm{gpl}}\mathcal{C}^{\{1\}}}\operatorname{ker}i^*} & {\operatorname{ker}i^*} \\
	& {{}^{\mathrm{gpl}}\mathcal{C}^{\mathbb{D}^1}} & {{}^{\mathrm{gpl}}\mathcal{C}^{\{1\}}}
	\arrow["\Psi", dotted, from=1-1, to=2-2]
	\arrow["{j^*}", curve={height=-12pt}, from=1-1, to=2-3]
	\arrow["{i^*\lambda}"', curve={height=12pt}, from=1-1, to=3-2]
	\arrow[from=2-2, to=2-3]
	\arrow[from=2-2, to=3-2]
	\arrow["T", from=2-3, to=3-3]
	\arrow["{\mathrm{ev}_1}"', from=3-2, to=3-3]
\end{tikzcd}\]
By the enriched conical pullback property and the adjunctions
\(i^*\dashv i_*\) and \(j^*\dashv j_*\), we have
\begin{align*}
  \RMor_{\mathcal{C}}(X, \Phi(A,d,u)) &\sim \operatorname{Map}_{{}^{\mathrm{gpl}}\mathcal{C}}(i^*X, A)\times_{\operatorname{Map}_{{}^\mathrm{gpl} \mathcal{C}}(i^*X, Td)} \RMor_{\operatorname{ker}i^*}(j^*X, d)\\
  &\sim \RMor(\Psi X, (A, d, u))
\end{align*}
where the last equivalence is \eqref{eq:grouplike-gluing-morphisms}:
under the two adjunctions, the maps to the base become
\(a\mapsto ua\) and \(b\mapsto T(b)\circ i^*\lambda_X\).
By \cite[Prop.~2.1.9(1)]{GHOriented},
the pointwise formula for \(\Phi\) therefore extends to an oriented
functor with \(\Psi\dashv\Phi\).
Its unit is the comparison 
\begin{align*}
  X \to i_*i^*X \times_{i_*Tj^*X}j_*j^*X
\end{align*}
which is an equivalence by
Proposition~\ref{prop:grouplike-reconstruction-square}.

To compute the counit \(\Psi\Phi(A,d,u)\to(A,d,u)\), we use the
pullback defining \(\Phi(A,d,u)\). Its base \(i_*Td\) is grouplike,
so this is also an oriented pullback by
Proposition~\ref{prop:grouplike-base-comparison}. Thus \(i^*\) and \(j^*\) preserve it by
Paragraph~\ref{par:oriented-adjoints-exact}. Using
\(i^*\eta_{j_*d}\sim\id_{Td}\), we obtain
\begin{align*}
  i^*\Phi(A,d,u) &\sim A \times_{Td} Td \sim A\\
  j^*\Phi(A,d,u) &\sim 0 \times_0 d \sim d
\end{align*}
The two components of the counit are the projections in these
pullbacks, hence are isomorphisms. A morphism of triples is an
isomorphism whenever its \(A\)- and \(d\)-components are isomorphisms,
since its \(Td\)-component is then an isomorphism as well.
Thus the counit is an isomorphism, and \(\Psi\) and \(\Phi\) are mutually
inverse oriented equivalences.
\end{proof}

\begin{theorem}
\label{thm:grouplike-converse}
Let \(\mathcal A\) be a stable category, \(\mathcal D\) a stable
oriented category, and \(T:\mathcal D\to J(\mathcal A)\) an oriented
exact functor. Form the pullback
\[
\mathcal C\colonsim J(\mathcal A)^{\mathbb D^1}
\times_{J(\mathcal A)^{\{1\}}}\mathcal D
\]
in \(\OrCat\), using target evaluation and \(T\).
The oriented category \(\mathcal C\) is stable, and its two coordinate
projections to \(J(\mathcal A)\) and \(\mathcal D\) are oriented exact.

If \(0\) is the only grouplike object of \(\mathcal D\), then
\(A\mapsto(A,0,0)\) identifies \(J(\mathcal A)\) with
\({}^{\mathrm{gpl}}\mathcal C\). Under this identification, the
functors of Theorem~\ref{thm:grouplike-quotient} are given by
\[
\begin{aligned}
i^*(A,d,u)&\colonsim A,\\
i_*(A)&\colonsim(A,0,0),\\
i^!(A,d,u)&\colonsim\operatorname{fib}(u),
\end{aligned}
\qquad
\begin{aligned}
j_!(d)&\colonsim(0,d,0),\\
j^*(A,d,u)&\colonsim d,\\
j_*(d)&\colonsim(Td,d,\id_{Td}).
\end{aligned}
\]
In particular, \(j_!\) identifies \(\mathcal D\) with \(\ker i^*\),
and the glueing functor \(i^*j_*\) identifies with \(T\).
\end{theorem}

\begin{proof}
By Paragraphs~\ref{par:grouplike-oplax-universal-properties}
and~\ref{par:grouplike-reconstruction-triples}, \(\mathcal C\)
is stable oriented, its coordinate projections are oriented exact,
and its right morphism objects are given by
\eqref{eq:grouplike-gluing-morphisms}.

The six formulas in the statement define oriented functors using
the pullback construction and
\(\operatorname{fib}:\operatorname{Fun}(\mathbb D^1,\mathcal A)\to\mathcal A\).
Substitution in \eqref{eq:grouplike-gluing-morphisms} gives
\[
\begin{aligned}
\RMor_{\mathcal C}((A,d,u),i_*B)
&\sim\operatorname{Map}_{\mathcal A}(A,B),\\
\RMor_{\mathcal C}(i_*B,(A,d,u))
&\sim\operatorname{Map}_{\mathcal A}(B,A)
\times_{\operatorname{Map}_{\mathcal A}(B,Td)}*
\sim\operatorname{Map}_{\mathcal A}(B,\operatorname{fib}(u)),\\
\RMor_{\mathcal C}(j_!e,(A,d,u))
&\sim\RMor_{\mathcal D}(e,d),\\
\RMor_{\mathcal C}((A,d,u),j_*e)
&\sim\RMor_{\mathcal D}(d,e).
\end{aligned}
\]
These natural equivalences give
\(i^*\dashv i_*\dashv i^!\) and \(j_!\dashv j^*\dashv j_*\).
The identities \(i^*i_*\sim\id\) and
\(j^*j_!\sim j^*j_*\sim\id\) show that \(i_*\), \(j_!\), and
\(j_*\) are fully faithful. The formulas also identify
\(\ker i^*\) with the triples \((0,d,0)\) and give \(i^*j_*d\sim Td\).

Finally, suppose zero is the only grouplike object of \(\mathcal D\).
Since \(j^*\) preserves finite biproducts, every grouplike triple has
\(d\sim0\), hence lies in the image of \(i_*\).
Conversely, every \(i_*A\) is grouplike because \(i_*\) preserves
finite biproducts and \(\mathcal A\) is stable. Thus the image of
\(i_*\) is exactly \({}^{\mathrm{gpl}}\mathcal C\).
\end{proof}

\para\label{par:grouplike-oplax-colimit-property}
The glueing diagram that presents \(\mathcal C\) as a lax limit in
Theorem~\ref{thm:grouplike-reconstruction} also presents it as a lax
colimit in \(\mathrm{Cat}^{\mathrm{ex}}\mathord{\boxtimes}\).
For an oriented exact functor \(T:\mathcal D\to\mathcal G\), a lax
colimit of \(\widetilde{T}\) carries a universal lax cocone consisting
of two oriented exact functors and a natural transformation
\[
a:\mathcal G\to\operatorname*{laxcolim}_{\mathrm{Cat}^{\mathrm{ex}}\mathord{\boxtimes}}\widetilde{T},\qquad
b:\mathcal D\to\operatorname*{laxcolim}_{\mathrm{Cat}^{\mathrm{ex}}\mathord{\boxtimes}}\widetilde{T},\qquad
\zeta:b\longrightarrow aT.
\]
Universality means that postcomposing this cocone with oriented exact functors
into any stable oriented category \(\mathcal E\) induces an equivalence
of categories, natural in \(\mathcal E\),
\begin{equation}
\label{eq:grouplike-oplax-colimit-property}
\begin{aligned}
\mathrm{Fun}^{\mathrm{ex}}\mathord{\boxtimes}
  (\operatorname *{laxcolim}_{\mathrm{Cat}^{\mathrm{ex}}\mathord{\boxtimes}}\widetilde{T},\mathcal E)
&\xrightarrow{\ \sim\ }
\bigl(\mathrm{Fun}^{\mathrm{ex}}\mathord{\boxtimes}
  (\mathcal D,\mathcal E)\bigr)^{\mathbb D^1}
\times_{\mathrm{Fun}^{\mathrm{ex}}\mathord{\boxtimes}(\mathcal D,\mathcal E)^{\{1\}}}
\mathrm{Fun}^{\mathrm{ex}}\mathord{\boxtimes}(\mathcal G,\mathcal E),\\
H&\longmapsto\bigl(Ha,\,Hb,\,H\zeta:Hb\to(Ha)T\bigr).
\end{aligned}
\end{equation}
In the displayed pullback, this cocone is the pair
\((H\zeta:Hb\to(Ha)T,\,Ha)\).
\para\textbf{Warning.} Take \(\mathcal G= \mathcal{D} = *\), the terminal oriented category and let \(T=\id_*\colon *\to *\).
In \(\mathrm{Cat}^{\mathrm{ex}}\mathord{\boxtimes}\), the two legs of a
lax cocone into \(\mathcal E\) must pick zero objects. Arrows between
zero objects form a category equivalent to \(*\), so the lax colimit is
\(*\). In \(\OrCat\), a lax cocone is an arbitrary arrow in
\(\mathcal E\). These cocones form \(\mathrm{Fun}\mathord{\boxtimes}(*, \mathcal{E})^{\mathbb{D}^1} \sim \mathrm{Fun}(\mathbb{D}^1, \mathcal{E}_0)
\sim \mathrm{Fun}\mathord{\boxtimes}(J(\mathbb{D}^1), \mathcal{E})\).
The last equivalence follows from the adjunction \(J\dashv(-)_0\)
in Paragraph~\ref{par:classical-space-enrichment}.
Thus the lax colimit is \(J(\mathbb D^1)\).

\begin{proposition}
\label{prop:grouplike-oplax-colimit}
For the glueing functor \(T\colonsim i^*j_*\), the lax colimit of \(\widetilde{T}\)
exists in \(\mathrm{Cat}^{\mathrm{ex}}\mathord{\boxtimes}\).
Write \((a,b,\zeta:b\to aT)\) for its universal cocone.
The canonical comparison functor
\[
\Theta\colon\operatorname*{laxcolim}_{\mathrm{Cat}^{\mathrm{ex}}\mathord{\boxtimes}}\widetilde{T}\longrightarrow\mathcal C,
\qquad a(A)\longmapsto i_*A,\quad b(d)\longmapsto j_*d,\quad
\zeta_d\longmapsto\eta_{j_*d},
\]
is an equivalence of stable oriented categories with inverse
\[
\Xi\colon\mathcal C\longrightarrow\operatorname*{laxcolim}_{\mathrm{Cat}^{\mathrm{ex}}\mathord{\boxtimes}}\widetilde{T},
\qquad X\longmapsto a(i^*X)\times_{a(Tj^*X)}b(j^*X).
\]
The pullback is formed along \(a(i^*\lambda_X)\) and \(\zeta_{j^*X}\).
\end{proposition}

\begin{proof}
The triple \((i_*,j_*,\eta_{j_*})\) is a cocone into \(\mathcal C\), since
\(\eta_{j_*d}:j_*d\to i_*Td\).
By \eqref{eq:grouplike-oplax-colimit-property}, we must show that for every
stable oriented \(\mathcal E\), restriction along this cocone induces an
equivalence of categories
\[
\begin{aligned}
\Theta' \colon
\mathrm{Fun}^{\mathrm{ex}}\mathord{\boxtimes}(\mathcal C,\mathcal E)
&\xrightarrow{\ \sim\ }
\bigl(\mathrm{Fun}^{\mathrm{ex}}\mathord{\boxtimes}(\ker i^*,\mathcal E)\bigr)^{\mathbb D^1}
\times_{\mathrm{Fun}^{\mathrm{ex}}\mathord{\boxtimes}(\ker i^*,\mathcal E)^{\{1\}}}
\mathrm{Fun}^{\mathrm{ex}}\mathord{\boxtimes}({}^{\mathrm{gpl}}\mathcal C,\mathcal E),\\
H&\longmapsto\bigl(Hi_*,\,Hj_*,\,H\eta_{j_*}:Hj_*\to(Hi_*)T\bigr).
\end{aligned}
\]
We construct a right adjoint \(\Xi'\) of \(\Theta'\) as a pointwise
pullback and show that the unit and the counit are equivalences.
For a cocone \((\varphi,\psi,\beta\colon\psi\to\varphi T)\), we have
\[
\begin{aligned}
\operatorname{Map}\bigl(\Theta'(H),(\varphi,\psi,\beta)\bigr)
&\sim
\operatorname{Map}(Hi_*,\varphi)
\times_{\operatorname{Map}(Hj_*,\varphi T)}
\operatorname{Map}(Hj_*,\psi)\\
&\sim
\operatorname{Map}(H,\varphi i^*)
\times_{\operatorname{Map}(H,\varphi Tj^*)}
\operatorname{Map}(H,\psi j^*).
\end{aligned}
\]
In the first line, the maps to the base send \(s\colon Hi_*\to\varphi\) to
\((sT)\circ H\eta_{j_*}\) and \(t\colon Hj_*\to\psi\) to \(\beta\circ t\).
The second equivalence transposes along the adjunctions
\(({-})\circ i_*\dashv({-})\circ i^*\) and
\(({-})\circ j_*\dashv({-})\circ j^*\) induced by \(i^*\dashv i_*\) and
\(j^*\dashv j_*\) on oriented exact functors into \(\mathcal E\).
It sends \(s\) and \(t\) to \(\bar s=(s\,i^*)\circ H\eta\) and
\(\bar t=(t\,j^*)\circ H\lambda\), and the maps to the base become
\(\bar s\mapsto\varphi(i^*\lambda)\circ\bar s\) and
\(\bar t\mapsto(\beta j^*)\circ\bar t\): the transpose of
\((sT)\circ H\eta_{j_*}\) is \(\varphi(i^*\lambda)\circ\bar s\) by
naturality of \(\bar s\) at \(\lambda\), and the transpose of
\(\beta\circ t\) is \((\beta j^*)\circ\bar t\).

Since \(\varphi\) is oriented exact, \(\varphi Tj^*\) takes grouplike values
(Paragraph~\ref{par:exact-grouplike-base}). For each \(X\in\mathcal C\), the cospan
obtained by evaluating \(\varphi(i^*\lambda)\) and \(\beta j^*\) at \(X\)
admits an enriched conical pullback in \(\mathcal E\) by
Proposition~\ref{prop:grouplike-base-comparison}. These pullbacks compute
the ordinary pullback in \(\mathrm{Fun}\mathord{\boxtimes}(\mathcal C,\mathcal E)\)
by the pointwise limit formula applied after the enriched Yoneda embedding
\cite[Props.~3.1.22 and~3.1.25]{HeineStableV2}. We set
\begin{equation}
\label{eq:grouplike-oplax-cocone-extension}
\Xi'(\varphi,\psi,\beta)\colonsim
  (\varphi i^*)\times_{\varphi Tj^*}(\psi j^*).
\end{equation}
This functor preserves zero and commutes with suspension, since the three
terms do and suspension, being an equivalence, preserves pullbacks.
It is therefore oriented exact by \cite[Thms.~9.0.4(1) and~5.3.22(1)]{HeineStableV2}.
Since the oriented exact functors form a full subcategory,
\eqref{eq:grouplike-oplax-cocone-extension} is also a pullback there, so
the preceding calculation gives a natural equivalence
\(\operatorname{Map}(\Theta'(H),(\varphi,\psi,\beta))
\sim\operatorname{Map}(H,\Xi'(\varphi,\psi,\beta))\)
and hence the adjunction \(\Theta'\dashv\Xi'\).

The unit of this adjunction is the map
\[
(H\eta,H\lambda)\colon
H\longrightarrow\Xi'(\Theta'(H))
\sim (Hi_*i^*)\times_{Hi_*Tj^*}(Hj_*j^*).
\]
It is an equivalence: by
Proposition~\ref{prop:grouplike-reconstruction-square}, the maps \(\eta\)
and \(\lambda\) exhibit \(\id_{\mathcal C}\) as the pullback
\((i_*i^*)\times_{i_*Tj^*}(j_*j^*)\) over a base with grouplike values,
and \(H\) preserves such pullbacks
(Paragraph~\ref{par:exact-grouplike-base}).

For the counit, restricting \eqref{eq:grouplike-oplax-cocone-extension}
along \(i_*\) and \(j_*\) gives
\[
\Xi'(\varphi,\psi,\beta)\,i_*\sim\varphi\times_00\sim\varphi,
\qquad
\Xi'(\varphi,\psi,\beta)\,j_*\sim\varphi T\times_{\varphi T}\psi\sim\psi,
\]
using \(i^*i_*\sim\id\), \(j^*i_*\sim0\) and \(j^*j_*\sim\id\).
These identifications are the two components of the counit, being the
transposes of the projections \(\Xi'(\varphi,\psi,\beta)\to\varphi i^*\)
and \(\Xi'(\varphi,\psi,\beta)\to\psi j^*\). A map of cocones is an
isomorphism whenever both of its components are, so the counit is an
equivalence too.
\end{proof}

\para\label{par:grouplike-oplax-pushout-inverse} Corollary~\ref{cor:grouplike-pushout-reconstruction} gives a second
reconstruction of \(\mathcal C\), with \(i^!\) and \(j_!\) in the roles
of \(i^*\) and \(j_*\) and with glueing functor \(i^!j_!\sim\Omega T\)
(Proposition~\ref{prop:grouplike-gluing-triangle}). It uses the oplax
limit and colimit, obtained from
Paragraph~\ref{par:grouplike-oplax-universal-properties} and
\eqref{eq:grouplike-oplax-colimit-property} by replacing evaluation at
\(1\) with evaluation at \(0\): an object of the oplax limit is a triple
\((B,d,v\colon i^!j_!d\to B)\), and an oplax cocone is a triple
\((\varphi,\psi,\beta\colon\varphi\,i^!j_!\to\psi)\).

Dualizing the proofs of Theorem~\ref{thm:grouplike-reconstruction} and
Proposition~\ref{prop:grouplike-oplax-colimit}, the functors
\[
X\mapsto\bigl(i^!X,\,j^*X,\,i^!j_!j^*X\to i^!X\bigr),
\qquad
(B,d,v)\mapsto i_*B+_{i_*i^!j_!d}j_!d
\]
are mutually inverse equivalences between \(\mathcal C\) and the oplax
limit, and the cocone \((i_*,j_!,\epsilon_{j_!})\) exhibits
\(\mathcal C\) as the oplax colimit.

\Needspace{19\baselineskip}
\subsection{Grouplessness and splitting}
\label{subsec:grouplike-reconstruction-consequences}

\begin{proposition}
\label{prop:groupless-complement-criterion}
The following conditions are equivalent:
\begin{enumerate}[label=\textup{(\roman*)},leftmargin=2.3em]
\item \(\ker i^*\) is groupless.
\item \(\mathcal C\) admits grouplike loops.
\item \(\mathcal C\) admits grouplike suspensions.
\end{enumerate}
Under these conditions, the composite
\(\epsilon_Y\circ i_*(-)\circ\eta_X\) induces a natural equivalence
\begin{equation}
\label{eq:groupless-complement-units}
\operatorname{Map}_{{}^{\mathrm{gpl}}\mathcal C}(i^*X,i^!Y)
\xrightarrow{\ \sim\ }
\operatorname{Map}_{\mathcal C}(X,Y)^\times
\end{equation}
for every \(X,Y\in\mathcal C\).
\end{proposition}

\begin{proof}
Corollary~\ref{cor:groupless-kernels} proves
\textup{(ii)}\(\Rightarrow\)\textup{(i)} and
\textup{(iii)}\(\Rightarrow\)\textup{(i)}.
Assume \(\ker i^*\) is groupless. By
Proposition~\ref{prop:groupless-criteria}, the loop spaces at zero
of its mapping spaces are contractible. Taking cores and then
ordinary loops at zero in \eqref{eq:grouplike-gluing-morphisms}
therefore gives
\[
\begin{aligned}
{}^{\mathrm{gpl}}\Omega\operatorname{Map}_{\mathcal C}(X,Y)
&\sim\operatorname{Map}_{{}^{\mathrm{gpl}}\mathcal C}(i^*X,\Omega i^*Y)
\times_{\operatorname{Map}_{{}^{\mathrm{gpl}}\mathcal C}(i^*X,\Omega Tj^*Y)}*\\
&\sim\operatorname{Map}_{{}^{\mathrm{gpl}}\mathcal C}(i^*X,\Omega i^!Y),
\end{aligned}
\]
where the second equivalence uses the fiber sequence
\(i^!Y\to i^*Y\to Tj^*Y\) of
Proposition~\ref{prop:grouplike-gluing-triangle}.
The two adjunctions and stability of the grouplike part identify
the last space as
\[
\begin{aligned}
\operatorname{Map}_{\mathcal C}(X,i_*\Omega i^!Y)
&\sim\operatorname{Map}_{{}^{\mathrm{gpl}}\mathcal C}(i^*X,\Omega i^!Y)\\
&\sim\operatorname{Map}_{\mathcal C}(i_*\Sigma i^*X,Y).
\end{aligned}
\]
Thus \(i_*\Omega i^!Y\) is the grouplike loop of \(Y\), and
\(i_*\Sigma i^*X\) is the grouplike suspension of \(X\).

With grouplike loops established,
Theorem~\ref{thm:classical-adjoints} and \(i^*\dashv i_*\) give
\[
\begin{aligned}
\operatorname{Map}_{\mathcal C}(X,Y)^\times
&\sim\operatorname{Map}_{\mathcal C}(X,i_*i^!Y)\\
&\sim\operatorname{Map}_{{}^{\mathrm{gpl}}\mathcal C}(i^*X,i^!Y).
\end{aligned}
\]
The inverse equivalence is induced by the stated unit--counit
composite.
\end{proof}

\begin{corollary}
\label{cor:grouplike-splitting}
The following conditions are equivalent:
\begin{enumerate}[label=\textup{(\roman*)},leftmargin=2.3em]
\item \(T\sim0\).
\item The comparison \(\sigma:i^!\to i^*\) is an isomorphism.
\item \(\ker i^*=\ker i^!\) as full oriented subcategories of
\(\mathcal C\).
\item The oriented functor
\[
(i^*,j^*):\mathcal C\longrightarrow
{}^{\mathrm{gpl}}\mathcal C\times\ker i^*
\]
is an equivalence.
\end{enumerate}
Under these conditions, an inverse to \((i^*,j^*)\) is given by
\[
(A,d)\longmapsto i_*A\oplus j_!d.
\]

If \(\ker i^*\) is groupless, the recollement splits if and only if
\(\mathcal C\) has a largest full groupless subcategory. When it
exists, this subcategory is the common kernel \(\ker i^*=\ker i^!\).
\end{corollary}

\begin{proof}
The glueing triangle \eqref{eq:grouplike-gluing-triangle} gives
\(\operatorname{cofib}(\sigma_X)\sim Tj^*X\).
Thus \textup{(i)} implies \textup{(ii)}. Conversely, under
\textup{(ii)}, taking \(X=j_!d\) gives \(Td\sim0\) for every
\(d\in\ker i^*\), since \(j^*j_!d\sim d\).
Condition \textup{(ii)} implies \textup{(iii)} because isomorphic
functors have the same kernel. Conversely, if the kernels coincide,
Proposition~\ref{prop:grouplike-gluing-triangle} gives
\[
\Omega Td\sim i^!j_!d\sim0
\]
for every \(d\in\ker i^*\), hence \(T\sim0\).

If \(T\sim0\), Theorem~\ref{thm:grouplike-reconstruction}
identifies \(\mathcal C\) with pairs \((A,d)\), since the space of
attaching maps \(A\to0\) is contractible. This equivalence is
\((i^*,j^*)\), proving \textup{(iv)}. Both functors preserve
biproducts, and
\[
(i^*,j^*)(i_*A\oplus j_!d)\sim(A,d),
\]
which gives the stated inverse.

Assume \textup{(iv)}. The equivalence \((i^*,j^*)\)
identifies \(j^*\) with the second projection. Since \(0\) is
terminal in \({}^{\mathrm{gpl}}\mathcal C\), this projection has
right adjoint \(d\mapsto(0,d)\). As \(j^*\dashv j_*\), uniqueness
of right adjoints therefore gives
\[
(i^*j_*d,\;j^*j_*d)\sim(0,d).
\]
Taking first components yields \(Td=i^*j_*d\sim0\), naturally in
\(d\), proving \textup{(i)}.

Suppose now that \(\ker i^*\) is groupless. By
Theorem~\ref{thm:grouplike-quotient}, \(\ker i^!\) is groupless as well.
If \(T\sim0\), then \(i^!\sim i^*\) by \textup{(ii)}.
For any object \(X\) of a full groupless subcategory,
\eqref{eq:groupless-complement-units} gives
\[
\operatorname{Map}_{{}^{\mathrm{gpl}}\mathcal C}(i^*X,i^*X)
\sim\operatorname{Map}_{\mathcal C}(X,X)^\times\sim *.
\]
Thus \(\id_{i^*X}\sim0\), hence \(i^*X\sim0\).
Every full groupless subcategory is therefore contained in
\(\ker i^*\), which is itself groupless. Conversely, if \(T\not\sim0\), choose \(d\in\ker i^*\) with
\(Td\not\sim0\). A largest full groupless subcategory would contain both \(j_*d\in\ker i^!\) and \(j_!\Sigma d\in\ker i^*\).
Equation~\eqref{eq:groupless-complement-units},
Proposition~\ref{prop:grouplike-gluing-triangle}, and exactness of
\(T\) give
\[
\begin{aligned}
\operatorname{Map}_{\mathcal C}(j_*d,j_!\Sigma d)^\times
&\sim\operatorname{Map}_{{}^{\mathrm{gpl}}\mathcal C}
(Td,\Omega T\Sigma d)\\
&\sim\operatorname{Map}_{{}^{\mathrm{gpl}}\mathcal C}(Td,Td).
\end{aligned}
\]
The identity of \(Td\) therefore gives a nonzero additive unit from
\(j_*d\) to \(j_!\Sigma d\). By fullness this would also be a nonzero
additive unit in the proposed subcategory, contradicting grouplessness.
\end{proof}
\Needspace{14\baselineskip}
\section{Categorical spectra}
\label{sec:grouplike-categorical-spectra}

\subsection{Categorical spectra and their grouplike part}
\label{subsec:categorical-spectra-generalities}
\label{par:preliminary-categorical-spectra}

\para A \emph{categorical spectrum} is a sequence of pointed
\(\infty\)-categories \((E_n)_{n\geq0}\), together with structure
equivalences \(E_n\sim\Omega E_{n+1}\), where \(\Omega E_{n+1}\)
is the \(\infty\)-category of endomorphisms of the basepoint.
Stefanich describes the underlying category by this tower
\cite[Rem.~13.2.2]{StefanichHQS}. Heine's bioriented enhancement
has the following presentation.
\[
\CatSp\colonsim\lim\bigl(
\cdots\xrightarrow{\Omega}\inftybicat_*
\xrightarrow{\Omega}\inftybicat_*^{\mathrm{cop}}
\xrightarrow{\Omega}\inftybicat_*\bigr).
\]
The limit is taken in reduced bioriented categories; the alternating
conjugations record the bioriented type of \(\Omega\)
\cite[Defs.~5.2.1 and~5.2.6]{HeineStableV2}.
The shift satisfies \((\Sigma E)_n\sim E_{n+1}\)
\cite[Prop.~5.2.19]{HeineStableV2}. The bioriented category \(\CatSp\)
is presentable and bistable \cite[Cor.~5.2.21]{HeineStableV2}.

\para\label{par:shifted-level-evaluation}
Evaluation at level zero has a bioriented left adjoint
\(\Sigma^\infty\dashv\Omega^\infty\)
\cite[Not.~5.2.11--5.2.12]{HeineStableV2}.
Write
\[
\mathbb F\colonsim\Sigma^\infty S^0,
\qquad
E_n\sim\Omega^\infty\Sigma^nE
\quad(n\geq0),
\]
where \(S^0\) is the pointed two-object discrete category.
The enriched adjunction gives
\begin{equation}
\label{eq:categorical-unit-evaluation}
\RMor_{\CatSp}(\mathbb F,\Sigma^nE)\sim E_n.
\end{equation}
We write \({}^{\mathrm{gpl}}\Omega^\infty:\Sp\to\mathcal S_*\)
for the ordinary infinite loop space functor.

\para\label{lem:catsp-heightwise-limits}
Small limits in \(\CatSp\) are computed levelwise, and the level
evaluations jointly detect isomorphisms.  Both facts follow from
its presentation as a limit of presentable categories and right
adjoints \cite[Def.~3.3.1]{MasudaCatSp}.

\para\label{par:deloopable-recognition}
Masuda lifts the endomorphism tower to commutative monoid objects
\cite[Prop.~3.3.7]{MasudaCatSp}. In particular, \(\Omega^\infty\)
takes values in \(\EinfMon(\inftycat)\). Stefanich shows that this
functor has a fully faithful left adjoint \cite[Prop.~13.4.14]{StefanichHQS},
\[
B^\infty:\EinfMon(\inftycat)\rightleftarrows\CatSp:\Omega^\infty.
\]
In the bioriented model, Heine identifies its essential image with
the \textit{deloopably connective} categorical spectra \cite[Prop.~5.2.26]{HeineStableV2}.%
\footnote{The qualifier \emph{deloopably} distinguishes this condition from
Postnikov connectivity, which arises from the Postnikov factorization systems
of Gepner and Heine \cite[Sec.~3.3]{GHPosets}. We will study Postnikov
connectivity in a forthcoming paper on oriented \(t\)-structures.}
For a symmetric monoidal \(\infty\)-category \(M\), the levels are
its iterated univalent categorical deloopings \cite[Ex.~3.3.10]{MasudaCatSp},
\[
B^\infty M\sim(M,BM,B^2M,B^3M,\ldots).
\]
In particular, the categorical sphere is
\begin{equation}
\label{eq:categorical-sphere-finite-sets}
\mathbb F\sim B^\infty\operatorname{Fin}^{\simeq},
\qquad
\Omega^\infty\mathbb F\sim\operatorname{Fin}^{\simeq},
\end{equation}
where addition is disjoint union
\cite[Def.~3.3.11]{MasudaCatSp}.
The object \(\mathbb F\) is the unit of the stabilized Gray smash
product \(\boxwedge\) on \(\CatSp\). Masuda constructs this product
using the lax Gray tensor, with the tensor factors in the reverse of
our order \cite[p.~14 and Thm.~4.2.1]{MasudaCatSp}. In our oplax
convention, \(\Sigma^\infty\) is monoidal
\cite[Cor.~5.3.6]{HeineStableV2}.

\para Ordinary spectra are precisely the categorical spectra whose
levels are spaces.  Their inclusion \(\iota:\Sp\hookrightarrow\CatSp\)
has an underlying left adjoint \(\tau_0\) and right adjoint
\(\operatorname{pic}\), as observed by Stefanich
\cite[Rem.~13.3.2]{StefanichHQS}.%
\footnote{Masuda denotes the right adjoint by \((-)^{\le-\infty}\)
  and calls it the underlying spectrum functor
  \cite[Rem.~3.4.10]{MasudaCatSp}.  Heine calls it the
  \emph{Picard spectrum functor}, with notation \(\operatorname{pic}\)
  \cite[Def.~5.2.32 and Lem.~5.2.33]{HeineStableV2}.}
The left adjoint takes the groupoid completion of each level and
then spectrifies \cite[Rem.~6.1.20]{HeineStableV2}.
Stefanich's levelwise description of the right adjoint
\cite[Rem.~13.4.20]{StefanichHQS} reads
\begin{equation}
\label{eq:picard-spectrum-levels}
(\operatorname{pic}E)_n\sim\operatorname{Pic}(E_n),
\end{equation}
where \(\operatorname{Pic}(M)\subseteq M^{\simeq}\) is the subspace
of additively invertible objects
\cite[Def.~5.2.31]{HeineStableV2}.

\begin{proposition}
\label{prop:catsp-intrinsic-classical-core}
\label{ex:classical-core-categorical-spectra}
The inclusion \(\iota\) identifies \(\Sp\) with the full oriented
subcategory \({}^{\mathrm{gpl}}\CatSp\).
\end{proposition}

\begin{proof}
The inclusion preserves finite biproducts, so an additive inverse
of the identity of an ordinary spectrum remains an additive inverse
in \(\CatSp\).  Conversely, if \(E\) is grouplike, so is every
\(\Sigma^nE\).  By Theorem~\ref{thm:grouplike-characterizations},
the right morphism object in
\eqref{eq:categorical-unit-evaluation} is then a space for every
\(n\geq0\).  Thus every level \(E_n\) is a space, and \(E\) is
an ordinary spectrum.
\end{proof}

\begin{corollary}
\label{lem:classical-spectrum-inclusion}
The adjunctions
\[
\tau_0:\CatSp\rightleftarrows\Sp:\iota,
\qquad
\iota:\Sp\rightleftarrows\CatSp:\operatorname{pic}
\]
are bispectral bioriented adjunctions.  For every \(E\in\CatSp\), there are
natural isomorphisms
\[
\begin{aligned}
\iota\tau_0E&\sim{}^{\mathrm{gpl}}\Sigma\Omega E
\sim\iota\mathbb S\boxwedge E\sim E\boxwedge\iota\mathbb S,\\
\iota\operatorname{pic}E&\sim{}^{\mathrm{gpl}}\Omega\Sigma E,
\end{aligned}
\]
where \(\mathbb S\) is the ordinary sphere spectrum.
\end{corollary}

\begin{proof}
The preceding proposition and Theorem~\ref{thm:classical-adjoints}
give the grouplike loop and suspension formulas.  The argument of
Remark~\ref{rem:bioriented-grouplike-adjoints} applies to the bispectral
enrichment of \(\CatSp\).  Tensoring by \(A\in\CatSp\) on either side
preserves finite coproducts, and the corresponding cotensors preserve
finite products.  All four functors therefore preserve biproducts and
grouplike objects.  By the preceding proposition, \(\iota\) preserves
left and right spectral tensors and cotensors, so
\cite[Prop.~3.1.11]{HeineStableV2} gives both bispectral adjunctions.
The smashing formula is Masuda's monoidal localization theorem
\cite[Prop.~4.3.7]{MasudaCatSp}.
\end{proof}

\para In the notation of Section~\ref{sec:decomposition-reconstruction},
we therefore have
\[
i^*=\tau_0,\qquad i_*=\iota,\qquad i^!=\operatorname{pic},
\qquad T=\tau_0j_*:\ker\tau_0\longrightarrow\Sp.
\]
Thus \(j_!\) is the inclusion of \(\ker\tau_0\), whereas
\(j_*\) identifies it with \(\ker(\operatorname{pic})\).
Both kernels are groupless by Corollary~\ref{cor:groupless-kernels}.
We suppress \(\iota\) on ordinary spectra.

\begin{proposition}
\label{prop:nogrouplike-not-groupless}
\label{ex:nogrouplike-not-groupless}
There exists a stable oriented category \(\mathcal D\) such that:
\begin{enumerate}
  \item \(\mathcal{D}\) is not groupless;
  \item \({}^{\mathrm{gpl}}\mathcal{D} \sim 0\);
  \item \(\mathcal{D}\) admits neither grouplike loops, nor grouplike suspensions.
\end{enumerate}
\end{proposition}

\begin{proof}
Let \(\mathcal D\colonsim(\CatSp\setminus\Sp)\cup\{0\}\)
be the full oriented subcategory of \(\CatSp\) consisting of zero
and all categorical spectra that are not ordinary spectra.

To check stability, first note that \(\mathcal D\) is closed under
oriented shifts and finite biproducts.  Indeed, if
\(\id_{X\oplus Y}+a\sim0\), the summand maps
\(X\xrightarrow{i_X}X\oplus Y\xrightarrow{p_X}X\) give
\[
\id_X+p_Xai_X
\sim p_X(\id_{X\oplus Y}+a)i_X\sim0,
\]
and similarly for \(Y\).  Hence \(X,Y\in\mathcal D\) and
\(X\oplus Y\in\Sp\) imply \(X\sim0\sim Y\).
Now let \(f:X\to Y\) be a morphism in \(\mathcal D\), and assume that its oriented left fiber in \(\CatSp\) is grouplike. Then
\begin{eqnarray*}
  j^*(0 \opull_Y X) \sim 0 \opull_{j^*Y}j^*X \sim 0
\end{eqnarray*}
where for preservation of oriented pullbacks we used that \(j^*:\CatSp\to\ker\tau_0\) is oriented exact, 
and for the last equivalence we used that the only grouplike object of \(\ker\tau_0\) is \(0\).
By Lemma~\ref{lem:oriented-pasting-vanishing} we therefore get \(j^*Y \sim 0\), and in turn also \(j^*X \sim 0\).
By Corollary~\ref{cor:quotient-joint-conservativity}, \(X\) and
\(Y\) are ordinary spectra.  Since they belong to \(\mathcal D\),
both are zero, and hence \(0\opull_Y X\sim 0\). Similarly one deals with the right oriented pullback, and the left/right oriented pushouts.
Thus the ambient oriented fibers and cofibers stay in \(\mathcal D\), proving its stability.
Its inclusion preserves biproducts, so the shear criterion also
shows that its intrinsic grouplike objects are exactly its ordinary
spectra, namely zero.

To see why \(\mathcal D\) is not groupless, take
\(\mathbb F\oplus\mathbb S\). This object belongs to \(\mathcal D\):
otherwise its retract \(\mathbb F\) would be grouplike, contrary
to Warning~\ref{ex:classical-shifted-test-necessary}.
The endomorphisms
\[
p=\begin{pmatrix}0&0\\0&\id_{\mathbb S}\end{pmatrix},
\qquad
-p=\begin{pmatrix}0&0\\0&-\id_{\mathbb S}\end{pmatrix}
\]
satisfy \(p+(-p)\sim0\), but \(p\not\sim0\), since restriction
to the \(\mathbb S\)-summand recovers \(\id_{\mathbb S}\).
Consequently 
\[\operatorname{Map}_{\mathcal D}(\mathbb{F}\oplus \mathbb{S}, \mathbb{F}\oplus \mathbb{S})^\times\]
has distinct components containing zero and \(p\).
Since \(\ker i^*_{\mathcal D}=\mathcal D\),
Proposition~\ref{prop:groupless-complement-criterion} now shows that
\(\mathcal D\) admits neither grouplike loops nor grouplike
suspensions.
\end{proof}

\subsection{Computing grouplike adjoints}

\begin{lemma}
\label{lem:picard-trivial-delooping}
Let \(M\) be a symmetric monoidal \(\infty\)-category with
\(\operatorname{Pic}(M)\sim *\).  Then
\[
\operatorname{Pic}(B^nM)\sim *\quad(n\geq0),
\qquad \operatorname{pic}(B^\infty M)\sim0.
\]
\end{lemma}

\begin{proof}
The univalent delooping \(BM\) has connected core
\cite[Prop.~4.1.20]{HeineStableV2}, with based loop space
\[
{}^{\mathrm{gpl}}\Omega(BM)^{\simeq}
\sim\operatorname{Pic}(M)\sim *.
\]
It follows that \((BM)^{\simeq}\) is contractible.
Every object of \(BM\) is equivalent to the monoidal unit, so
\(\operatorname{Pic}(BM)=(BM)^{\simeq}\).
Iterating gives \(\operatorname{Pic}(B^nM)\sim *\) for every
\(n\), so \eqref{eq:picard-spectrum-levels} gives
\(\operatorname{pic}(B^\infty M)\sim0\).
\end{proof}

\para\label{par:reflection-of-delooping}
For a symmetric monoidal \(\infty\)-category \(M\), the ordinary spectrum
\(\tau_0B^\infty M\) is the connective spectrum corresponding to the
group completion \(|M|^{\mathrm{gp}}\) of its classifying space
under the recognition equivalence \cite[Rem.~5.2.6.26]{LurieHA}.
Indeed, for every ordinary spectrum \(E\), we have natural equivalences
\[
\begin{aligned}
\operatorname{Map}_{\Sp}\bigl(B^\infty(|M|^{\mathrm{gp}}),E\bigr)
&\sim\operatorname{Map}_{\operatorname{Grp}_{\mathbb E_\infty}(\mathcal S)}
  (|M|^{\mathrm{gp}},{}^{\mathrm{gpl}}\Omega^\infty E)\\
&\sim\operatorname{Map}_{\EinfMon(\mathcal S)}
  (|M|,{}^{\mathrm{gpl}}\Omega^\infty E)\\
&\sim\operatorname{Map}_{\EinfMon(\inftycat)}(M,\Omega^\infty\iota E)\\
&\sim\operatorname{Map}_{\CatSp}(B^\infty M,\iota E).
\end{aligned}
\]

\begin{corollary}
\label{cor:picard-trivial-delooping-embedding}
The functor
\[
j^*B^\infty\colon\EinfMon(\inftycat)\to\ker\tau_0
\]
is fully faithful on the full subcategory spanned by those \(M\) with
\(\operatorname{Pic}(M)\sim *\). The essential image of this restriction
consists of the \(d\) for which \(j_*d\) is deloopably connective. For every such \(M\),
\[
T(j^*B^\infty M)\sim\tau_0 B^\infty M\in\Sp_{\geq0},
\qquad
{}^{\mathrm{gpl}}\Omega^\infty T(j^*B^\infty M)\sim |M|^{\mathrm{gp}}.
\]
For arbitrary \(d\in\ker\tau_0\), put \(M_n=(j_*d)_n\). Then
\[
\operatorname{Pic}(M_n)\sim *\quad(n\geq0),
\qquad
d\sim\operatorname*{colim}_{n\geq0}\Sigma^{-n}j^*B^\infty M_n.
\]
\end{corollary}

\begin{proof}
By Lemma~\ref{lem:picard-trivial-delooping}, \(B^\infty M\) lies in
\(\ker(\operatorname{pic})\) when \(\operatorname{Pic}(M)\sim *\).
On this kernel \(j^*\) is inverse to \(j_*\), so full faithfulness follows
from that of \(B^\infty\), and the formulas for \(T=\tau_0j_*\) follow
from Paragraph~\ref{par:reflection-of-delooping}.
For any \(d\), \eqref{eq:picard-spectrum-levels} gives
\(\operatorname{Pic}(M_n)\sim *\). If \(j_*d\) is deloopably connective,
\(B^\infty M_0\sim j_*d\) by Paragraph~\ref{par:deloopable-recognition},
which identifies the essential image. Applying \(j^*\), which preserves
colimits and shifts, to Masuda's presentation of \(j_*d\)
\cite[Cor.~3.5.2]{MasudaCatSp} gives the asserted colimit.
\end{proof}

\begin{example}[The free additive monoid]
\label{ex:classical-approximations-differ}
Let \(\mathrm H\mathbb N\colonsim B^\infty\mathbb N\), with
\(\mathbb N\) regarded as a discrete symmetric monoidal category.
This is the underlying categorical spectrum of Heine's
Eilenberg--Mac Lane rig spectrum for \(\mathbb N\)
\cite[Def.~5.4.11]{HeineStableV2}.
Its only additive unit is zero, and its group completion is the
discrete group \(\mathbb Z\).  Lemma~\ref{lem:picard-trivial-delooping} and Paragraph~\ref{par:reflection-of-delooping} give
\[
\operatorname{pic}(\mathrm H\mathbb N)\sim0,
\qquad \tau_0(\mathrm H\mathbb N)\sim\mathrm H\mathbb Z.
\]
\end{example}

\begin{example}[The ordered additive monoid]
\label{ex:classically-invisible-spectrum}
Let \(E\colonsim B^\infty(\mathbb N,\leq,+)\).
Its two ordinary approximations both vanish:
\[
\operatorname{pic}E\sim0,\qquad \tau_0E\sim0.
\]
Indeed, the only additively invertible object of
\((\mathbb N,\leq,+)\) is zero, with no nonidentity automorphisms,
so Lemma~\ref{lem:picard-trivial-delooping} applies.
Its classifying space is contractible, since zero is initial,
which gives the second assertion.  Nevertheless \(E\not\sim0\),
because its zeroth level is the nonterminal category
\((\mathbb N,\leq)\).
Thus \(\tau_0\) and \(\operatorname{pic}\) together need not
detect isomorphisms.
\end{example}

\subsection{The complementary sphere}
\para We call the fiber \(\mathbb K\) of the reflection unit
\(\mathbb F\to\mathbb S\) the \emph{complementary sphere}:
\[
\mathbb K\colonsim0\times_{\mathbb S}\mathbb F
\sim j_!j^*\mathbb F\in\ker\tau_0.
\]
\begin{proposition}
\label{prop:categorical-complementary-unit}
We have
\begin{equation}
\label{eq:categorical-complementary-unit}
\begin{gathered}
j_*\mathbb K\sim\mathbb F,\qquad
T\mathbb K\sim\mathbb S,\qquad
\operatorname{pic}\mathbb K\sim\Sigma^{-1}\mathbb S,\qquad
\RMor_{\ker\tau_0}(\mathbb K,\mathbb K)
\sim\operatorname{Fin}^{\simeq}.
\end{gathered}
\end{equation}
\end{proposition}

\begin{proof}
Since \(\mathbb F\sim B^\infty\operatorname{Fin}^{\simeq}\),
Lemma~\ref{lem:picard-trivial-delooping} gives \(\operatorname{pic}\mathbb F\sim0\).
The cofiber formula of Theorem~\ref{thm:grouplike-quotient} therefore gives
\[
j_*\mathbb K\sim j_*j^*\mathbb F
\sim\mathbb F+_{\operatorname{pic}\mathbb F}0\sim\mathbb F.
\]
Hence \(T\mathbb K\sim\tau_0j_*\mathbb K\sim\mathbb S\), and
Proposition~\ref{prop:grouplike-gluing-triangle} gives
\(\operatorname{pic}\mathbb K\sim\Omega T\mathbb K\sim\Sigma^{-1}\mathbb S\).

Finally, full faithfulness of \(j_*\), followed by
\eqref{eq:categorical-unit-evaluation}, gives
\[
\RMor_{\ker\tau_0}(\mathbb K,\mathbb K)
\sim\RMor_{\CatSp}(\mathbb F,\mathbb F)
\sim\Omega^\infty\mathbb F
\sim\operatorname{Fin}^{\simeq}.
\]
\end{proof}

\begin{corollary}
\label{cor:categorical-spectra-nonsplitting}
The decomposition of \(\CatSp\) into its grouplike part and its
complement does not split.  Moreover, \(\CatSp\) has no largest
full groupless subcategory.
\end{corollary}

\begin{proof}
The glueing functor is nonzero because \(T\mathbb K\sim\mathbb S\).
Since \(\CatSp\) admits grouplike loops, \(\ker\tau_0\) is groupless
by Corollary~\ref{cor:groupless-kernels}. Both assertions follow
from Corollary~\ref{cor:grouplike-splitting}.
\end{proof}

\Needspace{8\baselineskip}
\subsection{Attaching maps and decomposability}
\label{subsec:attaching-maps-decomposability}

\para We construct a countably infinite family of pairwise inequivalent
categorical spectra with the same grouplike reflection, Picard spectrum
and complementary object. Attaching along the first summand inclusion
gives a biproduct of two nonzero objects. All other members of the family,
including the one obtained by attaching along the diagonal, are indecomposable.

\para Call an object \emph{decomposable} if it is a biproduct of two nonzero
objects, and \emph{indecomposable} if it is nonzero and not decomposable.
We write \(M_2(\mathbb N)\) for the rig of \(2\times2\) matrices
\(M=(m_{ij})\) with entries in \(\mathbb N=\{0,1,2,\ldots\}\). The entry
\(m_{ij}\) lies in row \(i\) and column \(j\). Addition is entrywise and
multiplication is by the usual row-by-column rule. Our matrices act on
columns, as in the shear of
Theorem~\ref{thm:grouplike-characterizations}\textup{(ii)}.

\para\label{par:categorical-spectrum-reconstruction}
By Theorem~\ref{thm:grouplike-reconstruction}, a triple
\((A,e,u\colon A\to Te)\), with \(A\in\Sp\) and \(e\in\ker\tau_0\),
corresponds to the categorical spectrum
\[
X\sim A\times_{Te}j_*e,
\]
the pullback of the reflection unit \(j_*e\to Te\sim\tau_0j_*e\) along \(u\),
with \(\tau_0X\sim A\) and \(j^*X\sim e\). The right adjoint
\(\operatorname{pic}\) preserves this pullback, and
\(\operatorname{pic}(j_*e)\sim0\), so
\[
\operatorname{pic}X\sim\operatorname{fib}(u).
\]
Thus the three invariants \(\tau_0X\), \(j^*X\), and \(\operatorname{pic}X\)
see the attaching map \(u\) only through its fiber.

\para\label{par:attaching-reflection-unit} The categorical spectrum \(\mathrm H\mathbb N=B^\infty\mathbb N\)
of Example~\ref{ex:classical-approximations-differ} has
\(\operatorname{pic}(\mathrm H\mathbb N)\sim0\), so its unit
\(\mathrm H\mathbb N\to j_*j^*\mathrm H\mathbb N\) is an equivalence.
Thus \(T(j^*\mathrm H\mathbb N)=\tau_0j_*j^*\mathrm H\mathbb N
\sim\mathrm H\mathbb Z\), and
\(j_!j^*\mathrm H\mathbb N\sim0\times_{\mathrm H\mathbb Z}\mathrm H\mathbb N\)
is the fiber of the reflection unit
\(\eta_{\mathrm H\mathbb N}\colon\mathrm H\mathbb N\to\mathrm H\mathbb Z\).
By additivity, \(T(j^*\mathrm H\mathbb N\oplus j^*\mathrm H\mathbb N)
\sim\mathrm H\mathbb Z\oplus\mathrm H\mathbb Z\). 
\Needspace{16\baselineskip}
\begin{proposition}
\label{prop:attaching-maps-decomposability}
Under the equivalence of Theorem~\ref{thm:grouplike-reconstruction},
consider the categorical spectra
\[
X_r\;\leftrightsquigarrow\;
\bigl(\mathrm H\mathbb Z,\,j^*\mathrm H\mathbb N\oplus j^*\mathrm H\mathbb N,\,
\mathrm H\mathbb Z\xrightarrow{u_r}\mathrm H\mathbb Z\oplus\mathrm H\mathbb Z\bigr),
\qquad u_r=(\id,r\,\id),\quad r\geq0.
\]
Let \(\eta\colon\mathrm H\mathbb N\to\mathrm H\mathbb Z\) be the reflection unit.
Then \(X_r\) is the pullback of
\[
\mathrm H\mathbb N\xrightarrow{r\eta}\mathrm H\mathbb Z
\xleftarrow{\eta}\mathrm H\mathbb N.
\]
In particular,
\[
X_{\mathrm{split}}\colonsim X_0\sim\mathrm H\mathbb N\oplus j_!j^*\mathrm H\mathbb N,
\qquad
X_\Delta\colonsim X_1\sim\mathrm H\mathbb N\times_{\mathrm H\mathbb Z}\mathrm H\mathbb N.
\]
The \(X_r\) are pairwise inequivalent, and only \(X_0\) is decomposable. For every \(r\geq0\),
\[
\tau_0X_r\sim\mathrm H\mathbb Z,\qquad
\operatorname{pic}X_r\sim\Omega\mathrm H\mathbb Z,\qquad
j^*X_r\sim(j^*\mathrm H\mathbb N)^{\oplus2}.
\]
Regard \(u_r\) as the column \(\binom{1}{r}\). For all \(r,s\geq0\),
\(j^*\) induces an equivalence
\begin{equation}\label{eq:attachment-endomorphisms}
\operatorname{Map}_{\CatSp}(X_r,X_s)
\sim\{M\in M_2(\mathbb N)\mid Mu_r\in\mathbb N u_s\}.
\end{equation}
Addition and composition correspond to matrix addition and multiplication.
\end{proposition}

\begin{proof}
By Paragraphs~\ref{par:categorical-spectrum-reconstruction}
and~\ref{par:attaching-reflection-unit}, \(X_r\) is the pullback of
\(\eta\oplus\eta\) along \(u_r=(\id,r\,\id)\), hence the pullback of
\(r\eta\) and \(\eta\).

For \(r=0\), the left map factors through the zero object, so pullback
pasting and semiadditivity give
\[
X_0\sim\mathrm H\mathbb N\times_0
(0\times_{\mathrm H\mathbb Z}\mathrm H\mathbb N)
\sim\mathrm H\mathbb N\oplus\operatorname{fib}(\eta)
\sim\mathrm H\mathbb N\oplus j_!j^*\mathrm H\mathbb N.
\]
Both summands are nonzero since their common complementary object
\(j^*\mathrm H\mathbb N\) has image \(\mathrm H\mathbb Z\) under \(T\).

The first two entries of the triple give \(\tau_0X_r\) and \(j^*X_r\).
By Paragraph~\ref{par:categorical-spectrum-reconstruction},
\(\operatorname{pic}X_r\sim\operatorname{fib}(u_r)\).
The shear \(s_{\mathrm H\mathbb Z}(x,y)=(x,x+y)\) is invertible, and its
\(r\)-fold iterate satisfies
\begin{equation}
\label{eq:attaching-maps-shear}
s_{\mathrm H\mathbb Z}^{\,r}\circ u_0\sim u_r.
\end{equation}
Thus \(\operatorname{fib}(u_r)\sim\operatorname{fib}(u_0)\sim\Omega\mathrm H\mathbb Z\).

By full faithfulness of \(j_*\) and
\(B^\infty\) (Paragraph~\ref{par:deloopable-recognition}),
\[
\operatorname{Map}(j^*\mathrm H\mathbb N,j^*\mathrm H\mathbb N)
\sim\operatorname{Map}_{\CatSp}(\mathrm H\mathbb N,\mathrm H\mathbb N)
\sim\operatorname{Map}_{\mathrm{cmon}}(\mathbb N,\mathbb N)
\sim\mathbb N.
\]
Thus the endomorphism rig of \((j^*\mathrm H\mathbb N)^{\oplus2}\) is
\(M_2(\mathbb N)\), and \(T\) sends each entry \(k\,\id_{j^*\mathrm H\mathbb N}\)
to \(k\,\id_{\mathrm H\mathbb Z}\). Taking cores in
\eqref{eq:grouplike-gluing-morphisms} gives
\[
\operatorname{Map}_{\CatSp}(X_r,X_s)
\sim\mathbb Z\times_{\mathbb Z^2}M_2(\mathbb N)
\sim\{(t,M)\mid Mu_r=t u_s\}.
\]
Under this identification, a morphism \(f\colon X_r\to X_s\) corresponds
to the pair \((t,M)\), where \(\tau_0f\) is multiplication by \(t\) on
\(\mathrm H\mathbb Z\) and \(M\) is the matrix of \(j^*f\). The condition
\(Mu_r=t u_s\) amounts to
\[
m_{11}+r m_{12}=t,\qquad m_{21}+r m_{22}=st.
\]
Thus \(M\) determines \(t\in\mathbb N\), giving \eqref{eq:attachment-endomorphisms}.
The operations agree since \(j^*\) preserves biproducts.

Suppose \(f\colon X_r\to X_s\) is an equivalence. Since \(\tau_0f\) is invertible,
\(t=\pm1\), hence \(t=1\) as \(t\geq0\). By \eqref{eq:attachment-endomorphisms},
\(f^{-1}\) corresponds to \(M^{-1}\in M_2(\mathbb N)\). Thus \(M\) is an
automorphism of the additive monoid \(\mathbb N^2\). It must permute the two
standard basis vectors, the only nonzero elements that cannot be written
as a sum of two nonzero elements. Hence \(M\) preserves the sum of the
coordinates, so \(Mu_r=u_s\) gives \(1+r=1+s\) and thus \(r=s\).

For endomorphisms of \(X_{\mathrm{split}}\), \eqref{eq:attachment-endomorphisms}
requires \(m_{21}=0\). For \(X_\Delta\), it requires the two row sums of \(M\) to be equal.

Now fix \(r\geq1\). For an endomorphism \(f\) of \(X_r\), write \(t(f)\)
for the integer satisfying \(Mu_r=t(f)u_r\). Then \(t\) is additive and
\(t(\id_{X_r})=1\). Since \(M\) has nonnegative entries and both entries
of \(u_r\) are positive, \(t(f)=0\) forces \(M=0\), hence \(f=0\).
If \(X_r\sim A\oplus B\) with both summands nonzero, the two nonzero
projectors \(i_Ap_A\) and \(i_Bp_B\) sum to \(\id_{X_r}\).
Thus \(1=t(i_Ap_A)+t(i_Bp_B)\), a contradiction since both terms would be positive.
\end{proof}

\para\label{par:attaching-maps-shear}
The shear map
\(s_{j^*\mathrm H\mathbb N}\sim\left(\begin{smallmatrix}1&0\\1&1\end{smallmatrix}\right)\)
satisfies \(T(s_{j^*\mathrm H\mathbb N})\sim s_{\mathrm H\mathbb Z}\), so
the case \(r=1\) of \eqref{eq:attaching-maps-shear} exhibits
\((\id_{\mathrm H\mathbb Z},s_{j^*\mathrm H\mathbb N})\) as a morphism of
triples \(X_{\mathrm{split}}\to X_\Delta\). Because \(\id_{\mathrm H\mathbb Z}\)
and \(s_{\mathrm H\mathbb Z}\) are invertible, this morphism induces
equivalences on grouplike reflections and on Picard spectra; however, it is not
an equivalence, since \(s_{j^*\mathrm H\mathbb N}\) is not invertible
(\(j^*\mathrm H\mathbb N\) is not grouplike). Concretely, the map
\(\mathrm H\mathbb N\oplus\operatorname{fib}(\eta_{\mathrm H\mathbb N})
\to\mathrm H\mathbb N\times_{\mathrm H\mathbb Z}\mathrm H\mathbb N\)
is the diagonal on the first summand. On the second it is the map
\(0\times_{\mathrm H\mathbb Z}\mathrm H\mathbb N
\to\mathrm H\mathbb N\times_{\mathrm H\mathbb Z}\mathrm H\mathbb N\)
induced by \(0\to\mathrm H\mathbb N\) on the first factor and the identity on the second.
In a stable category the corresponding map \(Y\oplus\operatorname{fib}(f)\to Y\times_ZY\)
is an equivalence for every \(f\colon Y\to Z\). Here \(p_1\Delta=\id\) exhibits \(\mathrm H\mathbb N\) as a retract of \(X_\Delta\).
Under \eqref{eq:attachment-endomorphisms}, the idempotent \(\Delta p_1\) corresponds to \(\left(\begin{smallmatrix}1&0\\1&0\end{smallmatrix}\right)\).
This retract has no complement, since a complementary projector would have lower left entry \(-1\).
\Needspace{12\baselineskip}
\section{Smashing (co)localizations and grouplessification}
\label{sec:presentable-smashing}

\subsection{Tensor and cotensor formulas}
\label{subsec:smashing-formulas}

\para Masuda proves that the reflection \(\CatSp\to\Sp\) is
smashing with \(\mathbb S\) \cite[Prop.~4.3.7]{MasudaCatSp}.
In any presentable stable oriented category, right tensoring with
\(\mathbb S\) gives the grouplike reflection, and right tensoring with
\(\mathbb K\) gives the complementary coreflection.

\para Let \(\mathcal C\) be a presentable stable oriented category.
By \cite[Cor.~5.3.18(5)]{HeineStableV2} such categories are
equivalently objects of
\(\operatorname{Mod}_{\CatSp}(\mathrm{Pr}^{\mathrm{L}})\), the category of
right modules over \((\CatSp,\boxwedge)\) in \(\mathrm{Pr}^{\mathrm{L}}\).
Write
\[
\boxwedge:\mathcal C\times\CatSp\longrightarrow\mathcal C
\]
for the corresponding action, which preserves colimits in each variable.
For \(E\in\CatSp\), write \((-)^E:\mathcal C\to\mathcal C\)
for the right adjoint of \((-)\boxwedge E\).
For \(X\in\mathcal C\), write
\(\underline{\RMor}_{\mathcal C}(X,-):
\mathcal C\to\CatSp\) for the right adjoint of \(X\boxwedge(-)\).

\begin{theorem}
\label{thm:presentable-smashing-formulas}
Let \(\mathcal C\) be a presentable stable oriented category.
For every \(X\in\mathcal C\), the grouplike adjoints and the
complementary adjoints satisfy
\[
\begin{aligned}
i_*i^*X&\sim X\boxwedge\mathbb S,
&j_!j^*X&\sim X\boxwedge\mathbb K,\\
i_*i^!X&\sim X^{\mathbb S},
&j_*j^*X&\sim X^{\mathbb K}.
\end{aligned}
\]
The reflection unit and complementary coreflection counit are
induced by \(\mathbb F\to\mathbb S\) and
\(\mathbb K\to\mathbb F\), respectively:
\[
X\longrightarrow X\boxwedge\mathbb S,
\qquad X\boxwedge\mathbb K\longrightarrow X.
\]
The other counit and unit are the corresponding cotensor maps
\[
X^{\mathbb S}\longrightarrow X,
\qquad X\longrightarrow X^{\mathbb K}.
\]
\end{theorem}

\begin{proof}
Presentability gives the grouplike adjoints, hence also the
complementary adjoints of Theorem~\ref{thm:grouplike-quotient}.
The functors \(X\boxwedge(-)\) and
\(\underline{\RMor}_{\mathcal C}(X,-)\) preserve
finite biproducts: the former preserves colimits and the latter
preserves limits.  Consequently \(X\boxwedge\mathbb S\) is grouplike,
and \(\underline{\RMor}_{\mathcal C}(X,Y)\) is an
ordinary spectrum whenever \(Y\) is grouplike.  For such \(Y\),
\[
\begin{aligned}
\operatorname{Map}_{\mathcal C}(X\boxwedge\mathbb S,Y)
&\sim\operatorname{Map}_{\CatSp}
  (\mathbb S,\underline{\RMor}_{\mathcal C}(X,Y))\\
&\sim\operatorname{Map}_{\CatSp}
  (\mathbb F,\underline{\RMor}_{\mathcal C}(X,Y))\\
&\sim\operatorname{Map}_{\mathcal C}(X,Y).
\end{aligned}
\]
The middle equivalence is induced by \(\mathbb F\to\mathbb S\).
This proves the reflector formula, including its unit.

Associativity makes \(X\boxwedge(-)\) a right
\(\CatSp\)-linear functor.  It is therefore spectral oriented and
preserves oriented fibers \cite[Thm.~5.3.22(1)]{HeineStableV2}.
The fiber defining \(\mathbb K\) is also oriented by
Proposition~\ref{prop:grouplike-base-comparison}, since
\(\mathbb S\) is grouplike.  Its image gives
\[
X\boxwedge\mathbb K
\sim0\times_{X\boxwedge\mathbb S}X
\sim j_!j^*X,
\]
with the stated counit.  Here the first fiber is again conical as
well as oriented, by Proposition~\ref{prop:grouplike-base-comparison}.

Finally, the adjoint triples give adjunctions of endofunctors
\[
i_*i^*\dashv i_*i^!,
\qquad j_!j^*\dashv j_*j^*.
\]
Taking right adjoints of the two tensor formulas proves the
cotensor formulas.  The mates of the two tensor maps are exactly
\(X^{\mathbb S}\to X^{\mathbb F}\sim X\) and
\(X\sim X^{\mathbb F}\to X^{\mathbb K}\), giving the remaining
counit and unit.
\end{proof}

\Needspace{5\baselineskip}
\subsection{Grouplike reflection and grouplessification}
\label{subsec:s-acyclic-grouplessification}

\para\label{par:s-acyclic-categorical-spectra}
A categorical spectrum \(E\) is \emph{\(\mathbb S\)-acyclic} if
\(E\boxwedge\mathbb S\sim0\), or equivalently if
\(\tau_0E\sim0\). We use Bousfield's terminology for acyclic spectra
as recalled in \cite[Ex.~4]{LurieBousfieldLocalization}. We write
\[
{}^{\mathbb S\textnormal{-ac}}\CatSp
\colonsim\ker(\tau_0:\CatSp\longrightarrow\Sp)
\]
for the full oriented subcategory of \(\mathbb S\)-acyclic
categorical spectra.

\begin{proposition}
\label{prop:s-acyclic-monoidal}
The category \({}^{\mathbb S\textnormal{-ac}}\CatSp\) is a groupless,
presentable stable oriented category. The stable Gray smash product
restricts to a presentably \(\mathbb{E}_1\)-monoidal structure on it with
tensor unit \(\mathbb K\). The complementary functor
\(j^*:\CatSp\to{}^{\mathbb S\textnormal{-ac}}\CatSp\) is strong monoidal.
Writing \(\epsilon:\mathbb K\to\mathbb F\) for the complementary
counit, the unit isomorphisms are
\[
\mathbb K\boxwedge E
\xrightarrow{\epsilon\boxwedge\id_E}E,
\qquad
E\boxwedge\mathbb K
\xrightarrow{\id_E\boxwedge\epsilon}E.
\]
\end{proposition}

\begin{proof}
Since \(\tau_0\) and \(\{0\}\hookrightarrow\Sp\) preserve colimits,
\cite[Prop.~5.5.3.12]{LurieHTT} applied to
\(\ker\tau_0\sim\CatSp\times_{\Sp}\{0\}\) shows that the kernel is
presentable and its inclusion into \(\CatSp\) preserves colimits.
By Corollary~\ref{lem:classical-spectrum-inclusion}, \(\tau_0\) is a
bispectral left adjoint, so it preserves tensors on both sides.
For \(E\in\ker\tau_0\) and \(A\in\CatSp\), this gives
\(\tau_0(E\boxwedge A)\sim\tau_0E\wedge\tau_0A\sim0\), and likewise
for \(A\boxwedge E\). Thus the right \(\CatSp\)-action on \(\CatSp\)
restricts to \(\ker\tau_0\), making it a presentable stable oriented
category. It is groupless by Corollary~\ref{cor:groupless-kernels}.
The Gray smash product on \({}^{\mathbb S\textnormal{-ac}}\CatSp\)
preserves colimits in each variable, since colimits in this full
subcategory are computed in \(\CatSp\).

Theorem~\ref{thm:presentable-smashing-formulas} identifies
\(j^*E\sim E\boxwedge\mathbb K\), with counit
\(\id_E\boxwedge\epsilon\). For acyclic \(E\), this is the
right-hand isomorphism in the statement. To obtain the left-hand
one, use the monoidal equivalence
\[
(-)^{\mathrm{op}}:\CatSp^{\mathrm{rev}}\longrightarrow\CatSp
\]
of \cite[Not.~5.3.14]{HeineStableV2}.
As an equivalence of underlying categories, it preserves
biproducts and fibers; in particular, it preserves grouplike
objects. Since it also preserves \(\mathbb F\), the universal
property of grouplike reflection identifies its image of
\(\mathbb F\to\mathbb S\) with the same reflection unit.
It therefore preserves both \(\ker\tau_0\) and the fiber map
\(\epsilon:\mathbb K\to\mathbb F\).
Applying it to the right-hand isomorphism for \(E^{\mathrm{op}}\)
gives the left-hand isomorphism for \(E\).

For arbitrary categorical spectra \(X,Y\), the natural map
\[
(X\boxwedge\mathbb K)\boxwedge(Y\boxwedge\mathbb K)
\xrightarrow{\id\boxwedge\epsilon\boxwedge\id}
X\boxwedge Y\boxwedge\mathbb K
\]
is an isomorphism by the left-hand equivalence just proved,
applied to the acyclic object \(Y\boxwedge\mathbb K\).
Thus \(j^*X\boxwedge j^*Y\sim j^*(X\boxwedge Y)\), naturally
in both variables. If \(j^*f\) is an isomorphism, naturality shows
that \(j^*(f\boxwedge Y)\) and \(j^*(Y\boxwedge f)\) are
isomorphisms for every \(Y\). Thus the maps inverted by \(j^*\) are
stable under tensoring on either side.

Taking ordinary opposites of the underlying categories turns
\(j_!\dashv j^*\) into a reflective adjunction, with reflector
induced by \(j^*\).
The tensor compatibility just proved allows us to apply
\cite[Prop.~2.2.1.9]{LurieHA}, which supplies a monoidal
structure on the target and makes the reflector strong monoidal.
Taking ordinary opposites again gives the asserted strong monoidality
of \(j^*\). Since the kernel is closed under tensor products, its
induced product is the restricted Gray smash product; its unit is
\(j^*\mathbb F\sim\mathbb K\), with the displayed unit maps
induced by \(\epsilon\).
\end{proof}

\Needspace{12\baselineskip}
\para In the following statement,
\(\otimes_{\CatSp}\) denotes the relative tensor product of
presentable \(\CatSp\)-module categories in \(\mathrm{Pr}^{\mathrm{L}}\).
The inherited left and right actions make \(\Sp\) and
\({}^{\mathbb S\textnormal{-ac}}\CatSp\) into \(\CatSp\)-bimodules.
These actions are induced by \(\tau_0\)
\cite[Props.~4.3.6--4.3.7]{MasudaCatSp} and \(j^*\), respectively.

\begin{proposition}
\label{prop:presentable-grouplessification}
In \(\operatorname{Mod}_{\CatSp}(\mathrm{Pr}^{\mathrm{L}})\), the following hold:
\begin{enumerate}[label=\textup{(\roman*)},leftmargin=2.3em]
\item Restriction of scalars along \(\tau_0\) gives a fully faithful
functor
\[
\operatorname{Mod}_{\Sp}(\mathrm{Pr}^{\mathrm{L}})
\hookrightarrow\operatorname{Mod}_{\CatSp}(\mathrm{Pr}^{\mathrm{L}})
\]
whose image consists of the oriented categories \(J(\mathcal D)\)
for presentable stable categories \(\mathcal D\).
The assignment
\[
\mathcal{C}\mapsto \mathcal C\otimes_{\CatSp}\Sp\sim{}^{\mathrm{gpl}}\mathcal C
\]
defines a smashing localization onto this full subcategory.
The unit is \(i^*_{\mathcal C}:\mathcal C\to
{}^{\mathrm{gpl}}\mathcal C\), induced by \(\tau_0:\CatSp\to\Sp\).
\item Restriction of scalars along \(j^*\) gives a fully faithful
functor
\[
\operatorname{Mod}_{{}^{\mathbb S\textnormal{-ac}}\CatSp}
  (\mathrm{Pr}^{\mathrm{L}})
\hookrightarrow\operatorname{Mod}_{\CatSp}(\mathrm{Pr}^{\mathrm{L}})
\]
whose image consists exactly of the groupless presentable stable
oriented categories. The assignment
\[
\mathcal{C}\mapsto
\mathcal C\otimes_{\CatSp}{}^{\mathbb S\textnormal{-ac}}\CatSp
\sim\ker i^*_{\mathcal C}
\]
defines a smashing colocalization onto this full subcategory.
The counit is the inclusion \(\ker i^*_{\mathcal C}\hookrightarrow
\mathcal C\), induced by
\({}^{\mathbb S\textnormal{-ac}}\CatSp\hookrightarrow\CatSp\).
\end{enumerate}
In each case, extension of scalars is both left and right adjoint
to restriction of scalars. In particular,
\[
\Sp\otimes_{\CatSp}\Sp\sim\Sp,
\qquad
{}^{\mathbb S\textnormal{-ac}}\CatSp
\otimes_{\CatSp}{}^{\mathbb S\textnormal{-ac}}\CatSp
\sim{}^{\mathbb S\textnormal{-ac}}\CatSp.
\]
\end{proposition}

\begin{proof}
The adjunctions \(\tau_0\dashv\iota\) and
\(j_!:{}^{\mathbb S\textnormal{-ac}}\CatSp\rightleftarrows\CatSp:j^*\)
are adjunctions of \(\CatSp\)-bimodules in \(\mathrm{Pr}^{\mathrm{L}}\).
Indeed, by Corollary~\ref{lem:classical-spectrum-inclusion}, both \(\tau_0\)
and \(\iota\) are bispectral left adjoints, the latter by
\(\iota\dashv\operatorname{pic}\).  They therefore preserve colimits
and both tensor actions, and the enriched unit and counit of
\(\tau_0\dashv\iota\) are bimodule transformations
\cite[Cor.~5.3.18(1)]{HeineStableV2}.
The adjoint triple \(j_!\dashv j^*\dashv j_*\) of
Theorem~\ref{thm:grouplike-quotient} shows that both \(j_!\) and \(j^*\)
preserve colimits. The counit of \(j_!\dashv j^*\) and the unit maps of
Proposition~\ref{prop:s-acyclic-monoidal} identify the
inherited left and right actions with those induced by \(j^*\).
The unit and counit of \(j_!\dashv j^*\) are thus bilinear as well.

Tensoring these adjunctions with \(\mathcal C\) preserves their
units and counits, hence gives a fully faithful right adjoint and
a fully faithful left adjoint, respectively. The equivalence
\(\mathcal C\otimes_{\CatSp}\CatSp\sim\mathcal C\) is induced by the
action \((X,E)\mapsto X\boxwedge E\). Since \(X\boxwedge\mathbb F\sim X\),
the unit and counit at \(X\) are obtained by applying \(X\boxwedge(-)\)
to the unit \(\mathbb F\to\iota\tau_0\mathbb F\sim\mathbb S\) of
\(\tau_0\dashv\iota\) and the counit
\(\mathbb K\sim j_!j^*\mathbb F\to\mathbb F\) of \(j_!\dashv j^*\),
respectively. This gives the maps
\[
X\longrightarrow X\boxwedge\mathbb S
\qquad\text{and}\qquad
X\boxwedge\mathbb K\longrightarrow X.
\]
Theorem~\ref{thm:presentable-smashing-formulas} therefore identifies
\[
\begin{aligned}
\mathcal C\otimes_{\CatSp}\Sp
&\sim{}^{\mathrm{gpl}}\mathcal C,\\
\mathcal C\otimes_{\CatSp}{}^{\mathbb S\textnormal{-ac}}\CatSp
&\sim\ker i^*_{\mathcal C}
\end{aligned}
\]
as right \(\CatSp\)-modules.  Under these identifications,
\(\mathcal C\otimes_{\CatSp}\tau_0\) is \(i^*_{\mathcal C}\) and
\(\mathcal C\otimes_{\CatSp}j_!\) is the inclusion
\(\ker i^*_{\mathcal C}\hookrightarrow\mathcal C\).

Let \(f:\CatSp\to\mathcal X\) denote either \(\tau_0\) or \(j^*\).
Restriction of scalars along \(f\) has left adjoint
\(\mathcal C\mapsto\mathcal C\otimes_{\CatSp}\mathcal X\).
Indeed, a right module over a monoidal category is a left module over
the same category with its tensor product reversed, so the left-module
formula of \cite[Prop.~4.6.2.17]{LurieHA} applies to
\(f^{\mathrm{rev}}:\CatSp^{\mathrm{rev}}\to\mathcal X^{\mathrm{rev}}\).
The unit at \(\mathcal C\) is the map
\[
\mathcal C\sim\mathcal C\otimes_{\CatSp}\CatSp
\xrightarrow{\mathcal C\otimes_{\CatSp}f}
\mathcal C\otimes_{\CatSp}\mathcal X.
\]
On a module restricted along \(\tau_0\), every reflection map
\(X\to X\boxwedge\mathbb S\) is an equivalence, since \(\tau_0\) inverts
\(\mathbb F\to\mathbb S\). Likewise, on a module restricted along \(j^*\),
every coreflection map \(X\boxwedge\mathbb K\to X\) is an equivalence,
since \(j^*\) inverts \(\mathbb K\to\mathbb F\). Thus in either case the
unit of extension of scalars is an equivalence on every restricted module.

Write \(\operatorname{res}_f\) for restriction along \(f\). For any
right \(\mathcal X\)-module \(\mathcal D\), put
\(\mathcal C\colonsim\operatorname{res}_f\mathcal D\). The triangle identity says
that the composite
\[
\mathcal C
\xrightarrow{\eta_{\mathcal C}}
\operatorname{res}_f\!\left(\mathcal C\otimes_{\CatSp}\mathcal X\right)
\xrightarrow{\operatorname{res}_f(\varepsilon_{\mathcal D})}
\mathcal C
\]
is equivalent to \(\mathrm{id}_{\mathcal C}\). Here \(\eta_{\mathcal C}\)
is the unit of extension of scalars, and the counit
\(\varepsilon_{\mathcal D}:\mathcal C\otimes_{\CatSp}\mathcal X\to\mathcal D\)
is induced by the \(\mathcal X\)-action on \(\mathcal D\).
Since \(\eta_{\mathcal C}\) is an equivalence on this restricted module,
\(\operatorname{res}_f(\varepsilon_{\mathcal D})\sim\eta_{\mathcal C}^{-1}\).
In particular, the underlying functor of \(\varepsilon_{\mathcal D}\) is
an equivalence: it also underlies the equivalence
\(\operatorname{res}_f(\varepsilon_{\mathcal D})\), so
\cite[Lem.~A.5.5]{GHEnriched}, applied to the right-module operad,
implies that \(\varepsilon_{\mathcal D}\) itself is an equivalence of
right \(\mathcal X\)-modules. Hence \(\operatorname{res}_f\) is fully
faithful. At the modules \(\Sp\) and
\({}^{\mathbb S\textnormal{-ac}}\CatSp\), these counits are the
relative multiplications
\(\Sp\otimes_{\CatSp}\Sp\to\Sp\) and
\({}^{\mathbb S\textnormal{-ac}}\CatSp\otimes_{\CatSp}
{}^{\mathbb S\textnormal{-ac}}\CatSp\to
{}^{\mathbb S\textnormal{-ac}}\CatSp\).

A module \(\mathcal C\) therefore lies in the essential image of
restriction along \(\tau_0\) or \(j^*\) precisely when the unit
\(\mathcal C\otimes_{\CatSp}\tau_0\) or
\(\mathcal C\otimes_{\CatSp}j^*\) is an isomorphism.
In \textup{(i)} this unit is \(i^*_{\mathcal C}\),
which is an isomorphism precisely when every object of \(\mathcal C\)
is grouplike, that is, when \(\mathcal C\sim J(\mathcal C_0)\) with
\(\mathcal C_0\) presentable and stable
(Theorem~\ref{thm:stable-oriented-recognition} and
Paragraph~\ref{par:classical-space-enrichment}).
In \textup{(ii)} it is right adjoint to the inclusion
\(\ker i^*_{\mathcal C}\hookrightarrow\mathcal C\), hence an
isomorphism precisely when \({}^{\mathrm{gpl}}\mathcal C\sim0\).
Since presentability provides grouplike loops, this means that
\(\mathcal C\) is groupless
(Proposition~\ref{prop:groupless-criteria}).

It remains to show, for each of \(f=\tau_0\) and \(f=j^*\), that
extension of scalars along \(f\) is also right adjoint to
\(\operatorname{res}_f\). Let \(\Psi:\mathcal E\to\mathcal C\) be colimit-preserving and
\(\CatSp\)-linear. In \textup{(i)}, take \(\mathcal E=J(\mathcal D)\)
for a presentable stable category \(\mathcal D\). For every \(Y\in\mathcal E\),
linearity identifies the reflection unit of \(\Psi(Y)\) with the image
under \(\Psi\) of the isomorphism \(Y\to Y\boxwedge\mathbb S\).
Thus \(\Psi\) takes values in \({}^{\mathrm{gpl}}\mathcal C\).
In \textup{(ii)}, take \(\mathcal E\) groupless. Then
\[
\Psi(Y)\boxwedge\mathbb S
\sim \Psi(Y\boxwedge\mathbb S)\sim \Psi(0)\sim0.
\]
Thus \(\Psi\) takes values in \(\ker i^*_{\mathcal C}\).

Write \(\operatorname{Map}^{\mathrm L}_{\mathcal X}(\mathcal M,\mathcal N)\)
for the space of colimit-preserving \(\mathcal X\)-linear functors from
\(\mathcal M\) to \(\mathcal N\). For any right \(\mathcal X\)-module
\(\mathcal M\), we have equivalences natural in \(\mathcal M\) and \(\mathcal C\)
\[
\begin{aligned}
\operatorname{Map}^{\mathrm L}_{\mathcal X}
  (\mathcal M,\mathcal C\otimes_{\CatSp}\mathcal X)
&\sim \operatorname{Map}^{\mathrm L}_{\CatSp}
  \bigl(\operatorname{res}_f\mathcal M,
  \operatorname{res}_f(\mathcal C\otimes_{\CatSp}\mathcal X)\bigr)\\
&\sim \operatorname{Map}^{\mathrm L}_{\CatSp}
  (\operatorname{res}_f\mathcal M,\mathcal C).
\end{aligned}
\]
The first equivalence follows from full faithfulness of \(\operatorname{res}_f\).
The second is postcomposition with the inclusion
\(\operatorname{res}_f(\mathcal C\otimes_{\CatSp}\mathcal X)\hookrightarrow\mathcal C\),
given by \(\mathcal C\otimes_{\CatSp}\iota\) in \textup{(i)} and
\(\mathcal C\otimes_{\CatSp}j_!\) in \textup{(ii)}, hence natural in \(\mathcal C\).
Every functor in the last mapping space lands in this full subcategory by
the preceding argument, and the subcategory inherits colimits and the right
\(\CatSp\)-action.
\end{proof}

\begin{remark}
\label{rem:complementary-tensor-identities}
The ordinary and complementary spheres satisfy
\[
\mathbb S\boxwedge\mathbb S\sim\mathbb S,\qquad
\mathbb K\boxwedge\mathbb K\sim\mathbb K,\qquad
\mathbb K\boxwedge\mathbb S\sim0\sim
\mathbb S\boxwedge\mathbb K.
\]
\end{remark}
\Needspace{14\baselineskip}
\section{The grouplike part of derived oriented categories}
\label{sec:derived-oriented-t-structures}

\subsection{Derived oriented categories}
\label{subsec:derived-module-foundations}

\begin{definition}
\label{def:derived-oriented-module-category}
Following Heine \cite[Def.~5.4.3]{HeineStableV2}, a
\emph{categorical rig spectrum} is an associative algebra
\(A\in\operatorname{Alg}_{\mathbb E_1}(\CatSp,\boxwedge)\).
Extending Heine's definition for ordinary rigs
\cite[Def.~5.4.12]{HeineStableV2}, we call the category of left
\(A\)-modules its \emph{derived oriented category} and write
\[
{}_A\mathscr D\colonsim{}_A\operatorname{Mod}(\CatSp).
\]
Write \(\operatorname{fgt}:{}_A\mathscr D\to\CatSp\) for the
forgetful functor.
\end{definition}

\para Right tensoring gives the oriented structure on
\({}_A\mathscr D\): in \(M\boxwedge E\), the algebra \(A\) acts
through \(M\).

\Needspace{16\baselineskip}
\begin{proposition}
\label{prop:derived-oriented-module-formalism}
Let \(A\) be a categorical rig spectrum. Then \({}_A\mathscr D\)
is a presentable stable oriented category, and the free--forgetful
adjunction
\[
\operatorname{free}:\CatSp\rightleftarrows{}_A\mathscr D:
\operatorname{fgt},
\qquad \operatorname{free}(E)\colonsim A\boxwedge E,
\]
is oriented. The forgetful functor is conservative, creates small
limits and colimits, and preserves right tensors and cotensors.
In particular, it preserves oriented shifts and grouplike loops
and suspensions.
\end{proposition}

\begin{proof}
For \(A=\mathrm H(R)\) with \(R\) an ordinary rig, Heine describes
the presentable stable oriented structure and the oriented adjunction
\cite[Rem.~5.4.13]{HeineStableV2}. For arbitrary \(A\), the category
of left \(A\)-modules is presentable \cite[Cor.~4.2.3.7(1)]{LurieHA}.
Right tensoring makes it a right \(\CatSp\)-module in
\(\mathrm{Pr}^{\mathrm L}\), hence a presentable stable oriented category
by the description in Subsection~\ref{subsec:smashing-formulas}.
Associativity makes the free module functor \(A\boxwedge(-)\) compatible
with this action. The forgetful functor detects equivalences and creates
small limits and colimits \cite[Cors.~4.2.3.2--3 and 4.2.3.5]{LurieHA},
since left tensoring in \(\CatSp\) preserves colimits.
Right tensors are computed on underlying objects, and cotensors
are preserved by the enriched right adjoint. The assertions
about shifts, loops and suspensions follow.
\end{proof}

\subsection{Grouplike modules and reconstruction}
\label{subsec:modules-classical-coefficients}

\begin{theorem}
\label{thm:classical-module-core}
\label{ex:classical-core-derived-oriented}
Let \(A\) be a categorical rig spectrum. A left \(A\)-module is
grouplike if and only if its underlying categorical spectrum is
ordinary. Applying \(\iota\) and restricting scalars along
\(A\to\iota\tau_0A\) gives an equivalence of oriented categories
\begin{equation}
\label{eq:classical-module-core}
J\bigl({}_{\tau_0A}\operatorname{Mod}(\Sp)\bigr)
\xrightarrow{\ \sim\ }{}^{\mathrm{gpl}}_A\mathscr D.
\end{equation}
For the adjoints \(i^*\dashv i_*\dashv i^!\) of the grouplike
inclusion, there are natural equivalences
\[
\operatorname{fgt}(i_*i^*M)\sim\iota\tau_0(\operatorname{fgt}M),
\qquad
\operatorname{fgt}(i_*i^!M)\sim\iota\operatorname{pic}(\operatorname{fgt}M),
\]
compatible with the unit and counit.
\end{theorem}

\begin{proof}
The forgetful functor preserves biproducts and detects isomorphisms,
so the shear of \(M\) is an isomorphism exactly when the shear of
\(\operatorname{fgt}M\) is. The first assertion follows from
Theorem~\ref{thm:grouplike-characterizations} and
Proposition~\ref{prop:catsp-intrinsic-classical-core}.

Apply Lemma~\ref{lem:modules-monoidal-localization} to the monoidal
localization \(\tau_0:\CatSp\rightleftarrows\Sp:\iota\).
It identifies \(\tau_0A\)-modules in spectra with the full subcategory
of \(A\)-modules in categorical spectra whose underlying categorical spectrum is ordinary.
This is the grouplike subcategory by the preceding paragraph.
Its morphism objects are spaces, so the equivalence of underlying
categories gives \eqref{eq:classical-module-core}.

Theorem~\ref{thm:presentable-smashing-formulas} expresses the two
adjoints to the inclusion as \(M\boxwedge\mathbb S\) and \(M^{\mathbb S}\).
By Proposition~\ref{prop:derived-oriented-module-formalism}, the
forgetful functor carries these, with their unit and counit, to
the corresponding constructions in \(\CatSp\). Applying the same
theorem there identifies them with \(\iota\tau_0\) and
\(\iota\operatorname{pic}\), respectively.
\end{proof}

\Needspace{12\baselineskip}
\begin{corollary}
\label{cor:acyclic-module-coefficients}
For every categorical rig spectrum \(A\),
\(j^*A\sim A\boxwedge\mathbb K\) carries a canonical
associative algebra structure in
\({}^{\mathbb S\textnormal{-ac}}\CatSp\), with unit
\(\mathbb K\to j^*A\), and there are canonical equivalences of
presentable stable oriented categories
\[
\ker(i^*_{{}_A\mathscr D})
\sim {}_{j^*A}\operatorname{Mod}({}^{\mathbb S\textnormal{-ac}}\CatSp)
\sim \bigl\{M\in {}_A\mathscr D \mid \operatorname{pic}(\operatorname{fgt}M)\sim 0\bigr\}.
\]
The second equivalence applies \(j_*\) and restricts scalars along
\(A\to j_*j^*A\), with essential image the indicated full subcategory.
\end{corollary}

\begin{proof}
By Proposition~\ref{prop:s-acyclic-monoidal}, \(j^*\) is strong
monoidal. It therefore sends \(A\) to an associative algebra \(j^*A\)
with unit \(j^*\mathbb F\to j^*A\). Here \(j^*\mathbb F\sim\mathbb K\),
and Theorem~\ref{thm:presentable-smashing-formulas} identifies
\(j^*A\sim A\boxwedge\mathbb K\).

Consider the two functors
\[
\begin{aligned}
\Phi\colon {}_A\mathscr D &\longrightarrow \ker(i^*_{{}_A\mathscr D}),
  & M &\longmapsto j^*_{{}_A\mathscr D}M,\\
\Psi\colon {}_A\mathscr D &\longrightarrow
  {}_{j^*A}\operatorname{Mod}({}^{\mathbb S\textnormal{-ac}}\CatSp),
  & M &\longmapsto j^*M.
\end{aligned}
\]
The functor \(\Phi\) takes the complementary part in the category of
\(A\)-modules, while \(\Psi\) applies \(j^*\) to the underlying categorical
spectrum and its \(A\)-action. Both are localizations. For \(\Phi\) the
fully faithful right adjoint comes from Theorem~\ref{thm:grouplike-quotient},
and for \(\Psi\) it comes from Lemma~\ref{lem:modules-monoidal-localization}
applied to \(j^*\dashv j_*\). By the same lemma, the essential image
of the right adjoint to \(\Psi\) consists of the \(A\)-modules whose
underlying categorical spectra lie in the essential image of \(j_*\),
which is \(\ker(\operatorname{pic})\).

To see that \(\Phi\) and \(\Psi\) invert the same maps, let \(u\) be a map of
\(A\)-modules. Under the inclusion of the kernel,
Theorem~\ref{thm:presentable-smashing-formulas} identifies \(\Phi(u)\) with
\(u\boxwedge\mathbb K\). By Proposition~\ref{prop:derived-oriented-module-formalism},
this is an equivalence precisely when \(\operatorname{fgt}(u)\boxwedge\mathbb K\)
is an equivalence. The latter is the underlying map of \(\Psi(u)\), and
forgetting the \(j^*A\)-action detects equivalences.

The universal property of localization gives an equivalence \(F\) between
the two targets satisfying \(F\Phi\sim\Psi\). Restricting this equivalence
of functors to the kernel, where \(\Phi\) is the identity, gives
\(F\sim\Psi|_{\ker(i^*_{{}_A\mathscr D})}\). Thus \(F\) sends each module
\(M\) in the kernel to \(j^*M\) with its induced \(j^*A\)-action.

To see that \(F\) is oriented, it suffices by
Subsection~\ref{subsec:smashing-formulas} to show that it respects the
right \(\CatSp\)-actions. Each \(E\in\CatSp\) acts on the kernel by
\(M\mapsto M\boxwedge E\) and on the target by \(N\mapsto N\boxwedge j^*E\).
Strong monoidality of \(j^*\) gives a natural equivalence of \(j^*A\)-modules
\[
F(M\boxwedge E)\sim j^*(M\boxwedge E)
\sim j^*M\boxwedge j^*E\sim F(M)\boxwedge j^*E,
\]
compatible with the unit and associativity of the actions.
Thus \(F\) is an oriented equivalence.
\end{proof}

\para\label{cor:module-reconstruction}
Theorem~\ref{thm:classical-module-core} and
Corollary~\ref{cor:acyclic-module-coefficients} identify the two
factors in Theorem~\ref{thm:grouplike-reconstruction} as
\({}_{\tau_0A}\operatorname{Mod}(\Sp)\) and
\({}_{j^*A}\operatorname{Mod}({}^{\mathbb S\textnormal{-ac}}\CatSp)\),
with glueing functor \(T=i^*j_*\).
The four formulas of Theorem~\ref{thm:presentable-smashing-formulas}
commute with \(\operatorname{fgt}\), including their structural
maps, by Proposition~\ref{prop:derived-oriented-module-formalism}.
For \(d\in\ker i^*\), \(j_*d\sim d^{\mathbb K}\), so the
underlying ordinary spectrum of \(Td\) is
\(\tau_0(\operatorname{fgt}(d)^{\mathbb K})\).

\subsection{Grouplike coefficients}

\begin{corollary}
\label{cor:classical-regular-module}
Let \(A\) be a categorical rig spectrum. The following are equivalent:
\begin{enumerate}[label=\textup{(\roman*)},leftmargin=2.3em]
\item \({}_A\mathscr D\sim J(\mathcal E)\) for a stable category
\(\mathcal E\).
\item The underlying categorical spectrum of \(A\) is ordinary.
\item The unit \(A\to\iota\tau_0A\) is an isomorphism of
associative algebras.
\end{enumerate}
\end{corollary}

\begin{proof}
If \textup{(i)} holds, every module is grouplike; apply
Theorem~\ref{thm:classical-module-core} to the module \(A\).
Conversely, if \(A\) is grouplike, the unit and action exhibit
\(\operatorname{fgt}M\) as a retract of
\(A\boxwedge\operatorname{fgt}M\) for every module \(M\).
The latter is grouplike because tensoring preserves biproducts.
Since grouplike objects are closed under retracts, every module is grouplike,
proving \textup{(i)}\(\Leftrightarrow\)\textup{(ii)}.
The equivalence with \textup{(iii)} follows because the algebra
unit has an invertible underlying map precisely when \(A\) is
ordinary, and the forgetful functor detects algebra isomorphisms.
\end{proof}

\para\label{thm:ordinary-ring-spectrum-modules}
For an ordinary \(\mathbb E_1\)-ring spectrum \(A\), every \(\iota A\)-module is grouplike by
Corollary~\ref{cor:classical-regular-module}.
Theorem~\ref{thm:classical-module-core} and the monoidal counit
\(\tau_0\iota A\sim A\) therefore show that the lax monoidal
inclusion \(\iota\) induces an equivalence of presentable
oriented categories
\[
{}_{\iota A}\operatorname{Mod}(\CatSp)
\sim J\bigl({}_A\operatorname{Mod}(\Sp)\bigr).
\]

\para For an ordinary unital rig \(R\), the categorical
Eilenberg--Mac Lane rig spectrum \(\mathrm H(R)\) is obtained by
applying \(B^\infty\) to its discrete additive commutative monoid,
with multiplication induced by that of \(R\)
\cite[Def.~5.4.11]{HeineStableV2}. We write
\({}_R\mathscr D\colonsim{}_{\mathrm H(R)}\mathscr D\), as in
\cite[Def.~5.4.12]{HeineStableV2}.

\para\label{cor:ordinary-ring-eilenberg-maclane}
For an ordinary unital ring \(R\), not necessarily commutative,
the additive group deloops to spaces, so \(\mathrm H(R)\) is the
ordinary Eilenberg--Mac Lane ring spectrum.
Paragraph~\ref{thm:ordinary-ring-spectrum-modules} gives
\[
{}_R\mathscr D\sim
J\bigl({}_{\mathrm H(R)}\operatorname{Mod}(\Sp)\bigr),
\]
the ordinary unbounded derived category of left \(R\)-modules,
regarded as an oriented category \cite[Rem.~7.1.1.16]{LurieHA}.

\Needspace{8\baselineskip}
\begin{corollary}
\label{cor:ordinary-rig-group-completion}
Let \(R\) be an ordinary unital rig, not necessarily commutative,
and let \(R^{\mathrm{gp}}\) be its additive group-completion ring.
The map \(R\to R^{\mathrm{gp}}\) induces an equivalence of
associative ring spectra
\begin{equation}
\label{eq:ordinary-rig-coefficient-comparison}
\tau_0\mathrm H(R)\xrightarrow{\ \sim\ }\mathrm H(R^{\mathrm{gp}}).
\end{equation}
Consequently,
\[
{}^{\mathrm{gpl}}_R\mathscr D
\sim J\bigl({}_{\mathrm H(R^{\mathrm{gp}})}
\operatorname{Mod}(\Sp)\bigr),
\]
the ordinary unbounded derived category of left
\(R^{\mathrm{gp}}\)-modules, regarded as an oriented category.
\end{corollary}

\begin{proof}
The rig map gives
\(\mathrm H(R)\to\iota\mathrm H(R^{\mathrm{gp}})\).
Applying \(\tau_0\) and its monoidal counit gives
\eqref{eq:ordinary-rig-coefficient-comparison} as an algebra map.
On underlying spectra, \(\tau_0B^\infty R\) is obtained by
group-completing the additive commutative monoid space \(R\),
as in Paragraph~\ref{par:reflection-of-delooping}.
For a discrete commutative monoid this is its discrete group
completion by Quillen's Theorem~A, as observed in
\cite[p.~52, footnote~32]{AMGRFactorizationV1}.
Thus the map is an equivalence of underlying spectra, hence of
associative ring spectra. The assertion about modules follows
from Theorem~\ref{thm:classical-module-core} and
Paragraph~\ref{cor:ordinary-ring-eilenberg-maclane}.
\end{proof}

\para For \(R=\mathbb N\), Corollary~\ref{cor:ordinary-rig-group-completion}
identifies \({}^{\mathrm{gpl}}_{\mathbb N}\mathscr D\) with the
unbounded derived category of abelian groups, regarded as oriented.
For the Boolean rig \(\mathbb B=\{0,1\}\), the relation \(1+1=1\)
gives \(\mathbb B^{\mathrm{gp}}=0\).  Its grouplike part is
therefore zero, and \({}_{\mathbb B}\mathscr D\) is groupless by
Proposition~\ref{prop:groupless-criteria}.
\clearpage
\appendix
\section{Background on oriented categories}
\label{sec:stable-oriented-categories}

\subsection{The Gray tensor product and oriented categories}
\label{subsec:gray-oriented-background}

\para This appendix recalls the notions from oriented category theory used
in the paper. We begin with the oplax Gray tensor product \(\boxtimes\),
which enters the definition of an oriented category through the composition
of its morphism \(\infty\)-categories. We will employ the naming conventions of
Paragraph~\ref{par:notation-categories}.

\para\label{par:gray-square}
Let \(\mathbb D^1=\{0\to1\}\) be the walking arrow. In the Gray square
\(\mathbb D^1\boxtimes\mathbb D^1\), there are two paths from
\((0,0)\) to \((1,1)\).\footnote{The Gray cubes
are the tensor powers \((\mathbb D^1)^{\boxtimes n}\). Steiner
models them by tensor powers of the directed interval complex
\cite[Ex.~3.10 and Prop.~7.2]{SteinerChainComplexes}. By Campion's
theorem \cite[Thm.~A]{CampionGrayTensor}, the Gray tensor product
is the unique biclosed monoidal structure extending the classical
Gray tensor product on cubes.}
With the first factor horizontal, the generating \(2\)-cell
\(\chi:a_1b_0\to b_1a_0\) points from the path that goes down first
to the path that goes right first.
\[
\begin{tikzcd}[column sep=2.8em,row sep=2.2em]
(0,0) \arrow[r,"a_0"] \arrow[d,"b_0"']
 & (1,0) \arrow[d,"b_1"] \\
(0,1) \arrow[r,"a_1"']
 \arrow[ur,Rightarrow,"\chi",shorten <=11pt,shorten >=11pt]
 & (1,1).
\end{tikzcd}
\]
The projections induce a comparison \(X\boxtimes Y\to X\times Y\)
\cite[Rem.~3.1.5]{GHOriented}. In the cartesian square the two paths
have the same composite, and the comparison sends \(\chi\) to its
identity \(2\)-cell.
Reversing the tensor order reverses its direction.

\para The internal homs
\(\operatorname{Fun}^{\mathrm{lax}}(X,-)\) and
\(\operatorname{Fun}^{\mathrm{oplax}}(X,-)\) are right adjoint to
\(X\boxtimes(-)\) and \((-)\boxtimes X\), respectively
\cite[Not.~3.1.3 and Def.~3.1.4]{GHOriented}.
Thus lax transformations are represented by
\(X\boxtimes\mathbb D^1\to Y\), and oplax transformations by
\(\mathbb D^1\boxtimes X\to Y\).
For \(\zeta:\Phi\to\Psi\) and \(u:x\to y\), their comparison cells are
\[
\Psi(u)\zeta_x\longrightarrow\zeta_y\Phi(u)
\quad\text{(lax)},\qquad
\zeta_y\Phi(u)\longrightarrow\Psi(u)\zeta_x
\quad\text{(oplax)}.
\]

\para An \emph{oriented category} is right Gray enriched, so its
morphism \(\infty\)-categories compose in the order
\[
\RMor_{\mathcal C}(X,Y)\boxtimes\RMor_{\mathcal C}(Y,Z)
\longrightarrow\RMor_{\mathcal C}(X,Z).
\]
We follow the right-enrichment convention of
\cite[Def.~3.2.1 and Rem.~3.2.3]{GHOriented}.
Its underlying category has mapping spaces
\(\operatorname{Map}_{\mathcal C}(X,Y)
\sim\RMor_{\mathcal C}(X,Y)^{\simeq}\).
An \emph{antioriented category} is left Gray enriched, with the
composition factors in the opposite order.  A \emph{bioriented
category} has compatible left and right enrichments on a common
underlying category, as a single bienriched structure
\cite[Defs.~2.1.16(5) and 3.2.1(5)]{GHOriented}.
We write \(\OrCat,\AntiOrCat,\BiOrCat\) for these categories.

\para\label{par:enriched-opposition}
The enriched opposite \(\mathcal C^\circ\) of an oriented category \(\mathcal{C}\)
is antioriented, with
\(\operatorname{LMor}_{\mathcal C^\circ}(X,Y)\sim\RMor_{\mathcal C}(Y,X)\).
It exchanges oriented pushouts with antioriented pullbacks
\cite[Not.~2.1.4 and Def.~3.8.3(1)]{GHOriented}.
On \(\infty\)-categories, \(\mathrm{co}\) and \(\mathrm{op}\) reverse cells
in positive even and odd dimensions, respectively (Paragraph~\ref{par:notation-dualities}).
Cell dimensions drop by one in morphism objects, reversing parity.
For the antioriented \(\mathcal C^{\mathrm{co}}\) and oriented
\(\mathcal C^{\mathrm{op}}\) we have
\(\operatorname{LMor}_{\mathcal C^{\mathrm{co}}}(X,Y)
\sim\RMor_{\mathcal C}(X,Y)^{\mathrm{op}}\) and
\(\RMor_{\mathcal C^{\mathrm{op}}}(X,Y)
\sim\RMor_{\mathcal C}(Y,X)^{\mathrm{co}}\)
\cite[Defs.~3.3.2--3.3.3]{GHOriented}.
The involution \((-)^{\mathrm{cop}}\) applies total duality within each
morphism object \cite[Def.~3.3.5]{GHOriented}, giving
\[
\RMor_{\mathcal C^{\mathrm{cop}}}(X,Y)
\sim\RMor_{\mathcal C}(X,Y)^{\mathrm{coop}}.
\]
Monoidality of total duality preserves the order of the Gray tensor
factors in composition. Passing to cores recovers the underlying category.
In a bioriented category, a right or left superscript \(\mathrm{cop}\)
twists only the corresponding enrichment.

\para Let \(\mathcal C\) be an oriented category, \(X\in\mathcal C\),
and \(K\in\inftycat\). When they exist, the \emph{right tensor}
\(X\boxtimes K\) and the \emph{right cotensor} \(X^K\) of \(X\) by \(K\)
are characterized by the following equivalences, natural in \(Y\in\mathcal C\)
\cite[Def.~3.1.6 and Not.~4.2.13]{HeineStableV2}.
\[
\begin{aligned}
\RMor_{\mathcal C}(X\boxtimes K,Y)
&\sim\operatorname{Fun}^{\mathrm{lax}}\bigl(K,\RMor_{\mathcal C}(X,Y)\bigr),\\
\RMor_{\mathcal C}(Y,X^K)
&\sim\operatorname{Fun}^{\mathrm{oplax}}\bigl(K,\RMor_{\mathcal C}(Y,X)\bigr).
\end{aligned}
\]
For an antioriented category we write \(K\boxtimes X\) and \({}^K X\)
for the left tensor and cotensor. We use both conventions in a bioriented category.
An oriented adjunction \(\Phi\dashv\Psi\) has natural equivalences
\[
\RMor_{\mathcal D}(\Phi X,Y)
\sim\RMor_{\mathcal C}(X,\Psi Y);
\]
passing to cores gives the underlying adjunction
\cite[Prop.~3.1.10]{HeineStableV2}.
For a full oriented inclusion, its oriented left and right adjoints
are called a \emph{reflection} and a \emph{coreflection}.
The internal homs give \(\inftycat\) its biorientation
\(\inftybicat\) \cite[Ex.~3.2.6]{GHOriented};
its pointed version is \(\inftybicat_*\)
\cite[Ex.~4.2.8 and Prop.~4.2.15]{HeineStableV2}.

\para The idea of a Gray smash product goes back to Hadzihasanovic, who
introduced it for pointed diagrammatic sets, a combinatorial model of weak
higher categories \cite[5.24]{HadzihasanovicSmash}. We use the construction
of Gepner--Heine: for pointed \(\infty\)-categories it is the cofiber of the
wedge inclusion \cite[Rem.~2.3.7(2)]{GHOriented},
\[
X\boxwedge Y\colonsim(X\boxtimes Y)\coprod_{X\vee Y}*.
\]

\para\label{par:enrichment-fibration}
Fix a presentably monoidal category \(\mathcal O\).
Haugseng's two-sided fibration of nonunivalent enrichments
\cite[Def.~2.2]{HaugsengTensor}, building on the
variable-enrichment construction of Gepner--Haugseng
\cite[Def.~4.3.8]{GHEnriched}, restricts over \(\mathcal O\) to the
object-space projection
\[
\mathcal O\text{-}\mathrm{Cat}^{\mathrm{nonuniv}}
\longrightarrow\mathcal S.
\]
Its fiber \(\mathcal O\text{-}\mathrm{Cat}^{\mathrm{nonuniv}}_X\)
at a small space \(X\) consists of nonunivalent (left)
\(\mathcal O\)-enriched categories with specified object space
\(X\) \cite[Def.~2.4.5]{GHEnriched}.%
\footnote{Gepner--Haugseng and Reutter--Zetto compose in the order
\(C(x,y)\otimes C(y,z)\). Thus our left \(\mathcal O\)-enriched categories
are their \(\mathcal O^{\mathrm{rev}}\)-enriched categories
(see \cite[p.~36, footnote~14]{RZMarkedModules}).}
Restriction along \(f:X\to Y\) is computed on morphism objects
\cite[Ex.~6.7]{RZMarkedModules} and has a left adjoint
\(f_!\dashv f^*\), so the object space functor is both cartesian and
cocartesian \cite[Cor.~6.6]{RZMarkedModules}.
The morphism-object functor
\[
\mathcal O\text{-}\mathrm{Cat}^{\mathrm{nonuniv}}_X
\longrightarrow\operatorname{Fun}(X^{\mathrm{op}}\times X,\mathcal O),
\qquad
\mathcal C\longmapsto\bigl((x,y)\mapsto\operatorname{LMor}_{\mathcal{C}}(x,y)\bigr)
\]
is monadic \cite[Cor.~A.5.6]{GHEnriched}, hence creates all small
limits. It also creates sifted colimits
\cite[Cor.~A.5.4]{GHEnriched}.
Thus limits in the fiber are computed on morphism objects:
\[
(\lim_i\mathcal C_i)(x,y)\sim\lim_i\mathcal C_i(x,y),
\]
with the right-hand limit taken in \(\mathcal O\).

\para\label{par:orcat-limits}
\label{par:orcat-pullbacks}
Limits in \(\OrCat\) are computed in this fibration for
\(\mathcal O=(\inftycat,\boxtimes)^{\mathrm{rev}}\), as required
by our right-enrichment convention.
For a small diagram \(i\mapsto\mathcal C_i\) in \(\OrCat\) with
object spaces \(X_i\), first form \(X\colonsim \lim_iX_i\), with projections
\(u_i:X\to X_i\), then take the limit of the restrictions
\(u_i^*\mathcal C_i\) in the fiber over \(X\)
\cite[Rem.~6.10]{RZMarkedModules}.
Univalization is a reflection \cite[Prop.~7.8]{RZMarkedModules},
so this limit is already univalent.
Its objects are thus compatible families \(A=(A_i)\), and
\[
\RMor_{\lim_i\mathcal C_i}(A,B)\sim\lim_i\RMor_{\mathcal C_i}(A_i,B_i).
\]
In particular, for a cospan \(\psi:\mathcal C\to\mathcal E\) and
\(\phi:\mathcal D\to\mathcal E\), the pullback
\(\mathcal C\times_{\mathcal E}\mathcal D\) in \(\OrCat\)
has objects given by triples
\(A=(A_{\mathcal C},A_{\mathcal D},
\alpha:\psi A_{\mathcal C}\sim\phi A_{\mathcal D})\).
For another such triple \(B\) with identification \(\beta\),
\[
\RMor_{\mathcal C\times_{\mathcal E}\mathcal D}(A,B)\sim
\RMor_{\mathcal C}(A_{\mathcal C},B_{\mathcal C})
\underset{\RMor_{\mathcal E}(\psi A_{\mathcal C},\phi B_{\mathcal D})}{\times}
\RMor_{\mathcal D}(A_{\mathcal D},B_{\mathcal D}),
\]
where the maps to the base are
\(\beta\circ\psi(-)\) and \(\phi(-)\circ\alpha\).
This computes a pullback in \(\OrCat\); oriented pullbacks inside
a fixed oriented category are described in
Subsection~\ref{subsec:oriented-pullbacks}.

\para\label{par:orcat-colimits}
Colimits in \(\OrCat\) also exist.
For each small space \(X\), the fiber
\(\mathcal O\text{-}\mathrm{Cat}^{\mathrm{nonuniv}}_X\) admits all
small colimits \cite[Cor.~A.5.7]{GHEnriched}.
For a diagram with object spaces \(X_i\), put
\(Y=\operatorname*{colim}_i X_i\) and let \(v_i:X_i\to Y\) be the structure
maps. First take the colimit of the cocartesian transports
\((v_i)_!\mathcal C_i\) in the fiber over \(Y\)
\cite[Rem.~6.10]{RZMarkedModules}. Its univalent completion is the
colimit in \(\OrCat\) \cite[Prop.~7.8]{RZMarkedModules}.
Such colimits are not computed on morphism objects.

\Needspace{8\baselineskip}
\subsection{Oriented pullbacks, pushouts, and zero objects}
\label{subsec:oriented-pullbacks}

\para For a cospan \(X\xrightarrow f Z\xleftarrow gY\) in an
oriented category \(\mathcal C\), an
\emph{enriched conical pullback} represents the ordinary pullback
of morphism objects
\(\RMor(T,X)\times_{\RMor(T,Z)}\RMor(T,Y)\).
An \emph{oriented pullback}
\(X\opull_Z Y\) instead has projections \(p,q\)
and a \(2\)-morphism \(fp\to gq\), inducing
\[
\RMor(T,X\opull_Z Y)\sim
\RMor(T,X)\underset{\RMor(T,Z)}{\times}
\operatorname{Fun}^{\mathrm{oplax}}(\mathbb D^1,\RMor(T,Z))
\underset{\RMor(T,Z)}{\times}\RMor(T,Y).
\]
The two pullbacks use \((f_*,\mathrm{ev}_0)\) and
\((\mathrm{ev}_1,g_*)\) \cite[Def.~4.3.1]{HeineStableV2}.
The comparison cell need not be invertible.
For a span \(X\leftarrow Z\to Y\), the oriented pushout
\(X\opush_ZY\) has the dual universal property, using
\(\operatorname{Fun}^{\mathrm{lax}}\) on morphism objects out of
the span \cite[Def.~3.8.1(2) and proof of Lem.~3.8.6]{GHOriented}.
Antioriented constructions use the left enrichment; in a bioriented
category, each uses its corresponding underlying enrichment
\cite[Defs.~4.3.3--4.3.4]{HeineStableV2}.
These are weighted limits and colimits
\cite[Prop.~3.5.1 and Cor.~3.5.2]{GHColimits}.

\para A \emph{reduced} oriented category has an enriched zero
object \(0\): both \(\RMor(0,X)\) and \(\RMor(X,0)\) are terminal.
Composition through \(0\) supplies the zero morphisms
\cite[Defs.~3.1.7(3) and 4.2.14]{HeineStableV2}.
For \(f:Y\to Z\), the left and right oriented fibers are
\(0\opull_ZY\) and
\(Y\opull_Z0\); their cones carry comparisons
\(0\to fu\) and \(fu\to0\), respectively.
The left and right oriented cofibers are
\(0\opush_YZ\) and \(Z\opush_Y0\).
Admitting fibers or cofibers means admitting both versions for every
arrow \cite[Defs.~4.3.7--4.3.9]{HeineStableV2};
the antioriented definitions are analogous.

\subsection{Stability and the types of shifts}
\label{subsec:oriented-stability}

\para The categorical circle
\(S^1\colonsim\mathbb D^1\coprod_{\partial\mathbb D^1}*
\sim B\mathbb N\) is the pointed classical category with one
object and endomorphism monoid \((\mathbb N,+)\)
\cite[Def.~4.1.25 and Prop.~4.1.28]{HeineStableV2}.
In a reduced oriented category, whenever the constructions exist,
\[
\Omega X\colonsim0\opull_X0\sim X_*^{S^1},
\qquad
\Sigma X\colonsim0\opush_X0\sim X\boxwedge S^1,
\]
where the subscript denotes reduced cotensoring
\cite[Not.~4.2.13, Cor.~4.3.12 and its dual]{HeineStableV2}.
The loop object satisfies
\begin{equation}
\label{eq:general-oriented-endomorphisms}
\RMor(T,\Omega X)\sim\Omega\RMor(T,X),
\end{equation}
with endomorphisms based at the zero morphism.

\begin{definition}[{\cite[Def.~5.1.1]{HeineStableV2}}]
\label{def:stable-oriented-category}
A reduced oriented category is \emph{stable} if it admits oriented
fibers and cofibers and its oriented loop functor is an equivalence.
\end{definition}

\para A reduced bioriented category is \emph{stable} when its
underlying oriented category is stable, \emph{antistable} when the
corresponding left-enriched condition holds, and \emph{bistable}
when both hold \cite[Def.~5.1.5]{HeineStableV2}.
Antioriented loops and suspension, denoted
\(\overline\Omega,\overline\Sigma\), use reduced left cotensors
and tensors by \(S^1\) \cite[Cor.~4.3.13 and its dual]{HeineStableV2}.

\para\label{par:typed-stable-shifts}
In a reduced oriented category, the first adjunction below is
oriented; in a reduced bioriented category, both are bioriented
whenever the corresponding constructions exist:
\[
\Sigma:\mathcal C^{\mathrm{cop}}\rightleftarrows\mathcal C:\Omega,
\qquad
\overline\Sigma:{}^{\mathrm{cop}}\mathcal C
\rightleftarrows\mathcal C:\overline\Omega
\]
\cite[Thm.~4.4.4(3),(6)]{HeineStableV2}.
The oriented case follows using the canonical bioriented enhancement
\cite[Rem.~4.2.4]{HeineStableV2}.
These give adjunctions on underlying categories without a
conjugation.  For stable \(\mathcal C\) and \(n\in\mathbb Z\),
the enriched shift has type
\(\Sigma^n:\mathcal C^{\mathrm{cop}^n}\xrightarrow{\sim}\mathcal C\),
where \(\mathrm{cop}^n\) is present for odd \(n\).
The underlying category need not be stable: its ordinary loop
functor need not be invertible.

\para A reduced enrichment is \emph{semiadditive} if it has finite
enriched biproducts; its underlying category is semiadditive, without
an assumption of additive inverses
\cite[Def.~5.1.9]{HeineStableV2}.
\begin{lemma}[{\cite[Prop.~5.1.11]{HeineStableV2}}]
\label{lem:stable-enriched-biproducts}
Every stable oriented category is semiadditive.
\end{lemma}

\subsection{Embedding categories into oriented categories}

\para\label{par:classical-space-enrichment}
The Gray product restricts to the cartesian product on spaces.
Viewing mapping spaces as morphism \(\infty\)-categories therefore
gives the fully faithful embedding
\(J:\mathrm{Cat}\hookrightarrow\OrCat\)
\cite[Thm.~4.2.7(2)]{GHOriented}.
Transfer along the space-inclusion--core adjunction gives
\(J\dashv(-)_0\) \cite[Prop.~3.1.4(2)]{HeineStableV2}.
Its counit \(J(\mathcal C_0)\to\mathcal C\) is identity on
objects and is the core inclusion on morphism objects; it is an
equivalence precisely when those objects are spaces.
For a stable category \(\mathcal D\), this enhancement is bistable
and its shifts are the usual ones \cite[Ex.~5.1.7]{HeineStableV2}.
If \(\mathcal D\) is presentable, restrict its left and right actions
by spaces along monoidal groupoid completion
\cite[Rem.~3.2.21]{HeineStableV2}. The resulting presentable
bimodule gives the presentable bioriented enhancement by
\cite[Cor.~3.1.35]{HeineStableV2}.
\section{Modules under monoidal localization}
\label{sec:monoidal-algebras-modules}
\label{subsec:modules-monoidal-localization}

\begin{lemma}[{Consequence of \cite[Example~7.3.2.8]{LurieHA}}]
\label{lem:modules-monoidal-localization}
Let \(\mathrm{L}:\mathcal{O}\rightleftarrows\widetilde{\mathcal{O}}:\mathrm{R}\) be an
adjunction between monoidal categories, with \(\mathrm{L}\) strong monoidal
and \(\mathrm{R}\) fully faithful, equipped with its induced lax monoidal
structure.  For \(B\in\operatorname{Alg}_{\mathbb E_1}(\mathcal{O})\)
there is an adjunction
\[
\mathrm{L}_B:{}_B\operatorname{Mod}(\mathcal{O})
\rightleftarrows
{}_{\mathrm{L}B}\operatorname{Mod}(\widetilde{\mathcal{O}}):\mathrm{R}_B.
\]
The right adjoint is fully faithful, and its essential image consists
exactly of the \(B\)-modules whose underlying objects are \(\mathrm{L}\)-local.
The left adjoint applies \(\mathrm{L}\) to the underlying object and action;
the right adjoint applies \(\mathrm{R}\) and then restricts scalars along
\(B\to \mathrm{R}\mathrm{L}B\).
\end{lemma}

\begin{proof}
Give \(\mathcal{O}\) its canonical \(\mathcal{O}\)-left action and
\(\widetilde{\mathcal{O}}\) the left \(\mathcal{O}\)-action
\((X,N)\mapsto\mathrm{L}X\otimes N\).
Strong monoidality makes \(\mathrm{L}\) an \(\mathcal{O}\)-linear
functor, since
\[
\mathrm{L}(X\otimes M)\sim\mathrm{L}X\otimes\mathrm{L}M.
\]
The example cited in the lemma lifts \(\mathrm{L}\dashv\mathrm{R}\)
to an adjunction on \(B\)-modules. For the target action,
\(B\)-modules identify with \(\mathrm{L}B\)-modules in
\(\widetilde{\mathcal{O}}\), giving the displayed adjunction.

The lifted left adjoint applies \(\mathrm{L}\), and the lifted
right adjoint applies \(\mathrm{R}\) followed by restriction of scalars
along \(B\to \mathrm{R}\mathrm{L}B\).  Their unit and counit have
underlying maps
\[
M\longrightarrow \mathrm{R}\mathrm{L}M,
\qquad
\mathrm{L}\mathrm{R}N\longrightarrow N,
\]
respectively, given by the unit and counit of \(\mathrm{L}\dashv \mathrm{R}\).

Equivalences of modules are detected on underlying objects
\cite[Cor.~4.2.3.2]{LurieHA}.  Since \(\mathrm{R}\) is fully faithful,
the counit is an equivalence, so \(\mathrm{R}_B\) is fully faithful.
The unit is an equivalence precisely when the underlying object
of \(M\) is \(\mathrm{L}\)-local, which identifies the essential image.
\end{proof}
\clearpage
\begingroup
\renewcommand{\bibliofont}{\small}
\raggedbottom

\endgroup
\end{document}